\documentclass[11pt,reqno]{amsart}

\usepackage[varg]{txfonts}
\usepackage{anyfontsize}

\usepackage{amssymb, amsmath, amsthm, amsbsy, mathrsfs, mathtools, mathdots, bbm, stackrel, cancel, ulem, graphicx, relsize, dynkin-diagrams, upgreek, subcaption} 
\usepackage[toc, page]{appendix}
\usepackage[all, cmtip]{xy}
\usepackage{tikz, tikz-cd}
\usetikzlibrary{math}
\usepackage[mathscr]{euscript}
\usepackage[scr=boondoxo]{mathalfa}

\usepackage{setspace}
\usepackage[shortlabels]{enumitem}
\setlist[enumerate]{itemsep=1pt, topsep=2pt}
\setlist[itemize]{itemsep=1pt, topsep=2pt}

\usepackage{color, hyperref}
\hypersetup{colorlinks=true, linktoc=all, linkcolor=blue, citecolor=blue}

\definecolor{mygreen}{RGB}{0,170,0}

\allowdisplaybreaks

\DeclareMathOperator*{\ltp}{\overleftarrow{\otimes}}

\DeclareMathOperator*{\res}{Res}

\DeclareMathOperator{\Tr}{Tr}

\DeclareMathOperator{\id}{Id}
\makeatletter
\newcommand{\oset}[3][0ex]{%
  \mathrel{\mathop{#3}\limits^{
    \vbox to#1{\kern-2\ex@
    \hbox{$\scriptstyle#2$}\vss}}}}
\makeatother

\newcommand{\ket}[1]{\vert #1 \rangle}
\newcommand{\udr}{U_q\tl{\fk{g}}}
\newcommand{\udj}{U_q^{\mr{DJ}}\tl{\fk{g}}}

\newcommand{\tl}[1]{\tilde{#1}}
\newcommand{\wtl}[1]{\widetilde{#1}}

\newcommand{\ep}{\epsilon}
\newcommand{\ve}{\varepsilon}

\newcommand{\opl}{\mathlarger{\mathop{\oplus}}}

\newcommand{\A}{\alpha}
\newcommand{\B}{\beta}
\newcommand{\G}{\gamma}
\newcommand{\D}{\delta}
\newcommand{\la}{\lambda}

\newcommand{\Oto}{\Leftrightarrow}

\newcommand{\hto}{\hookrightarrow}

\newcommand{\se}{\subseteq}

\newcommand{\su}{\subset}

\newcommand{\C}{\mathbb{C}}

\newcommand{\Z}{\mathbb{Z}}

\newcommand{\tb}[1]{\textbf{#1}}

\newcommand{\ti}[1]{\textit{#1}}

\newcommand{\ol}[1]{\overline{#1}}

\newcommand{\bb}[1]{\mathbb{#1}}

\newcommand{\mr}[1]{\mathrm{#1}}
\newcommand{\cl}[1]{\mathcal{#1}}
\newcommand{\fk}[1]{\mathfrak{#1}}

\newcommand{\p}[1]{\begin{proof}#1\end{proof}}

\newcommand{\ddia}[2]{\vspace{-2mm}\begin{center}\begin{tikzcd}[ampersand replacement = \&, #1]#2\end{tikzcd}\end{center}\vspace{-1mm}}
\newcommand{\eq}[1]{\begin{equation}\begin{aligned}#1\end{aligned}\end{equation}}
\numberwithin{equation}{section}

\newcommand{\comment}[1]{}

\newcommand{\bee}[1]{$$\begin{aligned}#1\end{aligned}$$}

\newcommand{\grid}[1]{
    \foreach \xmin/\xmax/\ymin/\ymax in {#1} {
        \pgfmathsetmacro{\xstartBound}{-0.1+\xmin};
        \pgfmathsetmacro{\xendBound}{0.1+\xmax};
        \pgfmathtruncatemacro{\ystartBound}{-0.5+(\ymin*sqrt(3)/2)};
        \pgfmathtruncatemacro{\yendBound}{round(0.5+(\ymax*sqrt(3))/2)};
        \path [use as bounding box] (\xstartBound,\ystartBound) rectangle (\xendBound,\yendBound);
        \clip (\xstartBound,\ystartBound) rectangle (\xendBound,\yendBound);
    
        \pgfmathtruncatemacro{\endBound}{\ymax+1};
        \foreach \y in {\ymin,...,\endBound}{
            \ifodd\y\relax
                \draw[dotted, thick] (\xmin,{\y*sqrt(3)/2}) -- (\xmax,{\y*sqrt(3)/2});
            \fi
        }
        \pgfmathtruncatemacro{\startBound}{round(\xmin + \ymin/sqrt(3))};
        \pgfmathtruncatemacro{\endBound}{round(\xmax + \ymax/sqrt(3))+1};
        \foreach \x in {\startBound,...,\endBound}{
            \ifodd\x\relax
                \draw[dotted, thick] ({\x-\ymin/sqrt(3)},\ymin) -- ({\x-\ymax/sqrt(3)},\ymax);
            \fi
        }
        \pgfmathtruncatemacro{\startBound}{round(\xmin-\ymax/sqrt(3))};
        \pgfmathtruncatemacro{\endBound}{round(\xmax-\ymin/sqrt(3))+1};
        \foreach \x in {\startBound,...,\endBound}{
            \ifodd\x\relax
                \draw[dotted, thick] ({\x+\ymin/sqrt(3)},\ymin) -- ({\x+\ymax/sqrt(3)},\ymax);
            \fi
        }
    
        \node at (0,0) {$\scriptstyle\bullet$};
    }
}

\newcommand{\pole}[1]{
    \foreach \a/\b/\c in {#1} {
        \node at ({-\a + (\b/2)},{\b*sqrt(3)/2}) {\textcolor{\c}{$\bullet$}};
    }
}

\newcommand{\zero}[1]{
    \foreach \a/\b/\c in {#1} {
        \node at ({-\a + (\b/2)},{\b*sqrt(3)/2}) {\textcolor{\c}{$\times$}};
    }
}

\newcommand{\shift}[1]{
    \foreach \a/\b/\c in {#1} {
        \node at ({-\a + (\b/2)},{\b*sqrt(3)/2}) {\textcolor{\c}{$\circ$}};
    }
}

\newcommand{\garrow}[2]{
    \foreach \a/\b/\x/\y in {#2} {
        \draw[#1] ({-\a + (\b/2)},{\b*sqrt(3)/2}) -- ({-\x + (\y/2)},{\y*sqrt(3)/2});
    }
}

\theoremstyle{plain}
\newtheorem{thm}{Theorem}[section]
\newtheorem{lem}[thm]{Lemma}
\newtheorem{prp}[thm]{Proposition}
\newtheorem{cor}[thm]{Corollary}

\newtheorem{con}[thm]{Conjecture}

\theoremstyle{definition}
\newtheorem{dfn}[thm]{Definition}
\newtheorem{exa}[thm]{Example}

\theoremstyle{remark}

\date{\today}

\title{Representations of the quantum affine superalgebra of type D$_{2\vert 1;\A}$}

\begin{document}

\author{Keshav Dahiya}
\address{KD: Department of Mathematics,
Purdue University West Lafayette,
150 N. University St., MATH 811, 
West Lafayette, IN 47907, USA}
\email{kkeshav@purdue.edu} 

\author{Evgeny Mukhin} 
\address{EM: Department of Mathematical Sciences,
Indiana University Indianapolis,
402 N. Blackford St., LD 270, 
Indianapolis, IN 46202, USA}
\email{emukhin@iu.edu} 

\begin{abstract}
    We classify finite-dimensional irreducible 
    representations of $\udr$, the quantum affine superalgebra of type D$_{2\vert 1;\alpha}$ with generic parameters, up to isomorphism. 
    
    We also give a full classification of finite-dimensional irreducible thin representations of $\udr$. We provide an explicit construction, the $q$-characters, and dimension formulas for all finite-dimensional irreducible thin $\udr$-modules. We also discuss the restrictions of these modules to $U_q\mathfrak{g}$.
    
    The combinatorics of $\udr$-modules is described in terms of paths in the colored Kagome lattices.
    
\medskip

  \centerline{
  }

  \centerline{
  \textbf{\textit{AMS Classification numbers:\ }}{16T25, 17B38, 18M15 (primary), 17B37, 81R12.}}
  
\end{abstract}

\maketitle

\section{Introduction}
Irreducible finite-dimensional modules of ordinary quantum affine algebras of even types are classified in terms of Drinfeld polynomials \cite{CP95}.
Before this work, a classification of finite-dimensional irreducible modules for quantum affine superalgebras corresponding to $\fk{osp}_{m|2n}$, $m>2$, $n\ge 1$, and the exceptional basic superalgebras was unknown.
In this paper, we give such a classification in the case of $\udr$, where $\fk{g}=$D$_{2\vert 1;\alpha}$.

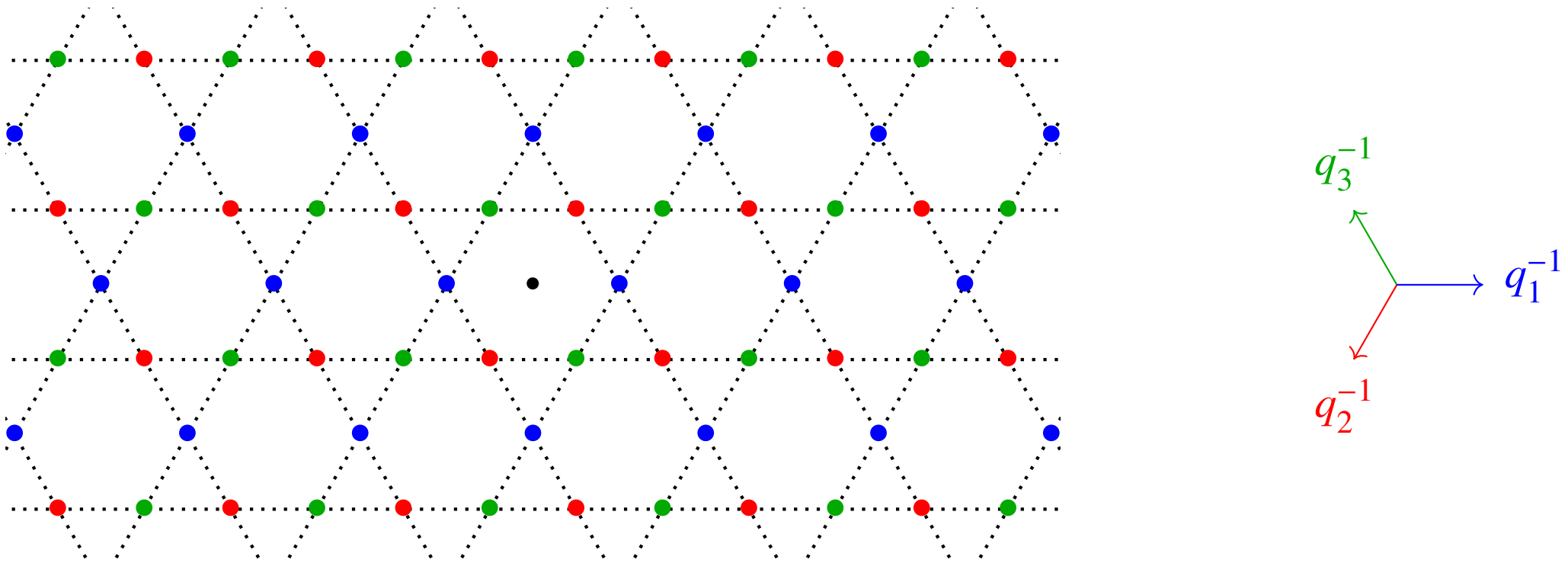
\begin{figure}[htbp]
    \centering
\begin{tikzpicture}[scale=0.75]
\begin{scope}
\def\xstart{-6.1}
\def\xend{6.1}
\def\ystart{-3.2}
\def\yend{3.2}
    \useasboundingbox (\xstart,\ystart) rectangle (\xend,\yend);
    \clip (\xstart,\ystart) rectangle (\xend,\yend);
\grid{-8/8/-6/5}
\foreach\y in {-4,-2,0,2,4}{\foreach \x in {-9,-7,...,9}{
    \pole{\x/\y/blue}
}}
\foreach\x in {-10,-8,...,10}{\foreach \y in {-9,-7,...,9}{
    \pole{\x/\y/red}
}}
\foreach\x in {-10,-8,...,10}{\foreach \y in {-9,-7,...,9}{
    \pole{{\x-\y}/\y/mygreen}
}}
\end{scope}
\garrow{->,mygreen}{-10/0/-9/1}
\garrow{->,red}{-10/0/-10/-1}
\garrow{->,blue}{-10/0/-11/0}
\node at (11.6,0.1) {\textcolor{blue}{$q_1^{-1}$}};
\node at (9.4,-1.4) {\textcolor{red}{$q_2^{-1}$}};
\node at (9.4,1.4) {\textcolor{mygreen}{$q_3^{-1}$}};
\end{tikzpicture}
\caption{The colored Kagome lattice.}
    \label{fig:hex lattice}
\end{figure}

It turns out that the theory of finite-dimensional $\udr$-modules is intrinsically related to the hexagonal colored Kagome lattices in $\C^\times$, see Figure \ref{fig:hex lattice}.

The three colors correspond to the three simple roots of $\fk{g}$ in the fermionic Dynkin diagram and $q_1,q_2,q_3$ are the parameters of $\udr$ with $q_1q_2q_3=1$. 

We work in the all-fermionic Dynkin diagram. 
In addition, there are three distinguished Dynkin diagrams related to the fermionic diagram by odd reflections. 
Each distinguished diagram has two bosonic roots and one fermionic root, see Figure \ref{fig:Dynkin diagrams}. 
If $\G$ is a highest $\ell$-weight of a finite-dimensional $\udr$-module then in all Dynkin diagrams the bosonic components of the $\ell$-weight obtained from $\G$ by the odd reflections are highest $\ell$-weight of a finite-dimensional module over $U_{q_i}\hat{\mathfrak{sl}}_2$. 
We call $\udr$ $\ell$-weights $\G$ satisfying this condition admissible configurations. 
We prove that the converse holds as well, that is, every admissible configuration is a highest $\ell$-weight of an irreducible finite-dimensional $\udr$-module, see Theorem \ref{thm:admissible}. This gives a full classification of irreducible finite-dimensional $\udr$-modules.

It is natural to expect such a result to hold in other types. 
In particular, it is known to be true for type $\mathfrak{gl}_{m|n}$, $m\neq n$, see \cite{Zh14}.

The idea of the proof is as follows. 
We have three even subalgebras $U_{q_i}\mathfrak{sl}_2$. 
It is not difficult to show, that in every $\udr$-module $V$, the span $V_i$ of all finite-dimensional $U_{q_i}\mathfrak{sl}_2$ submodules is a $\udr$ submodule, cf. Lemma \ref{f-nilpotent submodule}. 
The condition of admissibility gives that the highest weight vector of $V$ is in $V_i$ and therefore $V_i\neq 0$. 
The irreducibility of $V$ gives $V_i=V$. 
Then it is easy to show that $V$ can have only finitely many distinct weights and that implies the finite-dimensionality.

An $\ell$-weight is a triple of balanced rational functions.
To understand the admissible configurations, we picture them on colored Kagome lattices by marking a dot for a pole and a cross for a zero of the $\ell$-weight. 
We color dots and crosses according to the components of the $\ell$-weights. 
Such a picture determines the $\ell$-weight up to three signs. 
The three signs can be changed by tensoring with one-dimensional sign modules and therefore we ignore them here.

We prove that combinatorially, an $\ell$-weight is an admissible configuration if and only if on each straight line of each colored Kagome lattice (that is, in the set $sq_i^{\Z}$) the poles and zeros (disregarding colors) are exactly poles and zeros of a highest $\ell$-weight of a finite-dimensional  $U_{q_i^{1/2}}\tl{\mathfrak{sl}}_2$-module. 
In other words, if the dots are left parentheses and if the crosses are right parentheses, then we have a correct parenthesis matching on each straight line of each colored Kagome lattice.

We classify admissible configurations in terms of certain finite paths in Kagome lattices, which we call admissible paths.
Contours form a special class of admissible paths,
see Definition \ref{dfn: connected contour} and Figure \ref{fig: pure contours}. 
One of our results is Corollary \ref{cor:thin fd classification} which asserts that the balanced finite contours are exactly highest $\ell$-weights of irreducible finite-dimensional thin $\udr$-modules and closed connected finite contours correspond exactly to prime  finite-dimensional thin $\udr$-modules, see Corollary \ref{cor:thin fd prime classification}.
More generally, the (not necessarily finite) balanced contours determine highest $\ell$-weights of irreducible thin $\udr$-modules, see Theorem \ref{thm:thin classification}.

Recall that a module $V$ is thin if the subalgebra of Cartan currents is diagonalizable in $V$ and has simple spectrum or, equivalently, if all non-zero coefficients in the $q$-character of $V$ are 1. 
Thin modules have been studied in many cases: for A$_n$ and B$_n$ quantum affine algebras, see \cite{MY12}, \cite{BM17}, for quantum toroidal $\fk{gl}_2$, see \cite{JM24}, for quantum toroidal $\fk{gl}_n$, see \cite{FJMM13}, \cite{BMRT26}, \cite{FM26}, for the all-fermionic root systems, see \cite{FJM22}, for quantum toroidal $\fk{gl}_{m|n}$, see \cite{BM25}.

In the case of thin modules, we adapt the Frenkel-Mukhin algorithm of \cite{FM01} to reduce to contours and the logic of \cite{JM24} to show the existence of thin modules corresponding to contours. 
In particular, we explicitly compute the $q$-characters of all thin modules and their dimensions, see Section \ref{sec:dimension formulas}. 
We give an explicit realization of thin modules, see Theorem \ref{q char of thin modules}, writing the action formulas for the generating currents in a basis labeled by monomials in the $q$-character.

We also discuss the restrictions of irreducible thin modules to $U_q\fk{g}$. 
Interestingly, not all irreducible $U_q\fk{g}$-modules appear in finite-dimensional $\udr$-modules, see Corollary \ref{cor:subfactors in udr modules} and Section \ref{sec:restrictions of thin modules}. 
We compute multiplicity-free restrictions, see Propositions \ref{prp:restriction of atypical hex} and \ref{prp:restriction of 2-long hexagon}.

For even quantum affine algebras, every finite-dimensional irreducible module is a factor of tensor products of fundamental modules.
In the case of D$_{2\vert 1;\alpha}$ the simplest irreducible modules are 18-dimensional modules $V(s)$, $s\in\C^\times$, which we call basic modules.  We ask if every irreducible finite-dimensional module is a subquotient of tensor products of basic modules (up to tensoring with a one-dimensional module). 
We discuss this question in Section \ref{sec:tensor products of basic module}. 
We find all $\ell$-weights of all finite-dimensional $\udr$-modules in products of $q$-characters of basic modules, see Theorem \ref{thm:admissible l-weight in tensor product} and give some examples of subquotients. 
Note that the isomorphism between Drinfeld-Jimbo and Drinfeld new realization is expected but not fully established. 
The Drinfeld coproduct is not always well-defined and can be used only for obtaining thin irreducible subquotients, see Theorem \ref{thm:gen singular vector}.

\medskip

The paper is organized as follows. 
In Sections \ref{sec:qaa} and \ref{sec:reps} we recall the basics of $U_q\fk{g}$, $\udr$ and known facts about their finite-dimensional representations. 
In Section \ref{sec:qchars} we recall the algorithm of \cite{FM01} and show how it is justified for thin modules.
Section \ref{sec:thin} gives a full account of thin irreducible $\udr$-modules. 
In Section \ref{sec:finite-dimensional modules} we discuss the admissible configurations and the classification of all finite-dimensional irreducible $\udr$-modules.
Finally, in Section \ref{sec:corollaries of the main theorem} we derive the dimension formulas for thin modules, compute the restrictions to $U_q\fk{g}$, and study tensor products of the $18$-dimensional $\udr$-module.

\section{Quantum affine superalgebra of type D\texorpdfstring{$_{2\vert 1;\alpha}$}{2}}
\label{sec:qaa}

\subsection{The Lie superalgebra D\texorpdfstring{$_{2\vert 1;\alpha}$}{2}}
\label{sec:D superalgebra}

Throughout the text $\fk{g}$ will denote the Lie superalgebra D$_{2\vert 1;\alpha}$.

We recall that the superalgebra $\fk{g}=\fk{g}_{\ol{0}}\oplus \fk{g}_{\ol{1}}$ is $17$-dimensional with a $9$-dimensional even part and an $8$-dimensional odd part. 
The even part is isomorphic to a direct sum of three copies of $\mathfrak{sl}_2$, that is, $\mathfrak{g}_{\ol{0}}\cong \mathfrak{g}_1\oplus\mathfrak{g}_2\oplus\mathfrak{g}_3$, where $\mathfrak{g}_i\cong\mathfrak{sl}_2$, $i=1,2,3$. 
The odd part is given by $\mathfrak{g}_{\ol{1}}\cong V_1\otimes V_2\otimes V_3$, where each $V_i$, $i=1,2,3$, is the $2$-dimensional vector representation of $\mathfrak{g}_i$ and the trivial representation for the two other copies of $\mathfrak{sl}_2$.
The Lie superbracket gives a $\mathfrak{g}_{\ol{0}}$-module homomorphism $\cl{S}^2(\fk{g}_{\ol{1}})\to\fk{g}_{\ol{0}}\ $, from the symmetric square of $\mathfrak{g}_{\ol{1}}$ onto $\mathfrak{g}_{\ol{0}}$ for generic parameters. 
The space of such maps is parametrized by three constants $\alpha_1,\A_2,\A_3\in\C$.
In addition, by the super-Jacobi identity, one gets $\A_1+\A_2+\A_3=0$. 
Rescaling the generators of  $\mathfrak{g}_{\ol{1}}$, one can choose $\A_1=1$, $\A_2=\A$ and $\A_3=-1-\A$. 
In this way, one obtains the Lie superalgebra $\mathfrak{g}$ depending on a complex parameter $\A$. 
If $\A \neq 0,-1$, this algebra is simple. 
When $\A=1,-2,-1/2$, this algebra is isomorphic to $\mathfrak{osp}(4|2)$.

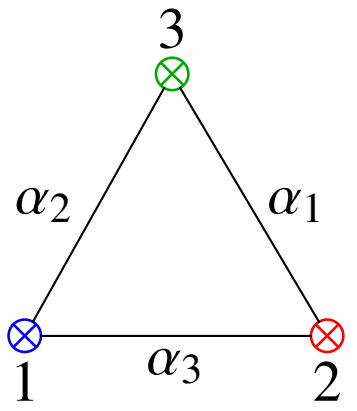
\begin{figure}[htbp]
    \begin{tikzpicture}
        \tikzmath{\a = 1; \b = 0.025; \e=0.1; \sh = 5;}
        \node at (-\b,\a*1.732) {$\textcolor{mygreen}{\otimes}$};
        \node at (-\a,0) {$\textcolor{blue}{\otimes}$};
        \node at (\a,0) {$\textcolor{red}{\otimes}$};
        \node at (-0.7*\a-1.7*\e,\a*0.866) {$\alpha_2$};
        \node at (0.7*\a+\e,0.866*\a) {$\A_1$};
        \node at (0,-0.2) {$\A_3$};
        \node at (\a, -0.3) {$2$};
        \node at (-\a, -0.3) {$1$};
        \node at (-\b, \a*1.732+0.3) {$3$};
        \draw[-](\a-\e,0) -- (-\a+\e,0);
        \draw[-] (\a-\e/2,0+\e*1.732/2) -- (-\b+\e/2,\a*1.732-\e*1.732/2);
        \draw[-](-\b-\e/2,\a*1.732-\e*0.866) -- (-\a+\e/2,0+\e*0.866);
    
        \node at (\sh,1) {$\begin{bmatrix}
            0 & \A_3 & \A_2 \\
            \A_3 & 0 & \A_1 \\
            \A_2 & \A_1 & 0
        \end{bmatrix}$};
        
    \end{tikzpicture}
    \caption{The Dynkin diagram and Cartan matrix of $\fk{g}$ when all nodes are fermionic.}
    \label{fig:Dynkin diagram F}
\end{figure}

From now on, we let $\A_1,\A_2,\A_3\in\mathbb{C}$ be such that  and $\A_1+\A_2+\A_3=0$. We assume that $\A_1,\A_2$ are $\Z$-independent, that is, if $a\A_1+b\A_2=0$ and $a,b\in\Z$, then $a=b=0$. 
The Lie superalgebra $\fk{g}$ has four nonequivalent choices of root systems and correspondingly four different Dynkin diagrams. 
For most of this text, we work with the Dynkin diagram where all nodes are fermionic, as shown in Figure \ref{fig:Dynkin diagram F}, along with the corresponding Cartan matrix. 

\subsection{Quantum affine superalgebra \texorpdfstring{$U_q\tl{\fk{g}}$}{2}}

Fix parameters $q_1,q_2\in\C^\times$. 
We assume that $q_1,q_2$ are generic, meaning that $q_1^aq_2^b=1$ with $a,b\in\bb{Z}$ only if $a=b=0$. 

Let $q_3=(q_1q_2)^{-1}$. 
Let $q_{ij}=(q_iq_j)^{-1}$ when $i\ne j$ and $q_{ii}=1$. 
We have $q_iq_jq_k=1$ and $q_i=q_{jk}=q_{kj}$ whenever $i,j,k\in\{1,2,3\}$ are all distinct.

Compared to Section \ref{sec:D superalgebra}, one should think $q_i=q^{\alpha_i}$, $i=1,2,3$, where $q$ is a quantization parameter.

Our main object of study is the quantum affine superalgebra of type D$_{2\vert 1;\alpha}$ at level zero in the Drinfeld loop realization.

\begin{dfn}[Drinfeld loop realization]
Let $U_q\tl{\fk{g}}$ be the unital associative algebra over $\C$ with generators 
$$K_i^{\pm}(z)=\sum_{\pm r\geq 0} K_{i,r}^\pm z^{-r},\ X^{\pm}_i(z)=\sum_{r\in\Z} X^{\pm}_{i,r}z^{-r},\quad i=1,2,3\ ,$$ 
modulo relations:
$$[K_i^\pm(z),K_j^\pm(w)]=[K_i^\pm(z),K_j^\mp(w)]=0,\ \qquad K_{i,0}^+ K_{i,0}^-=1\ ,$$
$$(z- q_{ij}^{\pm 1}w)\,K_i^\epsilon(z)X_j^\pm(w)=(q_{ij}^{\pm 1}z-w)\,X_j^\pm(w)K_i^\epsilon(z)\ \text{ for }\epsilon=\pm\ ,$$
$$X_i^{\pm}(z)X_i^{\pm}(w)+X_i^{\pm}(w)X_i^{\pm}(z)=0\ ,$$
$$(z-q_{ij}^{\pm 1}w)\,X_i^{\pm}(z)X_j^\pm(w)+(q_{ij}^{\pm 1}z-w)\,X_j^\pm(w)X_i^\pm(z)=0\ ,
$$ 
$$X_{i}^+(z)\,X_{j}^-(w)+X_j^-(w)\,X_i^+(z)=\D_{ij}\,\D\bigg(\frac{z}{w}\bigg)\,\frac{K_{i}^+(z)-K_{i}^-(z)}{q_i-q_i^{-1}}\ ,$$
$$\sum_{\sigma\in S_3}\,(-1)^{\sigma}(q_{\sigma(2)}-q_{\sigma(2)}^{-1})\,X_{\sigma(1)}^{\pm}(z_{\sigma(1)})X_{\sigma(2)}^{\pm}(z_{\sigma(2)})X_{\sigma(3)}^{\pm}(z_{\sigma(3)})=0\ .$$
Here $\D(z)=\sum_{r\in\Z}z^r\,\in\C[\![z,z^{-1}]\!]$ is the formal delta function, and $S_3$ denotes the symmetric group of permutations on the three-element set $\{1,2,3\}$ with the sign of $\sigma\in S_3$ denoted by $(-1)^\sigma$. 
\end{dfn}

We also define generators $h_{i,m}$, $m\in\Z$, $m\neq 0$ by the formula:
\begin{align}\label{h def}
\sum_{r>0} h_{i,\pm r}z^{\mp r}=\log(1+(K_{i,0}^\pm)^{-1}\sum_{r>0}K_{i,\pm r}^\pm z^{\mp r}).
\end{align}
In particular, for $\ep\in\{+,-\}$, we have 
\begin{align}\label{h com}
[h_{i,\pm r},X^\ep_{k,n}] = \pm\,\frac{q_{ik}^{\ep r}-q_{ik}^{-\ep r}}{r}\, X^\ep_{k,n\pm r}.
\end{align}

The algebra $U_q\tl{\fk{g}}$ has a principal $\Z$-grading with the grade of $K_i^{\pm}(z)$ being $0$, and the grade of $X_i^{\pm}(z)$ being $\pm 1$. 
The $\Z_2$-grading corresponding to the supersymmetric grading is the reduction of the principal grading modulo $2$.

Let $U^\pm, U^0\subset \udr$ be the unital subalgebras generated by $X_i^{\pm}(z)$ and $K_i^\pm(z)$, $i\in\{1,2,3\}$, respectively. 
Then the multiplication map 
\eq{\label{eq:triangular}
 U^-\otimes U^0\otimes U^+\to \udr
}
is clearly surjective. 
This map is expected to be an isomorphism.

The algebra $U_q\tl{\fk{g}}$ has a (topological) Hopf algebra structure with the coproduct given on generators $X_i^{\pm}(z)$, $K_i^{\pm}(z)$, $i=1,2,3$, by 
\eq{
\label{eq:loop coproduct}
\Delta\big(X_i^+(z)\big)=\ & X_i^+(z)\otimes K_i^-(z)+1\otimes X_i^+(z)\ ,\\ 
\Delta\big(X_i^-(z)\big)=\ & X_i^-(z)\otimes 1 + K_i^+(z)\otimes X_i^-(z)\ ,\\
\Delta\big(K_i^{\pm}(z)\big)=\ & K_i^{\pm}(z)\otimes K_i^{\pm}(z)\ .
}

\begin{lem}
    For $s\in\C^\times$, there is a Hopf algebra automorphism $\tau_s$ of $U_q\tl{\fk{g}}$ defined by 
    $$\tau_s\big(X_i^{\pm}(z)\big)=X_i^{\pm}(z/s)\ ,\quad \tau_s\big(K_i^{\pm}(z)\big)=K_i^{\pm}(z/s)\ ,\quad i=1,2,3.$$
\end{lem}
\p{
It is straightforward to check that $\tau_s$ is an isomorphism of Hopf algebras with inverse $\tau_{s^{-1}}$.
}

The automorphism above is called the shift of spectral parameter.

\medskip

For fixed $i,j\in\{1,2,3\}$, $i\ne j$, there is a homomorphism $U_{q_{ij}}\wtl{\fk{sl}}_{2\vert 1}\to \udr$, where $U_{q_{ij}}\wtl{\fk{sl}}_{2\vert 1}$ is the quantum affine algebra at level zero associated to $\fk{sl}_{2\vert 1}$ with the quantization parameter $q_{ij}$. 
The image of this homomorphism is the subalgebra of $U_q\tl{\fk{g}}$, generated by $K_i^{\pm}(z)$, $X_i^{\pm}(z)$, $K_j^{\pm}(z)$, $X_j^{\pm}(z)$. 
Thus, we have three such canonical subalgebras of $\udr$ that correspond to the images of three such homomorphisms.

\medskip

The subalgebra of $U_q\tl{\fk{g}}$ generated by $X_{i,0}^{\pm}$, $K_{i,0}^{\pm}$, $i=1,2,3$, is called the finite type quantum algebra associated to $\fk{g}$, and is denoted by $U_q\fk{g}$.

The Lie superalgebra $\fk{g}$ has three $\fk{sl}_2$ subalgebras $\fk{g}_i$, $i=1,2,3$. 
The following lemma establishes a $q$-analogue of this fact.

\begin{lem}
\label{lem:uqsl2 in uqg}
    Let $i,j,k\in\{1,2,3\}$ be all distinct. Let $\cl{B}_{ij}$ be the subalgebra of $U_q\fk{g}$ generated by 
    \bee{
    e_{ij}=\frac{q_i-q_i^{-1}}{q_{k}-q_{k}^{-1}}\big(q_kX_{i,0}^+X_{j,0}^++X_{j,0}^+X_{i,0}^+\big)\ ,\ \ f_{ij}=-\frac{q_j-q_j^{-1}}{q_{k}-q_{k}^{-1}}\big(X_{i,0}^-X_{j,0}^-+q_k^{-1}X_{j,0}^-X_{i,0}^-\big)\ ,\ \ k_{ij}^{\pm1}=K_{i,0}^{\pm}K_{j,0}^{\pm}\ .
    }
    Then there are surjective homomorphisms $U_{q_{k}}\fk{sl}_2\to \cl{B}_{ij}$. 
    Moreover, $\cl{B}_{ij}$ commutes with $\cl{B}_{ik}$ and $\cl{B}_{kj}$.
\end{lem}
\begin{proof}
    One directly checks that $e_{ij}$, $f_{ij}$, $k_{ij}$ satisfy the relations of $U_{q_{k}}\fk{sl}_2$. Thus, we have a homomorphism $U_{q_{k}}\fk{sl}_2\to U_q\fk{g}$ whose image is the subalgebra $\cl{B}_{ij}$.

    The commutativity of $\cl{B}_{ij}$ with $\cl{B}_{ik}$ and $\cl{B}_{kj}$ can also be directly checked. In particular, the commutativity of $e_{ij}$ with $e_{ik}$ (or $e_{kj}$), and of $f_{ij}$ with $f_{ik}$ (or $f_{kj}$) follows from the Serre relations in $U_q\fk{g}$.
\end{proof}
We remark, that using modules constructed in this text, one can prove that the homomorphisms in Lemma \ref{lem:uqsl2 in uqg} are isomorphisms. We do not need that fact and therefore we omit this proof.

\subsection{Drinfeld-Jimbo realization}

Let $q_{00}=1$, $q_0=q_1$, and $q_{0i}=q_{i0}=q_i$, $i=1,2,3$.

\begin{dfn}[Drinfeld-Jimbo realization]
The quantum affine superalgebra $\udj$ (at level zero) associated to $\fk{g}$, corresponding to our choice of Dynkin diagram where all nodes are fermionic, is the unital associative algebra over $\mathbb{C}$ with generators $K_i^{\pm 1}$, $X_i^{\pm}$, $i=0,1,2,3$, modulo relations: 
$$K_iK_i^{-1}=K_i^{-1}K_i=1\,,\quad K_iK_j=K_jK_i\,,\quad K_0K_1K_2K_3=1\,,$$
$$K_iX_j^{\pm}K_i^{-1}=q_{ij}^{\pm 1}\,X_j^{\pm}\,,\quad X_i^+X_j^-+X_j^-X_i^+=\D_{ij}\frac{K_i-K_i^{-1}}{q_i-q_i^{-1}}\,,\quad \big(X_i^{\pm}\big)^2=0\,,$$
$$\sum_{\sigma\in S_3}(-1)^\sigma (q_{\sigma(i)\sigma(l)}-q_{\sigma(i)\sigma(l)}^{-1})\,X_{\sigma(i)}^{\pm}X_{\sigma(j)}^{\pm}X_{\sigma(l)}^{\pm}=0\,,\quad i,j,l\in\{0,1,2,3\}\,,\ i\ne j\ne l\ne i\ ,$$
where $S_3$ denotes the symmetric group of permutations on the three-element set $\{i,j,l\}$ with the sign of $\sigma\in S_3$ denoted by $(-1)^\sigma$. 
\end{dfn}

The algebra $\udj$ has a Hopf algebra structure, with the coproduct $\Delta^{\mr{DJ}}$, given by 
\bee{
\Delta^{\mr{DJ}}(K_i^{\pm1})=K_i^{\pm1}\otimes K_i^{\pm 1}, \quad 
\Delta^{\mr{DJ}}(X_i^+)=X_i^+\otimes K_i+1\otimes X_i^+\ ,\quad \Delta^{\mr{DJ}}(X_i^-)=X_i^-\otimes 1+K_i^{-1}\otimes X_i^-\ ,\ \ i=0,1,2,3\,.
}

\begin{thm}[\cite{HSTY08}]\label{D-DJ map thm}
    There is a surjective homomorphism of algebras from $U_q\tl{\fk{g}}$ onto $\udj$ which maps $K_{i,0}^{\pm}\mapsto K_i^{\pm 1}$, $X^\pm_{i,0}\mapsto X_i^\pm$, $i=1,2,3$.
\qed
\end{thm}
Although the complete proof of injectivity is missing in the literature, it is expected that the map in Theorem \ref{D-DJ map thm} is an isomorphism. 

In the principal $\Z$-grading in algebra $U_q^{\mr{DJ}}\tl{\fk{g}}$, the grade of $K_i^{\pm 1}$ is $0$ and the grade of $X_i^{\pm}$ is $\pm1$ for $i=1,2,3$, and $\mp 3$ for $i=0$.

The shift of spectral parameter automorphism $\tau_s$, $s\in\C^\times$, for the algebra $\udj$ is given by
$$\tau_s\big(X_0^{\pm}\big) = s^{\pm1}X_0^{\pm}\,,\quad \tau_s\big(X_i^{\pm}\big) = X_i^{\pm}\,,\quad \tau_s\big(K_j^{\pm 1}\big) = K_j^{\pm 1}\,,\quad i=1,2,3\,,j=0,1,2,3.$$

The subalgebra of $U_q^{\mr{DJ}}\tl{\fk{g}}$ generated by $K_i^{\pm 1}$, $X_i^+$, $X_i^-$, $i=1,2,3$, is the finite type quantum algebra $U_q\fk{g}$ associated to $\fk{g}$. 
From now on, we will use $X_i^{\pm}, K_i^{\pm 1}$ for $X_{i,0}^{\pm}$, $K_{i,0}^{\pm}$ respectively.

\section{Representations of \texorpdfstring{$U_q\tl{\fk{g}}$}{2}}
\label{sec:reps}

\subsection{Finite-dimensional \texorpdfstring{$\fk{g}$}{-}-modules}
\label{sec:D superalgebra reps}

A $\fk{g}$-module is a $\Z_2$-graded vector space with a graded action of $\fk{g}$. 
The grade $0$ subspace is called even, and the grade $1$ subspace is called odd. 
Given a $\fk{g}$-module $V$, one trivially obtains another $\fk{g}$-module $\bar{V}$ by changing the grading of $V$, switching the even and odd spaces. 
We do not distinguish between $V$ and $\bar{V}$ as $\fk{g}$-modules.

The irreducible finite-dimensional $\fk{g}$-modules are highest weight modules, and (up to a parity shift) are classified (see \cite{K75}, \cite{J85} for details) by triples $(a,b,c)$ with $a,b,c\in\Z_{\ge 1}$ or $a=b=c=0$.

We recall the restriction of the non-trivial irreducible $\fk{g}$-modules to the even part $\fk{g}_{\ol{0}}$ of $\fk{g}$ (see \cite{J85} for details). 
For $a_1,a_2,a_3\in\Z_{\ge 0}$, denote by $[a_1,a_2,a_3]$ the $(a_1+1)(a_2+1)(a_3+1)$-dimensional representation of $\fk{g}_{\ol{0}}$ which is a tensor product $V_1\otimes V_2\otimes V_3$ of $\fk{g}_{\ol{0}}$-modules, where $V_i$ is the $(a_i+1)$-dimensional $\fk{g}_i$-module of highest weight $a_i$ and the trivial module for the other two copies of $\fk{sl}_2$.

Then, as $\fk{g}_{\ol{0}}$-modules, we have the following decomposition. 
If $a,b,c$ are not all equal, then
\eq{\label{eq:typical restriction to sl2}
L_{(a,b,c)}\cong\ & \bigg(\,\opl_{\ep_1,\ep_2,\ep_3\in\{-2,0\}}\,[a+\ep_1,b+\ep_2,c+\ep_3]\bigg) \oplus 2[a-1,b-1,c-1] \\
& \oplus \bigg(\,\opl_{\ep\in\{-3,1\}}\big([a+\ep,b-1,c-1]\oplus [a-1,b+\ep,c-1]\oplus [a-1,b-1,c+\ep]\big)\bigg)\ ,
}
In \eqref{eq:typical restriction to sl2}, any summand having a negative component is omitted. 
In addition, the multiplicity 2 of the summand $[a-1,b-1,c-1]$ is changed to $1$ if exactly one of $a,b,c$ is $1$, and to $0$ if exactly two of $a,b,c$ are $1$. 
If $a=b=c$, then 
\eq{\label{eq:atypical restriction to sl2}
L_{(a,a,a)}\cong\ & [a,a,a] \oplus [a,a,a-2] \oplus [a,a-2,a] \oplus [a-2,a,a] \oplus [a-1,a-1,a-1] \\
& \oplus [a+1,a-1,a-1] \oplus [a-1,a+1,a-1] \oplus [a-1,a-1,a+1]\ .
}
Here, any summand having a negative component is omitted. 
In addition, the summand $[a-1,a-1,a-1]$ is omitted if $a=1$. 

The module $L_{(a,b,c)}$ where $a,b,c$ are not all equal is called typical. 
The module $L_{(a,a,a)}$ is called atypical.

We choose the summand $[a,b,c]$ to be odd. 
Then the summands $\oplus_{\ep_1,\ep_2,\ep_3\in\{-2,0\}}[a+\ep_1,b+\ep_2,c+\ep_3]$ in the first direct sum in \eqref{eq:typical restriction to sl2} are also odd, and all the other summands are even. 
In the atypical case, the first four summands in \eqref{eq:atypical restriction to sl2} are odd, and the last four are even.

In particular, the graded dimension of non-trivial irreducible $\mathfrak{g}$-modules is given by
\eq{\label{eq:graded dim}
\dim L_{(a,b,c)}=
\begin{cases}
(4a^3+6a^2-\D_{a,1}\ \vert\  4a^3+6a^2-2) & \qquad a=b=c, \\
(8abc\ \vert\ 8abc) & \rm{\qquad otherwise}.  
\end{cases}
}
The $17$-dimensional module $L_{(1,1,1)}$ is the adjoint representation of $\fk{g}$.

The highest weight vector in $L_{(a,b,c)}$, with respect to our chosen all fermionic root system, is a highest weight vector of the summand $[a,b,c]$. 
Thus, the positive integers $a,b,c$ in $L_{(a,b,c)}$ correspond to the $\fk{g}_{\ol{0}}$-weight of this highest weight vector. 
The corresponding highest $\fk{g}$-weight is given by $a\omega_1+b\omega_2+c\omega_3$, where 
$$\omega_1=\frac{1}{2}(-\alpha_1,\alpha_1,\alpha_1)\ ,\quad \omega_2=\frac{1}{2}(\alpha_2,-\alpha_2,\alpha_2)\ ,\quad \omega_3=\frac{1}{2}(\alpha_3,\alpha_3,-\alpha_3)\ .$$ 
The blue, red, and green simple $\fk{g}$-roots correspond to $\fk{g}_{\ol{0}}$-weights  $(-1,1,1)$, $(1,-1,1)$, $(1,1,-1)$, respectively.

\subsection{Finite-dimensional \texorpdfstring{$U_q\fk{g}$}{-}-modules}
\label{sec:fd uqg modules}
A $U_q\fk{g}$-module $V$ is a $\Z_2$-graded vector space with a graded action of $U_q\fk{g}$. 
As in the case of $\fk{g}$-modules, we do not distinguish $V$ from the module obtained by switching this supersymmetric grading.

If the commuting operators $K_1$, $K_2$, $K_3$ can be diagonalized simultaneously, then their simultaneous eigenvalues are called weights, and the corresponding eigenspaces the weight spaces. 
The vectors in a weight space are called weight vectors.

We say that the $\fk{g}_{\ol{0}}$-weight of $v\in V$ is $(a,b,c)$, if $K_2K_3\,v=q_1^a\,v$, $K_1K_3\,v=q_2^b\,v$, $K_1K_2\,v=q_3^c\,v$, cf. Lemma \ref{lem:uqsl2 in uqg}. 

A weight vector $v$ is called singular if $X_i^+\,v=0$, $i=1,2,3$. 

A $U_q\fk{g}$-module $V$ is called a highest weight module if $V$ is a direct sum of weight spaces, and there exists a singular vector $v\in V$ such that $U_q\fk{g}\,v=V$. 
The weight of $v$ is called the highest weight of $V$.

The finite-dimensional irreducible $U_q\fk{g}$-modules are highest weight modules. 
The highest weights of irreducible finite-dimensional modules are classified, see \cite{AYY15} for details, and have the form 
\eq{\label{eq:highest weights of fd uqg}
\big(\ve_1\,\boldsymbol{\mr{i}}^\eta\,q_1^{-a/2}q_2^{b/2}q_3^{c/2},\, \ve_2\,\boldsymbol{\mr{i}}^\eta\,q_1^{a/2}q_2^{-b/2}q_3^{c/2},\, \ve_3\,\boldsymbol{\mr{i}}^\eta\,q_1^{a/2}q_2^{b/2}q_3^{-c/2}\big)
}
where $\ve_i\in\{1,-1\}$, $\boldsymbol{\mr{i}}=\sqrt{-1}$, $\eta\in\{0,1\}$, and $a,b,c$ are either all in $\Z_{\ge 1}$ or all $a=b=c=0$ and $\eta=0$ .
Here we fix a square root of $q_1$, $q_2$ so that $q_1^{1/2}$, $q_2^{1/2}$ are well-defined. 
Then $q_3^{1/2}=(q_1^{1/2}q_2^{1/2})^{-1}$. 

A highest weight irreducible $U_q\fk{g}$-module is called a type-$\boldsymbol{\mr{1}}$, respectively type-$\boldsymbol{\mr{i}}$, module if in its highest weight in \eqref{eq:highest weights of fd uqg}, we have $\ve_1=\ve_2=\ve_3=1$ and $\eta=0$, respectively $\eta=1$.

Let  $\C_\ve$ be one-dimensional module such that $K_i$ acts by $\ve_i$ and $X_i^\pm$ acts by zero, $i=1,2,3$. We call eight modules $\C_\ve$ the sign modules.

Any irreducible highest weight $U_q\fk{g}$-module can be obtained from a type-$\boldsymbol{\mr{1}}$ or type-$\boldsymbol{\mr{i}}$ module by tensoring with a sign module.

\medskip

The irreducible type-$\boldsymbol{\mr{1}}$ $U_q\fk{g}$-modules are in one-to-one correspondence with irreducible highest weight $\fk{g}$-modules $L_{(a,b,c)}$, see \cite{G07}. 
We denote the corresponding irreducible $U_q\fk{g}$-module also by $L_{(a,b,c)}$. 
Moreover, by \cite{G07}, the dimensions of the corresponding weight spaces of the $U_q\fk{g}$-module $L_{(a,b,c)}$ and of the $\fk{g}$-module $L_{(a,b,c)}$ are the same. In particular, the formulas for characters of the $\fk{g}$-modules $L_{(a,b,c)}$ in \eqref{eq:typical restriction to sl2} and \eqref{eq:atypical restriction to sl2} also apply to the $U_q\fk{g}$-modules $L_{(a,b,c)}$.

In the supersymmetric types, the category of finite-dimensional $U_q\fk{g}$-modules is not semi-simple.
In particular, it was computed in \cite{DM26} that 
\eq{\label{D17 tensor2}
L_{(1,1,1)}^{\otimes 2} \cong \big(L_{(1,1,1)} + L_{(2,2,2)} + L_{(1,1,1)}\big)\oplus L_{(3,1,1)} \oplus L_{(1,3,1)} \oplus L_{(1,1,3)} \oplus L_{(0,0,0)} \ .
}
Here, the first direct summand $\big(L_{(1,1,1)} + L_{(2,2,2)} + L_{(1,1,1)}\big)$ is an indecomposable module of dimension $144$. 
This indecomposable module has a submodule of dimension $127$, given by $\big(L_{(2,2,2)} + L_{(1,1,1)}\big)$. 
This $127$-dimensional submodule is itself indecomposable with a $17$-dimensional submodule isomorphic to $L_{(1,1,1)}$. 

The characters of type-$\boldsymbol{\mr{i}}$ $U_q\fk{g}$-modules can be computed using Theorem 1.1 in \cite{Ya21}. 
In particular, all type-$\boldsymbol{\mr{i}}$ $U_q\fk{g}$-modules are typical and the dimension of the type-$\boldsymbol{\mr{i}}$ $U_q\fk{g}$-module corresponding to $a,b,c\in\Z_{\ge 1}$ is $16abc$.

\medskip

In Figure \ref{fig:D e-f action} below, we show the $17$-dimensional type-$\boldsymbol{\mr{1}}$ and the $16$-dimensional type-$\boldsymbol{\mr{i}}$ $U_q\fk{g}$-modules corresponding to $a=b=c=1$. 

Figure \ref{fig:type1 17} shows the coefficients of the action of $X_i^-$ in type-$\boldsymbol{\mr{1}}$ in the basis $\{v_i\}_{i=1}^{17}$. In this case, we let $\ol i=i$ for $i\in\{8,9,10\}$ and $\ol i=18-i$ otherwise. 

Figure \ref{fig:typei 16} shows the coefficients of the action of $X_i^-$ in type-$\boldsymbol{\mr{i}}$ in the basis $\{w_i\}_{i=1}^{16}$. In this case, we let $\ol i=i$ for $i\in\{8,9\}$ and $\ol i=17-i$ otherwise. 

The triple $(\la_1,\la_2,\la_3)$ next to each vector corresponds to the $\fk{g}_{\ol 0}$-weight of that vector. We have, for example, $k_{23}\,v=q_1^{\la_1}v$ in type-$\boldsymbol{\mr{1}}$ and $k_{23}\,w=-q_1^{\la_1}w$ in type-$\boldsymbol{\mr{i}}$.

We use the color blue for $X_1^-$, red for $X_2^-$, and green for $X_3^-$. 
For example, in type-$\boldsymbol{\mr{i}}$, $X_3^-\,w_5=q_2\,w_8+q_2^{-1}\,w_9$. 
If a coefficient is not shown on an arrow, then it is one.

Let $|k|$ be the parity of the vector $v_k$ or $w_k$. 
Then $|k|=1$ if and only if $k$ or $\bar k$ is in $\{1,5,6,7\}$.

The action of $X_i^+$ is obtained from the action of $X_i^-$ as follows. 

In type-$\boldsymbol{\mr{1}}$, the coefficient of $v_k$ in $(q_i-q_i^{-1})X_i^+\,v_j$ is $(-1)^{|k|}$ times the coefficient of $v_{\ol k}$ in $X_i^-\,v_{\ol j}$. 

In type-$\boldsymbol{\mr{i}}$, the coefficient of $w_k$ in $(q_i-q_i^{-1})X_i^+\,w_j$ is $\boldsymbol{\mr{i}}\,(-1)^{|j|}\,\ve_j\ve_k$ times the coefficient of $w_{\ol k}$ in $X_i^-\,w_{\ol j}$, where $\ve_j=-1$ if $j\in\{9,10,11,12,16\}$ and $+1$ otherwise.  

\begin{figure}[htbp]
    \centering
\begin{subfigure}{0.49\textwidth}
\centering
\ddia{column sep=10pt}{
\& v_1(1,1,1)\ar[ld, blue]\ar[d, red]\ar[rd, mygreen] \& \\
v_{2}(2,0,0)\ar[rd, mygreen,"\xi_1",pos=0.9]\ar[d,red,"\xi_1"] \& v_3(0,2,0)\ar[ld, blue, "\xi_2", pos=0.75]\ar[rd, mygreen, "\xi_2", pos=0.9] \& v_4(0,0,2)\ar[ld, blue, "\xi_3", pos=0.75] \ar[d, red, "\xi_3", pos=0.5] \\
v_5(1,1,-1)\ar[rrd, mygreen] \& v_6(1,-1,1)\ar[d, red] \& v_7(-1,1,1)\ar[lld, blue]\\
v_8(0,0,0)\ar[rrd, mygreen, "\xi_2"', pos=1] \ar[rd, red, "\xi_3"', pos=-0.1] \& v_9(0,0,0)\ar[ld, blue, "\xi_3"', pos=0.9] \ar[rd, mygreen, "\xi_1",pos=0.9] \& v_{10}(0,0,0)\ar[lld, blue, "\xi_2", pos=1] \ar[ld, red,"\xi_1",pos=-0.1] \\
v_{\overline{7}}(1,-1,-1)\ar[rd, mygreen]\ar[d, red] \& v_{\overline{6}}(-1,1,-1)\ar[rd, mygreen]\ar[ld, blue] \& v_{\overline{5}}(-1,-1,1)\ar[d, red] \ar[ld, blue] \\
v_{\overline{4}}(0,0,-2)\ar[rd, mygreen, "\xi_3"] \& v_{\overline{3}}(0,-2,0)\ar[d, red, "\xi_2"] \& v_{\overline{2}}(-2,0,0)\ar[ld, blue, "\xi_1"] \\
\& v_{\overline{1}}(-1,-1,-1) \&
}
\caption{The $17$-dimensional type-$\boldsymbol{\mr{1}}$ $U_q\fk{g}$-module.\\
Here $\xi_i=q_i-q_i^{-1}$ and $\ol j=18-j$ for barred indices.}
\label{fig:type1 17}
\end{subfigure}
\hfill
\begin{subfigure}{0.49\textwidth}
\centering
\ddia{column sep=10pt}{
\& w_1(1,1,1)\ar[ld, blue]\ar[d, red]\ar[rd, mygreen] \& \\
w_{2}(2,0,0)\ar[rd, mygreen,"\zeta_1",pos=0.9]\ar[d,red,"-\zeta_1"] \& w_3(0,2,0)\ar[ld, blue, "\zeta_2", pos=0.8]\ar[rd, mygreen, "-\zeta_2", pos=0.85] \& w_4(0,0,2)\ar[ld, blue, "-\zeta_3", pos=0.8] \ar[d, red, "\zeta_3", pos=0.5] \\
w_5(1,1,-1)\ar[d,mygreen,"q_2"']\ar[rrd, mygreen,"q_2^{-1}"',pos=0.7] \& w_6(1,-1,1)\ar[ld, red,"q_3^{-1}"',pos=0.8] \ar[rd,red,"q_3",pos=0.7] \& w_7(-1,1,1)\ar[lld, blue] \ar[d,blue] \\
w_8(0,0,0)\ar[rrd, mygreen, "q_2^{-1}", pos=0.3] \ar[rd, red, "q_3"', pos=0.3] \ar[d, blue] \& \& w_9(0,0,0)\ar[lld, blue, "-1"', pos=0.2] \ar[ld, red, "-q_3^{-1}", pos=0.25] \ar[d, mygreen, "-q_2"] \\
w_{\overline{7}}(1,-1,-1)\ar[rd, mygreen]\ar[d, red, "-1"] \& w_{\overline{6}}(-1,1,-1)\ar[rd, mygreen, "-1", pos=0.85]\ar[ld, blue] \& w_{\overline{5}}(-1,-1,1)\ar[d, red] \ar[ld, blue, "-1", pos=0.8] \\
w_{\overline{4}}(0,0,-2)\ar[rd, mygreen, "\zeta_3"] \& w_{\overline{3}}(0,-2,0)\ar[d, red, "\zeta_2"] \& w_{\overline{2}}(-2,0,0)\ar[ld, blue, "\zeta_1"] \\
\& w_{\overline{1}}(-1,-1,-1) \&
}
\caption{The $16$-dimensional type-$\boldsymbol{\mr{i}}$ $U_q\fk{g}$-module.\\ Here $\zeta_i=q_i+q_i^{-1}$ and $\ol j=17-j$ for barred indices.}
\label{fig:typei 16}
\end{subfigure}
\caption{Type-$\boldsymbol{\mr{1}}$ and Type-$\boldsymbol{\mr{i}}$ $U_q\fk{g}$-modules corresponding to $a=b=c=1$.}
\label{fig:D e-f action}
\end{figure}

\subsection{Highest \texorpdfstring{$\ell$}{-}-weight \texorpdfstring{$U_q\tl{\fk{g}}$}{2}-modules} 
\label{sec:udr reps}

Let $V$ be a $U_q\tl{\fk{g}}$-module. 

Let $\G_i^{\pm}(z)=\sum_{\pm r\geq 0} \G_{i,r}^\pm z^{-r}\in\C[\![z^{\mp 1}]\!]$, $\G_{i,r}^{\pm}\in \C$ with $\G_{i,0}^+\G_{i,0}^-=1$,  $i=1,2,3$, be formal power series in $z^{\mp 1}$.

Let $\G=\big(\G_1^{\pm}(z),\G_2^{\pm}(z),\G_3^{\pm}(z)\big)$.

A non-zero vector $v\in V$ is called an $\ell$-weight vector of $\ell$-weight  $\G$ if 
$$K_i^{\pm}(z)\,v=\G_i^{\pm}(z)\,v\ ,\qquad i=1,2,3.$$

A non-zero vector $v\in V$ is called a generalized $\ell$-weight vector with generalized $\ell$-weight  $\G$ if there exists a positive integer $l$ such that 
$$(K_i^{\pm}(z)-\G_i^{\pm}(z))^l\,v=0\ ,\qquad i=1,2,3\ .$$
The subspace of $V$ spanned by all vectors of generalized $\ell$-weight $\G$ is denoted by $V[\G]$.
If $V[\G]\neq 0$, we say that $\G$ is an $\ell$-weight of $V$ .

An $\ell$-weight vector $v\in V$ is called $\ell$-singular if  $X_i^+(z)\,v=0\,,\quad i=1,2,3.$

The module $V$ is called a highest $\ell$-weight module if there exists an $\ell$-singular vector $v\in V$ such that $\udr\, v=V$. 
In this case, the $\ell$-weight of $v$ is called the highest $\ell$-weight of $V$. 
We denote the unique irreducible highest $\ell$-weight module of highest $\ell$-weight $\G$ by $L_{\G}$ and the highest weight vector of $L_\G$ by $v_{\G}$.

A non-zero vector $v\in V$ is called a weight vector of weight $\la=(\la_1,\la_2,\la_3)$, $\la_i\in\C^\times$, if $K_{i,0}^+\,v=\la_i\, v$, $i=1,2,3$. 
The subspace spanned by all vectors of weight $\la$ is called the $\la$-weight space of $V$.
A module $V$ is called weighted if $V$ is a direct sum of weight spaces and each weight space is finite-dimensional. 
All modules in this paper are weighted. 

We say that the $\fk{g}_{\ol{0}}$-weight of $v\in V$ is $(a,b,c)$, if $k_{23}\,v=q_1^a\,v$, $k_{13}\,v=q_2^b\,v$, $k_{12}\,v=q_3^c\,v$, where $k_{ij}$ are as in Lemma \ref{lem:uqsl2 in uqg}.

A rational function $f(z)$ is called balanced if $f(z)$ is regular at $z=0,\infty$, and $f(0)f(\infty)=1$. In particular, the degree of a balanced rational function is zero.

For a rational function $f(z)$ we denote by $(f(z))^+$ the expansion of $f(z)$ at $z=\infty$ and
by $(f(z))^-$ the expansion of $f(z)$ at $z=0$.

The $\ell$-weight $\gamma$ is called rational if for $i=1,2,3$, $\gamma_i^\pm(z)=(\gamma_i(z))^\pm$ are  the expansions in $z^{\mp 1}$, of a balanced rational function $\gamma_i(z)$. 

\begin{lem}
\label{lem:highest l-weights are deg zero}
    The module $L_\gamma$ is weighted if and only if the highest $\ell$-weight $\gamma$ is rational.
\end{lem}
\p{
The proof is the same as in the even case. 
See Theorem 3.6 in \cite{MY14}.
}  

Given zeros and poles, the normalization of the rational $\ell$-weight $\G$ is given by the condition that $\G_i$ are balanced. 
However,  $\G_i$ is balanced if and only if $-\G_i$ is balanced and $\G_i$ is reconstructed only up to a sign. 

The choice of sign is not very important. 
Indeed, given the choice of three signs $\ve=(\ve_1,\ve_2,\ve_3)\in \{-1,1\}^{\times 3}$, there exists a one-dimensional $\udr$-module $\C_\ve$ such that $K_i^{\pm}(z)$ acts by $\ve_i$ and $X_i^{\pm}(z)$ acts by zero, $i=1,2,3$.  
Then we have $L_{(\G_1,\G_2,\G_3)}\cong L_{(\ve_1\G_1,\ve_2\G_2,\ve_3\G_3)}\otimes \C_\ve$. 

However, if $\G_i(\infty)\in q_1^{\Z}\,q_2^{\Z}\cup -q_1^{\Z}\,q_2^{\Z}$, one can choose the sign in a canonical way. 
In Lemma \ref{integer power lem}, we show that this is the case if $L_{\G}$ is finite-dimensional.
Therefore, we say that a finite-dimensional $\udr$-module $L_{\G}$ is a type-$\boldsymbol{\mr{1}}$ module if $\G_i(\infty)\in q_1^{\Z}\,q_2^{\Z}$, $i=1,2,3$.

\medskip

Let $\cl{R}$ be the abelian group of triples of balanced rational functions with the multiplication defined component-wise. Let $\Z[\cl{R}]$ be the integral group ring over the group $\cl{R}$.

For $i=1,2,3$ and $s\in\C^\times$, the $i$-th affine root $A_{i,s}\in\cl{R}$ is a triple of balanced rational functions given by $\big(A_{i,s}\big)_i(z)=1$ and for $\{i,j,k\}=\{1,2,3\}$, $\big(A_{i,s}\big)_j(z)=q_k(1-sq_k^{-1}/z)/(1-sq_k/z)$.

Let $\mr{1}_s^t$, $\mr{2}_s^t$, $\mr{3}_s^t$ be the (fundamental) triples of balanced rational functions given by 
$$\mr{1}_s^t=\bigg(\sqrt{\frac{s}{t}}\ \frac{1-t/z}{1-s/z},1,1\bigg)\ ,\quad \mr{2}_s^t=\bigg(1,\sqrt{\frac{s}{t}}\ \frac{1-t/z}{1-s/z},1\bigg) \ ,\quad \mr{3}_s^t=\bigg(1,1,\sqrt{\frac{s}{t}}\ \frac{1-t/z}{1-s/z}\bigg)\ ,\quad s,t\in\C^\times\ .$$ 
Here if $\sqrt{s/t}\in q_1^{\Z}\,q_2^{\Z}\cup -q_1^{\Z}\,q_2^{\Z}$, then we choose $\sqrt{s/t}\in q_1^{\Z}\,q_2^{\Z}$. 
Thus, the affine roots $A_{i,s}$, $i\in\{1,2,3\}$, $s\in \C^\times$, are given by
\eq{\label{eq:affine roots}
        A_{1,s} = \mr{2}_{sq_3}^{sq_3^{-1}}\,\mr{3}_{sq_2}^{sq_2^{-1}} \ ,\quad 
        A_{2,s} = \mr{1}_{sq_3}^{sq_3^{-1}}\,\mr{3}_{sq_1}^{sq_1^{-1}} \ ,\quad 
        A_{3,s} = \mr{1}_{sq_2}^{sq_2^{-1}}\,\mr{2}_{sq_1}^{sq_1^{-1}}\ .
}

Note that since the Cartan matrix is non-degenerate, a product of the form $A_1^{n_1}...A_k^{n_k}$, where $A_1,\dots A_k$ are distinct affine roots and $n_1,\dots, n_k\in\Z$, is a trivial triple $(1,1,1)$ if and only if $n_1=\dots= n_k=0$. 

The variables $\mr{1}_s^t, \mr{2}_s^t, \mr{3}_s^t$ are defined only up to a sign of nontrivial coordinate, but affine roots are uniquely defined. 
In this paper we use variables $\mr{1}_s^t, \mr{2}_s^t, \mr{3}_s^t$ only to write the sums of the form $\chi=m^++\sum_i m_i$, where $m_i\in\cl{R}$ and for each $i$, $m^+/m_i$ is a product of $n_i$ affine roots. 
In this sum one can choose the signs of coordinates for $m^+$ arbitrarily and the sign of all terms is always chosen accordingly applying the affine roots. 
We also allow infinite sums with the condition that $n_i\to\infty$ as $i\to \infty$. 
We denote the set of such sums with the signs fixed, by $\hat\Z[\cl{R}]$. Clearly, $\hat\Z[\cl{R}]$ is closed with respect to multiplication.

Note that $\cl{R}$ is generated by $\mr{1}_s^t, \mr{2}_s^t, \mr{3}_s^t$. 
Working in $\hat\Z[\cl{R}]$ we can use trivial relations, e.g. $\mr{1}_{s_1}^{t_1} \mr{1}_{s_2}^{t_2}=\mr{1}_{s_1}^{t_2} \mr{1}_{s_2}^{t_1}$. 
We use notation $\mr {1}_{s_1,s_2,s_3}^{t_1,t_2,t_3}=\mr {1}_{s_1}^{t_1} \mr{1}_{s_2}^{t_2} \mr{1}_{s_3}^{t_3}$, $\mr {2}_{s_1,s_2}^{t_1,t_2}=\mr {2}_{s_1}^{t_1} \mr{2}_{s_2}^{t_2}$, etc. 
Thus, for example $\mr {1}_{s_1,s_2,s_3}^{t_1,t_2,t_3}\mr{3}_{s_4}^{t_4}$ is the unique (up to signs of coordinates) triple of balanced rational functions such that the first one has zeros at $z=t_1,t_2,t_3$ and poles at $z=s_1,s_2,s_3$, the second one is 1 and the third one has zero at $z=t_4$ and pole at $z=s_4$.

Let $V$ be a weighted $\udr$-module.

\begin{lem}
\label{lem:l-weights are deg zero}
    Let $i\in\{1,2,3\}$ and $\G^{(1)}$, $\G^{(2)}$ be distinct $\ell$-weights of $V$. 
    If $V[\G^{(2)}]\cap \Big({\rm{span}}\{ X_{i,m}^{\pm}V[\G^{(1)}]\}_{m\in\Z}\Big)\ne\{0\}$, then $\G^{(2)}=A_{i,s}^{\pm 1}\G^{(1)}$ for some $s\in\C^\times$. 
\p{
The proof is the same as in the even case. 
See Proposition 3.8 in \cite{MY14}.
}
\end{lem}
In particular, all $\ell$-weights of all finite-dimensional modules and of $L_\G$ with rational $\G$ are rational.  
Moreover, we have the following lemma.

\begin{lem}\label{lem:finite product of affine roots}
    If $\gamma'$ is an $\ell$-weight of $L_\gamma$, then $\gamma/\gamma'$ is a finite product of affine roots.
\end{lem}
\begin{proof}
We have $L_\gamma=U^-v_\G$, see \eqref{eq:triangular}. 
Therefore, the lemma follows from Lemma \ref{lem:l-weights are deg zero}.
\end{proof}

In this paper, we consider only modules whose $\ell$-weights are all rational.

Let $V$ be a weighted module, generated by an $\ell$-singular vector.
The $q$-character of $V$ is the formal sum of all generalized $\ell$-weights of $V$ multiplied by their dimensions,
$$\chi_q(V):=\sum_{\G\in\cl{R}}\dim V[\G]\,\G\,\in\,\hat\Z[\cl{R}]\ .$$

The pullback of $V$ by the shift of spectral parameter automorphism $\tau_s$, $s\in\C^\times$, gives a one-parameter family of $\udr$-modules, denoted by $V(s)$.
The $q$-character of $V(s)$ is obtained by shifting $\chi_q(V)$ with $s$, that is, $\mr{i}_{t_1}^{t_2}\mapsto \mr{i}_{t_1s}^{t_2s}$, $i=1,2,3$. 

If $V\otimes W$ is defined and generated by a highest $\ell$-weight vector, then $\chi_q(V\otimes W)=\chi_q(V)\chi_q(W).$

We say $V$ is prime if $\chi_q(V)$ is not a product of $q$-characters of non-trivial (of dimension more than one) $\udr$-modules. 
If $V$ is irreducible but not prime then we expect $V$ to be a tensor product of irreducible modules. 
However, one may need to use Drinfeld-Jimbo realization and $\Delta^{\mr{DJ}}$, if $\Delta$ is not well-defined.

A highest $\ell$-weight $\udr$-module $V$ is said to be thin if it has a basis of $\ell$-weight vectors with distinct $\ell$-weights. 
Equivalently, $V$ is thin if for all $\ell$-weights $\G$ of $V$, we have $\dim V[\G]=1$. 

Let $V$ be a thin $\udr$-module. 
Choose a basis $v_j$ of $V$ consisting of $\ell$-weight vectors. 
Let $\gamma^{(j)}$ be the $\ell$-weight of $v_j$.
\begin{lem}
\label{lem:matrix coefficients}
The matrix coefficients of $X_i^\pm(z)$ between $v_j$ and $v_k$ have the form $c\,\delta(s/z)$, where $c\in\C$, $s\in\C^\times$. 

For each pole $s$ of $\G_i^{(j)}$ we have a non-zero matrix coefficient of the form $c\,\delta(s/z)$ between $v_j$ and some $v_k$ for at least one of the currents $X_i^+(z)$, $X_i^-(z)$.

If $c\neq 0$, then $\G^{(k)}=A_{i,s}^{\pm 1}\G^{(j)}$. 
\p{
The proof is the same as in the even case. 
See Proposition 3.1 in \cite{Y15}.
}
\end{lem}

Following \cite{FJM22}, we call the collection of scalars in front of the delta functions in the matrix coefficients of $X^\pm(z)$ the supplement for $V$. 
The supplement depends on the normalization of the basic $\ell$-weight vectors.

\begin{cor}\label{cor:poles of thin modules}
    The poles  of the $\ell$-weights of a thin $\udr$-module $V$ are simple.
\p{
The statement follows from Lemma \ref{lem:matrix coefficients} and the $X_i^+$, $X_i^-$ relation. 
Indeed, the difference of expansions at $0$ and $\infty$ of a rational function with non-simple poles contains a derivative of a delta function. 
However, by Lemma \ref{lem:matrix coefficients} the matrix coefficients of $X_i^\pm(z)$ are delta functions. 
Therefore, if an $\ell$-weight has a non-simple pole, the  $X_i^+$, $X_i^-$ relation cannot be satisfied.
}
\end{cor}

\section{\texorpdfstring{$q$}{-}-characters of thin \texorpdfstring{$\udr$}{-}-modules}
\label{sec:qchars}

In this section we show that the FM algorithm of \cite{FM01} allows us to determine in a purely combinatorial way if a highest $\ell$-weight module $L_\G$ is thin. 
If $L_\G$ is thin, then the FM algorithm gives an explicit description of $L_\G$ in the form of a basis and the formulas for the action.

\subsection{The FM algorithm for thin modules}
Let $\gamma=(\G_1(z),\G_2(z),\G_3(z))\in\cl R$ be a triple of balanced rational functions. 
Suppose $\G_i(z)$ has a simple pole at $z=s$. 
Then we call $\G A^{-1}_{i,s}\in\cl R$ the expansion of $\gamma$ at $z=s$ in the $i$-th direction, cf. Lemma \ref{lem:matrix coefficients}.

Note that the $i$-th component of $\G A^{-1}_{i,s}$ still has a simple pole at $z=s$. 
We mark this pole as expanded.

Let $\G\in \cl R$ be a triple of balanced rational functions. 
We define a set FM$(\G)\subset \cl R$, which we call the FM expansion, or simply expansion, of $\G$ recursively as follows. 
Let $\mr{FM}_0(\G)=\{\G\}$ with no marked poles. 
Given  a finite subset $\mr{FM}_{n-1}(\G)\subset \cl R$ with some poles marked as expanded, let $\mr{FM}_{n}(\G)\subset \cl R$ be the set of all distinct triples of balanced rational functions obtained by an expansion of a non-expanded pole of an element in $\mr{FM}_{n-1}(\G)$. 
Note that an element of $\mr{FM}_{n}(\G)$ can be obtained by expanding several different elements in $\mr{FM}_{n-1}(\G)$. 
Let $\G'\in \mr{FM}_{n}(\G)$ and $z=s$ be a pole of $\G'_i(z)$. 
We call this pole expanded if and only if $\G'$ is obtained from an element in $\mr{FM}_{n-1}(\G)$ by expansion of pole $z=s$ in the $i$-th direction.

If there exists $\G'\in\mr{FM}_{n}(\G)$ and $i\in\{1,2,3\}$ such that $\G'_i(z)$ has a pole that is not simple, we say that FM$_{n+1}(\G)$ is not defined, cf. Corollary \ref{cor:poles of thin modules}. 
In this case  FM$(\G)$ is not defined.

If FM$_{n}(\G)$ are defined for all $n\in\Z_{\geq 0}$, we set FM$(\G)=\cup_{n=0}^\infty \mr{FM}_n(\G)$.

\medskip

Recall that the affine roots are algebraically independent. 
Therefore, for $n\neq m$,  FM$_n(\G)\cap \mr{FM}_m(\G)=\varnothing$.

If for some $n$ all poles of $\mr{FM}_{n}(\G)$  are expanded, then $\mr{FM}_{n+1}(\G)=\varnothing$ and FM$(\G)$ is a finite set.

Note that for any $\G'\in \mr{FM}_n(\G)$ the ratio $\G/\G'$ is a product of exactly $n$ affine roots, cf. Lemma \ref{lem:finite product of affine roots}.

Recall that any triple of balanced rational functions is a monomial in variables $\mr{i}^t_s$, $s,t\in\C^\times$, $i=1,2,3$. 
When FM$(\G)$ is well-defined, we will denote by $\chi_q^{\mr{FM}}(\G)$ the formal series whose monomials are the elements of FM$(\G)$ and the coefficient of each monomial is $1$.

We define a directed colored graph structure on the set FM$(\G)$. 
The vertices of the graph are the elements of FM$(\G)$. 
There is a directed edge  of color $i\in\{1,2,3\}$ and content $s\in\C^\times$, from $\G'$ to $\G''$ if and only if $\G''$ is an expansion of $\G'$ at $z=s$ in the $i$-th direction. 
We call this colored directed graph the graph of $\G$ and denote it by $G(\G)$. 
Note that $G(\G)$ is connected as a graph.

Each edge of $G(\G)$ corresponds to an affine root. 
We denote the set of all distinct affine roots corresponding to edges by $G_E(\G)$ and call the elements of $G_E(\G)$ the edges.
We often use a notation $\Box$ for an edge in $G_E(\G)$. 
In this notation, we denote the color and content of an edge $\Box$ by $c(\Box)$ and $p(\Box)$, respectively.

Let $P$ be a directed path from $\G$ to $\G'$. 
We say that a box $\Box$ is in $\G'$, $\Box\in\G'$, if $\Box$ is an edge in $P$. 
Since the affine roots are algebraically independent, this definition does not depend on the choice of $P$. 
Then we have
$$
\G'=\G\prod_{\Box\in\G'} A^{-1}_{c(\Box),p(\Box)}.
$$

We also use the conventions $\G'\setminus\Box =\G' A_{c(\Box),p(\Box)}$, and $\G'\sqcup\Box=\G' A_{c(\Box),p(\Box)}^{-1}$.

\subsection{Well-defined FM expansions and thin modules}

Let $\G\in\cl{R}$ be a triple of balanced rational functions.

We make the following assumptions on FM$(\G)$. Given $\G'\in\mr{FM}(\G)$, write $\G'=\G\prod_{k=1}^n A_{i_k,s_k}^{-1}$. 
\begin{enumerate}[label=(A\arabic*), ref=(A\arabic*)]
\item \label{assumption:A1} For any $\G'\in\mr{FM}(\G)$,  $(i_k,s_k)$ are distinct.
\item \label{assumption:A2} For any $\G'\in\mr{FM}(\G)$, and for $j_k\in\{1,2,3\}$ such that $j_k\ne i_k$, there is no pole of $\G'$ of color $j_k$ at $s_kq_{i_kj_k}$, $k=1,\dots,n$.
\item \label{assumption:A3} There exists a total order on the set of edges $G_E(\G)$ such that for $i,j\in\{1,2,3\}$, $i\ne j$, every box of color $i$ and content $s$ is smaller than the box of color $j$ and content $sq_{ij}^{-1}$.
\end{enumerate}

The assumption \ref{assumption:A2} simply means that $\G'$ does not have a pole at the zeros of $A_{i_k,s_k}^{-1}$. 

Note that $\big(A_{i,s}^{-1}(z)\big)_j$ has a pole at $z=sq_{ij}^{-1}$. 
Thus, assumption \ref{assumption:A3} implies that if a box of color $i$ has a pole of color $j$ at $z=t$, then it is smaller than the box of color $j$ and content $t$.

\medskip

For $\G'\in\mr{FM}(\G)$, let $\varepsilon_{in}(\G')$ be the set of all edges in $G(\G)$ incoming to $\G'$, and $\ve_{out}(\G')$ the set of all edges in $G(\G)$ outgoing from $\G'$. 

For $\Box\in\ve_{in}(\G')$ or $\Box\in\ve_{out}(\G')$, let $n^\Box_{\G'}$ be the cardinality of the set $\{\Box'\in \G':\Box'>\Box\}$. 

For $\Box\in\ve_{in}(\G')$, respectively $\Box\in\ve_{out}(\G')$, let $\varphi_{\G'}^{<\Box}$, respectively $\varphi_{\G'}^{>\Box}$, be complex numbers given by 
\begin{subequations}
\label{eq:supplement formulas}
\begin{align}
& \varphi_{\G'}^{<\Box}=(-1)^{n_{\G'}^\Box}\res_{z=p(\Box)}\, \G_{c(\Box)}(z) \prod_{\Box'\in\G':\Box'<\Box}\Big(A_{c(\Box'), p(\Box')}^{-1}(z)\Big)_{c(\Box)}\frac{dz}{z}\,, \\
& \varphi_{\G'}^{>\Box}=(-1)^{n_{\G'}^\Box}\prod_{\Box'\in\G':\Box'>\Box}\Big(A_{c(\Box'),p(\Box')}^{-1}(p(\Box))\Big)_{c(\Box)}\ .
\end{align}
\end{subequations}

\begin{lem}
\label{lem:coeffs are nonzero}
    Suppose that FM$(\G)$ is well-defined and satisfies the assumptions \ref{assumption:A1}, \ref{assumption:A2}, \ref{assumption:A3}. 
    Then for $\G'\in\mr{FM}(\G)$ and $\Box\in\ve_{in}(\G')$, respectively $\Box\in\ve_{out}(\G')$, $\varphi_{\G'}^{<\Box}$, respectively $\varphi_{\G'}^{>\Box}$, is well defined and nonzero.
\end{lem}
\begin{proof}
    First, suppose $\Box\in\ve_{out}(\G')$. 
    In the product $\varphi_{\G'}^{>\Box}$, we get an undefined factor if $p(\Box)$ is a pole of $A_{c(\Box'),p(\Box')}^{-1}$ for some $\Box'>\Box$, that is, $p(\Box)=q_k^{-1}p(\Box')$, where $k$ is distinct from $c(\Box')$ and $c(\Box)$. 
    But, by assumption \ref{assumption:A3}, the box $\Box'$ is smaller than any box of color $c(\Box)\ne c(\Box')$ and content $q_k^{-1}p(\Box')=p(\Box)$. 
    Therefore, $\varphi_{\G'}^{>\Box}$ is well-defined.

    By assumption \ref{assumption:A2}, $\varphi_{\G'}^{>\Box}$ is nonzero.
    
    Now, suppose $\Box\in\ve_{in}(\G')$. 
    Then $\Box\in\ve_{out}(\G'\setminus\Box)$. 
    By assumption \ref{assumption:A1}, we have 
    $$\varphi_{\G'}^{<\Box}\varphi_{\G'\setminus\Box}^{>\Box}=\big(A_{c(\Box),p(\Box)}(p(\Box))\big)_{c(\Box)}\,\res_{z=p(\Box)}\G'_{c(\Box)}(z)\,dz/z=\res_{z=p(\Box)}\G'_{c(\Box)}(z)\,dz/z\ne 0\,,$$ 
    since $\G'$ has a simple pole at $z=p(\Box)$. 
    Then $\varphi_{\G'}^{<\Box}$ is well-defined and nonzero since $\varphi_{\G'\setminus\Box}^{>\Box}$ is well-defined and nonzero.
\end{proof}

\begin{thm} \label{q char of thin modules}
    Suppose that FM$(\G)$ is well-defined and satisfies the assumptions \ref{assumption:A1}, \ref{assumption:A2}, \ref{assumption:A3}. 
    Then $L_\G$ is thin and $\chi_q(L_{\G})=\chi_q^{\mr{FM}}(\G)$.
\end{thm}
\begin{proof}
The proof is the same as in \cite{JM24}
\footnote{The paper \cite{JM24} deals with quantum toroidal $\mathfrak{gl}_2$. 
We note that \ref{assumption:A1} and \ref{assumption:A2} may not hold for the highest $\ell$-weight thin modules over quantum toroidal algebras.}. 
Here we adjust the proof for the case of D$_{2\vert 1;\A}$.

Let $V$ be a vector space with a basis $\{\ket{\G'}\}_{\G'\in\mr{FM}(\G)}$. 
We define a $\udr$-action on $V$ as follows. 
For $i=1,2,3$,
\begin{subequations}
\label{eq:action formulas}
\begin{align}
K_i^\pm(z)\,\ket{\G'}&\ = (\G'_i(z))^\pm\,\ket{\G'}\,,\\
X_i^+(z)\,\ket{\G'}&\ = \sum_{\Box\in\ve_{in}(\G'):c(\Box)=i}\frac{\varphi_{\G'}^{<\Box}}{q_i-q_i^{-1}}\,\D(p(\Box)/z)\,\ket{\G'\setminus\Box}\,,\\
X_i^-(z)\,\ket{\G'}&\ =\sum_{\Box\in\ve_{out}(\G'):c(\Box)=i}\varphi_{\G'}^{>\Box}\,\D(p(\Box)/z)\,\ket{\G'\sqcup\Box}\,.
\end{align}
\end{subequations}

We check all relations of $\udr$.

\medskip

The quadratic relations of $K_i^{\pm}(z)$ and $X_j^+(w)$ follow since  
$$\big(z-q_{ij}p(\Box)\big)(\G'\setminus\Box)_i(z)-\big(q_{ij}z-p(\Box)\big)\G'_i(z)=\G'_i(z)\Big(\big(z-q_{ij}p(\Box)\big)\big(A_{j,p(\Box)}(z)\big)_i-\big(q_{ij}z-p(\Box)\big)\Big)=0\,.$$
The case of $K_i^{\pm}(z)$ and $X_j^-(w)$ is similar.

\medskip

Next, we consider the $X_i^+(z)$ and $X_j^-(w)$ relation for $i\ne j$.

Suppose $\Box_i\in\ve_{in}(\G')$ with $c(\Box_i)=i$, $p(\Box_i)=p_i$ and $\Box_j\in\ve_{out}(\G')$ with $c(\Box_j)=j$, $p(\Box_j)=p_j$. 
Consider the matrix coefficient of the action of $X_i^+(z)X_j^-(w)+X_j^-(w)X_i^+(z)$ from $\ket{\G'}$ to $\ket{\G'\sqcup\Box_j\setminus\Box_i}$. 
Since $\mr{FM}(\G)$ is well defined, we have 
$$\Box_i\notin\ve_{in}(\G'\sqcup\Box_j) \Oto \Box_j\notin\ve_{out}(\G'\setminus\Box_i)\Oto p_i/p_j=q_{ij}\ ,$$
in which case the matrix coefficient considered is $0$. 

Otherwise, $\Box_i\in\ve_{in}(\G'\sqcup \Box_j)$, $\Box_j\in\ve_{out}(\G'\setminus\Box_i)$ and $p_i/p_j\notin\{q_{ij},q_{ij}^{-1}\}$ for FM$(\G)$ to be well defined. 
In this case, the matrix coefficient considered is given by 
$$\frac{\varphi_{\G'\sqcup\Box_j}^{<\Box_i}\,\varphi_{\G'}^{>\Box_j}}{q_i-q_i^{-1}}\D(p_i/z)\D(p_j/w)+\frac{\varphi_{\G'\setminus\Box_i}^{>\Box_j}\,\varphi_{\G'}^{<\Box_i}}{q_i-q_i^{-1}}\D(p_i/z)\D(p_j/w)\,.$$
Suppose $\Box_i>\Box_j$. 
Then 
$$\varphi_{\G'\sqcup\Box_j}^{<\Box_i}\,\varphi_{\G'}^{>\Box_j}+\varphi_{\G'\setminus\Box_i}^{>\Box_j}\,\varphi_{\G'}^{<\Box_i}=\varphi_{\G'}^{<\Box_i}\,\varphi_{\G'\setminus\Box_i}^{>\Box_j}\,\Big(\big(A_{j,p_j}^{-1}(p_i)\big)_i(-1)\big(A_{i,p_i}^{-1}(p_j)\big)_j+1\Big)=0\ ,$$
and the relation follows.
The case of $\Box_i<\Box_j$ is similar.

\medskip

Now, we check the $X_i^+(z)$ and $X_j^-(w)$ relation for $i=j$. 

The off-diagonal matrix coefficients are checked to be zero by a computation similar to the previous $i\ne j$ case.

Consider the matrix coefficient from $\ket{\G'}$ to $\ket{\G'}$ for the $X_{i}^+(z)$ and $X_{i}^-(w)$ relation.
The supercommutator $[X_i^+(z),X_i^-(w)]$ gives 
$$\sum_{\Box\in\ve_{out}(\G'):c(\Box)=i}\frac{\varphi_{\G'\sqcup\Box}^{<\Box}\,\varphi_{\G'}^{>\Box}}{q_i-q_i^{-1}    }\D(p(\Box)/z)\D(p(\Box)/w)+\sum_{\Box\in\ve_{in}(\G'):c(\Box)=i}\frac{\varphi_{\G'}^{<\Box}\,\varphi_{\G'\setminus\Box}^{>\Box}}{q_i-q_i^{-1}    }\D(p(\Box)/z)\D(p(\Box)/w)\,.$$
No term is present in both sums simultaneously since $\ve_{out}(\G')\cap \ve_{in}(\G')=\emptyset$ by the definition of FM$(\G)$. 
We also have $\Big(A_{c(\Box),p(\Box)}(p(\Box))\Big)_{c(\Box)}=1$.
Then the relation follows since for $\Box\in\ve_{out}(\G')$,
$$\varphi_{\G'\sqcup\Box}^{<\Box}\,\varphi_{\G'}^{>\Box}=\res_{z=p(\Box)}\G_{c(\Box)}'(z)\frac{dz}{z}\,,$$
and for $\Box\in\ve_{in}(\G')$,
$$\varphi_{\G'}^{<\Box}\,\varphi_{\G'\setminus\Box}^{>\Box}=\res_{z=p(\Box)}\G_{c(\Box)}'(z)\frac{dz}{z}\,.$$

\medskip

Next, we consider the left hand side of the quadratic relation $(z-q_{ij}w)X_i^+(z)X_j^+(w)+(q_{ij}z-w)X_j^+(w)X_i^+(z)=0$ acting on $\ket{\G'}$. 
Let $i\ne j$. 
Let $\Box_i$ be of color $i$ and content $p_i$, and $\Box_j$ of color $j$ and content $p_j$. 
Suppose that $\Box_i\in\ve_{in}(\G')$ and $\Box_j\in\ve_{in}(\G'\setminus\Box_i)$. 
If $\Box_j\notin\ve_{in}(\G')$, then the matrix coefficient of $\lvert(\gamma'\setminus\Box_i)\setminus\Box_j\rangle$ in $X_i^+(z)X_j^+(w)\ket{\G'}$ is $0$ and $p_i/p_j=q_{ij}^{-1}$ since FM$(\G)$ is well defined. 
This implies $q_{ij}z-w=0$ at the supports of delta functions $\D(p_i/z)$ and $\D(p_j/w)$. 
The relation then follows. 

Otherwise, $\Box_j\in\ve_{in}(\G')$, $\Box_i\in\ve_{in}(\G'\setminus\Box_j)$ and $p_i/p_j\notin\{q_{ij},q_{ij}^{-1}\}$ for FM$(\G)$ to be well-defined. 
Then the matrix coefficient from $\ket{\G'}$ to $\ket{(\G'\setminus\Box_i)\setminus\Box_j}$ is given by
$$(z-q_{ij}w)\frac{\varphi_{\G'\setminus\Box_j}^{<\Box_i}\,\varphi_{\G'}^{<\Box_j}}{(q_i-q_i^{-1})(q_j-q_j^{-1})}\D(p_i/z)\D(p_j/w)+(q_{ij}z-w)\frac{\varphi_{\G'\setminus\Box_i}^{<\Box_j}\,\varphi_{\G'}^{<\Box_i}}{(q_j-q_j^{-1})(q_i-q_i^{-1})}\D(p_j/w)\D(p_i/z)\,.$$
If $\Box_i<\Box_j$, then after factoring $\varphi_{\G'\setminus\Box_j}^{<\Box_i}\,\varphi_{\G'\setminus\Box_i}^{<\Box_j}\D(p_i/z)\D(p_j/w)/\big((q_i-q_i^{-1})(q_j-q_j^{-1})\big)$ from the above sum, we have 
$$(p_i-q_{ij}p_j)\big(A_{i,p_i}^{-1}(p_j)\big)_j+(q_{ij}p_i-p_j)(-1)=0\,.$$
The case of $\Box_i>\Box_j$ is similar. 
The relation thus follows. 

\medskip

The other quadratic relations involving $X_i^-(z)$, $X_j^-(w)$ and $X_i^{\pm}(z)$, $X_i^{\pm}(w)$ can be checked similarly.

\medskip

Finally, we check the Serre relations. 

Consider the left hand side of the Serre relation for $X_1^-(z_1)$, $X_2^-(z_2)$, $X_3^-(z_3)$ acting on $\ket{\G'}$. 
Let the box $\Box_i$ be of color $i$ and content $p_i$, $i=1,2,3$. 
Then the matrix coefficient from $\ket{\G'}$ to $\ket{\G'\sqcup\Box_1\sqcup\Box_2\sqcup\Box_3}$ is given by 
\begin{equation}
\label{eq:serre mat coeff}
\sum_{\sigma\in S_3}(-1)^\sigma\big(q_{\sigma(2)}-q_{\sigma(2)}^{-1}\big)\,\varphi_{\G'\sqcup\Box_{\sigma(2)}\sqcup\Box_{\sigma(3)}}^{>\Box_{\sigma(1)}}\,\varphi_{\G'\sqcup\Box_{\sigma(3)}}^{>\Box_{\sigma(2)}}\,\varphi_{\G'}^{>\Box_{\sigma(3)}}\,\D(p_{\sigma(1)}/z_{\sigma(1)})\D(p_{\sigma(2)}/z_{\sigma(2)})\D(p_{\sigma(3)}/z_{\sigma(3)})\,.
\end{equation}
Let $\Box_1<\Box_2<\Box_3$. 
After factoring $\prod_{i=1}^3\varphi_{\G'}^{>\Box_{i}}\,\D(p_i/z_i)$ from \eqref{eq:serre mat coeff}, we have the following sum
$$\sum_{\sigma\in S_3}(-1)^\sigma(q_{\sigma(2)}-q_{\sigma(2)}^{-1})\prod_{(s,t)\in\text{coinv}(\sigma)}(-1)\,h_{st}(p_s,p_t,q_{st})\ ,$$
where coinv$(\sigma)$ is the set of pairs $\sigma(s),\sigma(t)$ such that $s<t$ and $\sigma(s)<\sigma(t)$, $s,t\in\{1,2,3\}$, and 
$$h_{st}(p_s,p_t,q_{st})=\big(A_{t,p_t}^{-1}(p_s)\big)_s=\frac{p_tq_{st}-p_s}{p_t-p_sq_{st}}\,.$$ 

In the generic case, the sum above is identically zero. 

Otherwise, whenever a permutation does not give a legal sequence of additions, the corresponding terms in the sum above are zero. 
For example, if $\Box_3\notin\ve_{out}(\G')$, then the two terms corresponding to $\sigma(3)=3$ in $\eqref{eq:serre mat coeff}$ are missing, and we have $p_3=p_1q_2^{-1}$ or $p_3=p_2q_1^{-1}$. In either case, each missing term is zero.

Thus, the considered relation holds when $\Box_1<\Box_2<\Box_3$.

In general, we have $\Box_{\tau(1)}<\Box_{\tau(2)}<\Box_{\tau(3)}$ for some $\tau\in S_3$. 
But in all these cases, the relation follows, similar to the case considered, since vanishing of \eqref{eq:serre mat coeff} is invariant under a permutation $\tau$ of indices $1,2,3$.

\medskip

Thus, $V$ is a highest $\ell$-weight $\udr$-module of highest $\ell$-weight $\G$. 
From the action formulas \eqref{eq:action formulas} and Lemma \ref{lem:coeffs are nonzero}, it follows that $V$ is irreducible. 
Therefore, $V$ is isomorphic to $L_\G$, and $\chi_q(L_\G)=\chi_q^{\mr{FM}}(\G)$.
\end{proof}

\subsection{Non well-defined FM expansions and non-thin modules}

\begin{thm}\label{thm:not thin module}
    Let $\G\in\cl{R}$ be a triple of balanced rational functions. 
    Let $(i_j,s_j)$, $j=1,\dots,n$, $i_j\in\{1,2,3\}$, $s_j\in\C^\times$, be all distinct. 
    Let $\G^{(j)}=\G\prod_{k=1}^j\,A_{i_k,s_k}^{-1}$, $j=1,2,\dots,n$. 
    If $\mr{FM}_j(\G)$ is well-defined, $\G^{(j)}\in\mr{FM}_j(\G)$ for $j=1,\dots,n$, and $\G^{(n)}$ has a double pole, then $L_{\G}$ is not thin.
\end{thm}
\begin{proof} Suppose $L_{\G}$ is thin. 

    We use induction to show that $\G^{(n)}\in\chi_q(L_{\G})$.
    
    Denote $\G$ by $\G^{(0)}$. 
    Suppose that $\G^{(m)}\in\chi_q(L_\G)$ for $m=1,2,\dots, j-1$. 
    Let $\ket{\G^{(m)}}$ be a non-zero vector of $\ell$-weight $\G^{(m)}$, $m=0,\dots,j-1$.
    We have $K_{i_j}^{\pm}(z)\,\ket{\G^{(j-1)}}=\big(\G^{(j-1)}(z)\big)_{i_j}^{\pm}\,\ket{\G^{(j-1)}}$. 
    Then
    \bee{
    \big(X_{i_j}^+(z)\,X_{i_j}^-(w)+X_{i_j}^-(w)\,X_{i_j}^+(z)\big)\,\ket{\G^{(j-1)}}&\ =\D(z/w)\frac{K_{i_j}^+(z)-K_{i_j}^-(z)}{q_{i_j}-q_{i_j}^{-1}}\ket{\G^{(j-1)}}\\ 
    &\ =\frac{1}{q_{i_j}-q_{i_j}^{-1}}\bigg(\Big(\res_{z=s_j}\big(\G^{(j-1)}(z)\big)_{i_j}\frac{dz}{z}\Big)\,\D(z/w)\D(s_j/z)+ \text{other terms}\bigg)\ket{\G^{(j-1)}}\,.
    }
    The rational function $\big(\G^{(j-1)}(z)\big)_{i_j}$ has a simple pole at $s_j$, therefore the residue at $z=s_j$ is non-zero.
    
    Since $L_\G$ is thin, the matrix coefficients of $X^\pm(z)$ are constant multiples of the delta functions by Lemma \ref{lem:matrix coefficients}. 
    Therefore, the left hand side of the above equation has a nonzero coefficient of $\D(s_j/z)\D(s_j/w)$. 

    We claim that such a summand does not appear in $X_{i_j}^-(w)\,X_{i_j}^+(z)$  acting on $\ket{\G^{(j-1)}}$. 
    Indeed, let $\G'=\G^{(j-1)}A_{i_j,s_j}$. Then since $(i_1,s_1),\dots,(i_j,s_j)$ are all distinct, $\G/\G'$ is not a finite product of affine roots. 
    Therefore, the $\ell$-weight  $\G'\not\in\chi_q(L_\G)$ by Lemma \ref{lem:finite product of affine roots}. 
    It follows that $\D(s_j/z)$ does not appear in the matrix coefficients of $X^+(z)$ acting on $\ket{\G^{(j-1)}}$.

    Thus,  $\D(s_j/z)\D(s_j/w)$ appears in $X_{i_j}^+(z)X_{i_j}^-(w)$  acting on $\ket{\G^{(j-1)}}$.
    In particular,  $\D(s_j/w)$ appears in the matrix coefficients of $X_{i_j}^-(w)$ acting on $\ket{\G^{(j-1)}}$ and therefore $\G^{(j)}=\G^{(j-1)}A_{i_j,s_j}^{-1}\in\chi_q(L_\G)$.

    Then, we have $\G^{(n)}\in\chi_q(L_\G)$. 
    But $\G^{(n)}$ has a double pole. 
    Therefore, $L_{\G}$ is not thin by Corollary \ref{cor:poles of thin modules}.
\end{proof}

\section{Combinatorics  of thin modules of \texorpdfstring{$\udr$}{2}}
\label{sec:thin}

\subsection{Kagome lattices}
\label{subsec:kagome lattices}

We start by describing a hexagonal lattice $\cl{K}$ obtained from the trihexagonal tiling in the plane. 
This lattice is often called a Kagome lattice. We reserve this term for the image of $\cl{K}$ in $\C^\times$, see \eqref{eq:embedding}.

Let $\zeta_1,\zeta_2,\zeta_3\in\C$ be the three cube roots of unity given by $\zeta_1=1$, $\zeta_2=\frac{-1-\sqrt{-3}}{2}$, $\zeta_3=\frac{-1+\sqrt{-3}}{2}$.
We have $\zeta_1+\zeta_2+\zeta_3=0$. 
Let $\mr{S}\se\C$ be the lattice of even integral tuples in the complex plane given by $\{m_1\zeta_1+m_2\zeta_2:m_1,m_2\in 2\Z\}$.

Let $\cl{K}$ be the union of three cosets of $\mr{S}$:
$$\cl{K}=\big(\zeta_1+\mr{S}\big)\cup \big(\zeta_2+\mr{S}\big)\cup \big(\zeta_3+\mr{S}\big)\, ,$$
where $\zeta_1+\mr{S}$ is colored blue (color 1),  $\zeta_2+\mr{S}$  red (color 2), and $\zeta_3+\mr{S}$ green (color 3), see Figure  \ref{fig:hex lattice}.

The black point in Figure  \ref{fig:hex lattice}  indicates $0\in\C$. 
The dotted lines are along $\zeta_i$. These directions also correspond to $q_i^{-1}$, see \eqref{eq:embedding} below. 
Note that a point of color $i$ is an intersection of two dotted lines in the directions of $\zeta_j,\zeta_k$, where $i,j,k$ are all distinct. 
The dotted lines will play an important role below.

The set of points $\cl{K}$ is the set of all points $m_1\zeta_1+m_2\zeta_2\in\C$ such that $m_1,m_2\in \Z$ are not both even. 
Two points $m_1\zeta_1+m_2\zeta_2$ and $m_1'\zeta_1+m_2'\zeta_2$ have the same color if and only if $m_1-m_1'$ and $m_2-m_2'$ are both even integers. 
Equivalently, one takes a colored regular hexagon and shifts it by all even integers in the directions of $\zeta_1$ and $\zeta_2$.

\medskip

For $s\in\C^\times$, define an embedding $\iota_s:\ \cl{K}\hto\C^\times$, by 
\eq{\label{eq:embedding}
m_1\zeta_1+m_2\zeta_2+m_3\zeta_3\mapsto sq_1^{-m_1}q_2^{-m_2}q_3^{-m_3}\,.
}
We call the image of this embedding the colored Kagome lattice originated at $s$ and denote it by $\cl{K}_s$. 
For every $t\in \cl{K}_s$ we assign a color given by the color of the preimage point in $\cl{K}$.

Two colored Kagome lattices $\cl{K}_s$ and $\cl{K}_{s'}$ coincide if and only if   $s/s'=q_1^{-m_1}q_2^{-m_2}$ where $m_1,m_2\in2\Z$ are even integers.

The lines in $\cl{K}$ in the directions of $\zeta_i$ correspond to the (multiplicative) lines in $\cl{K}_s$ in the directions of $q_i^{-1}$. Note that line in the direction $q_i^{-1}$ points of two colors different from $i$. 

Formally speaking, the colored Kagome lattices are elements of $\C^\times\sqcup \C^\times \sqcup \C^\times$, where the $i$-th $\C^\times$ is of color $i$. 
In particular, every $t\in\C^\times$ belongs to exactly three colored Kagome lattices $\cl{K}_s$ with $s=tq_i$, $i=1,2,3,$ where $t$ has color $i$. 
For brevity, we map all three $\C^\times$ to a single $\C^\times$ and color the image of $i$-th $\C^\times$ by color $i$.

\subsection{The contours}
\label{sec:contours}

We mark and color some points on $\C^\times$. 
We have two types of marked points, which we call crosses and dots. 
The crosses and dots of color $i$ correspond to the zeros and poles of the $i$-th component of an $\ell$-weight in our study of the $q$-characters. We do not allow repeating poles, but we do allow repeating zeroes.

Let $t\in\C^\times$. We will denote a dot $t$ of color $i$ by $\mr{i}_t$ and a cross $t$ of color $i$ by $\mr{i}^t$.

Note that a point $t\in\C^\times$ cannot have two different marks of the same color, but it is allowed to have marks of different colors. 
Thus, $t$ can have up to three different marks, all of different colors, moreover, crosses can have a multiplicity.

Recall that for each marked point we have a unique colored Kagome lattice containing this point.

Let $T$ be a union of a finite set of colored dots and a multiset of colored crosses, such that no colored dot is in the same position with a colored cross. 
We call such $T$ a finite collection of marked points.
 
We call $T$ balanced if the numbers of dots and crosses of color $i$ in $T$ are the same.

Let $T$ be a collection of marked points. 
Let $t\in\C^\times$ be a dot of color $i$ in $T$. 
We define a subset $r_{t,i}(T)\subset \C^\times$ which we call the angle of $\mr{i}_t$ in $T$. 
By definition, the angle of $\mr{i}_t$ is 
$$r_{t,i}(T)=\big\{tq_j^{-m}:\ m=0,1,\dots, m_t(T,j)-1\big\}\cup \big\{tq_k^{-m}:m=0,1,\dots,m_t(T,k)-1\big\}\ \subset \C^\times\ ,$$
where $i,j,k$ are all distinct, and the bounds $m_t(T,j)$ and $m_t(T,k)$ are the smallest positive integers such that  $tq_j^{-m_t(T,j)}$  and  $tq_k^{-m_t(T,k)}$, respectively, are crosses in $T$ and are in the same Kagome lattice as $t$. 
If there are no such crosses, we set the corresponding bound $m_t(T,j)$ or $m_t(T,k)$ to positive infinity.

We call an angle of $t$ in $T$ finite if it is a finite set and infinite if it is an infinite set.

\begin{figure}[htbp]
    \centering
\begin{subfigure}{0.32\textwidth}
\centering
    \begin{tikzpicture}[scale=0.75]
        \def\xstart{-4.1}
        \def\xend{2}
        \def\ystart{-1.4}
        \def\yend{3.2}
        \useasboundingbox (\xstart,\ystart) rectangle (\xend,\yend);
        \clip (\xstart,\ystart) rectangle (\xend,\yend);
        \grid{-8/8/-6/6}
        \pole{-1/0/blue}
        \zero{1/2/blue}
        \zero{-1/-1/mygreen}
        \garrow{blue}{-1/0/1/2}
        \garrow{blue}{-1/0/-1/-1}
    \end{tikzpicture}
\caption{A finite blue angle}
\end{subfigure}
\hfill
\begin{subfigure}{0.32\textwidth}
\centering
    \begin{tikzpicture}[scale=0.75]
        \def\xstart{-4.1}
        \def\xend{2}
        \def\ystart{-1.4}
        \def\yend{3.2}
        \useasboundingbox (\xstart,\ystart) rectangle (\xend,\yend);
        \clip (\xstart,\ystart) rectangle (\xend,\yend);
        \grid{-8/8/-6/6}
        \pole{2/-1/red}
        \zero{-1/-1/mygreen}
        \garrow{red}{2/-1/-1/-1}
        \garrow{->,red}{2/-1/5.1/2.1}
    \end{tikzpicture}
\caption{An infinite red angle}
\end{subfigure}
\hfill
\begin{subfigure}{0.32\textwidth}
\centering
    \begin{tikzpicture}[scale=0.75]
        \def\xstart{-4.1}
        \def\xend{2}
        \def\ystart{-1.4}
        \def\yend{3.2}
        \useasboundingbox (\xstart,\ystart) rectangle (\xend,\yend);
        \clip (\xstart,\ystart) rectangle (\xend,\yend);
        \grid{-8/8/-6/6}
        \pole{3/3/mygreen}
        \garrow{->,mygreen}{3/3/-0.5/3}
        \garrow{->,mygreen}{3/3/3/-1.5}
    \end{tikzpicture}
\caption{An infinite green angle}
\end{subfigure}
\caption{The three types of angles.}
\label{fig: anular rays}
\end{figure}
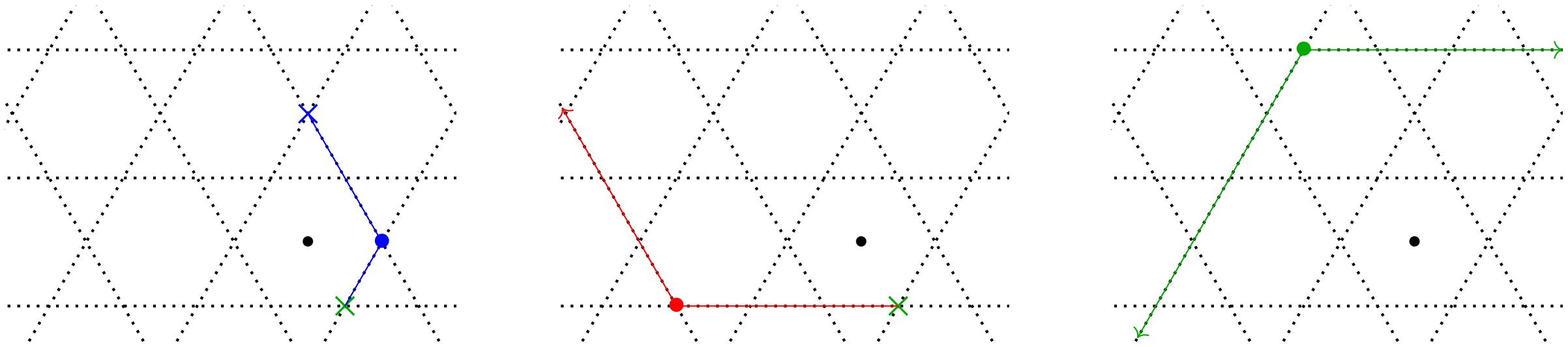

It is convenient to picture the angles in a colored Kagome lattice, see Figure \ref{fig: anular rays}. 
In such pictures, we draw solid lines along the dotted lines to visualize the angle. 
Note that the sides of two angles of the same color are always parallel.
The points of the Kagome lattice on these lines are mapped to the angle of $t$ by $\iota_s$.

\begin{dfn}\label{dfn: contour}
Let $C$ be a finite collection of marked points $T$ together with the angles of all dots in $T$. 
We call $C$ a contour if for any two dots $t\neq t'$ of colors $i,j$ in $T$ belonging to the same colored Kagome lattice, their angles $r_{t,i}(T)$ and $r_{t',j}(T)$ have no common points.  
\end{dfn}
We call a contour $C$ balanced if the corresponding collection $T$ is balanced.

We call a contour $C$ finite if both rays at every dot terminate.

We call a contour $C$ pure if all the marked points of $C$ belong to the same colored Kagome lattice.

Any contour is a union of pure contours in different colored Kagome lattices. 
Moreover, this union is defined uniquely. 
Conversely, any union of pure contours in different colored Kagome lattices is a contour. 

A pure contour is convenient to picture on a colored Kagome lattice. 
In that picture, the solid lines corresponding to angles do not intersect, see Figure \ref{fig: pure contours} below.

\begin{figure}[htbp]
    \centering
\begin{subfigure}{0.32\textwidth}
\centering
    \begin{tikzpicture}[scale=0.75]
        \def\xstart{-4.1}
        \def\xend{2.1}
        \def\ystart{-1.4}
        \def\yend{3.2}
        \useasboundingbox (\xstart,\ystart) rectangle (\xend,\yend);
        \clip (\xstart,\ystart) rectangle (\xend,\yend);
        \grid{-8/8/-6/6}
        \pole{-1/2/blue}
        \pole{2/-1/red}
        \pole{5/3/mygreen}
        \pole{1/1/mygreen}
        \zero{5/2/blue}
        \zero{0/3/red}
        \zero{-1/1/mygreen}
        \zero{1/-1/mygreen}
        \garrow{blue}{-1/2/0/3}
        \garrow{blue}{-1/2/-1/1}
        \garrow{red}{2/-1/1/-1}
        \garrow{red}{2/-1/5/2}
        \garrow{mygreen}{1/1/-1/1}
        \garrow{mygreen}{1/1/1/-1}
        \garrow{mygreen}{5/3/0/3}
        \garrow{mygreen}{5/3/5/2}
    \end{tikzpicture}
\caption{A balanced finite contour}
\label{fig: a finite contour}
\end{subfigure}
\hfill
\begin{subfigure}{0.32\textwidth}
\centering
    \begin{tikzpicture}[scale=0.75]
        \def\xstart{-4.1}
        \def\xend{2}
        \def\ystart{-1.4}
        \def\yend{3.2}
        \useasboundingbox (\xstart,\ystart) rectangle (\xend,\yend);
        \clip (\xstart,\ystart) rectangle (\xend,\yend);
        \grid{-8/8/-6/6}
        \pole{-1/0/blue}
        \pole{2/-1/red}
        \pole{5/3/mygreen}
        \zero{1/-1/mygreen}
        \zero{2/3/red}
        \zero{5/2/blue}
        \garrow{red}{2/-1/1/-1}
        \garrow{red}{2/-1/5/2}
        \garrow{->,blue}{-1/0/-1/-1.5}
        \garrow{blue}{-1/0/2/3}
        \garrow{mygreen}{5/3/2/3}
        \garrow{mygreen}{5/3/5/2}
    \end{tikzpicture}
\caption{A balanced infinite contour}
\end{subfigure}
\hfill
\begin{subfigure}{0.32\textwidth}
\centering
    \begin{tikzpicture}[scale=0.75]
        \def\xstart{-4.1}
        \def\xend{2.1}
        \def\ystart{-1.4}
        \def\yend{3.2}
        \useasboundingbox (\xstart,\ystart) rectangle (\xend,\yend);
        \clip (\xstart,\ystart) rectangle (\xend,\yend);
        \grid{-8/8/-6/6}
        \pole{-1/2/blue}
        \pole{3/3/mygreen}
        \zero{2/3/red}
        \zero{-1/-1/mygreen}
        \garrow{blue}{-1/2/-1/-1}
        \garrow{->,blue}{-1/2/0.5/3.5}
        \garrow{mygreen}{3/3/2/3}
        \garrow{->,mygreen}{3/3/3/-1.5}
    \end{tikzpicture}
\caption{An infinite contour}
\end{subfigure}
\caption{Examples of pure contours}
\label{fig: pure contours}
\end{figure}
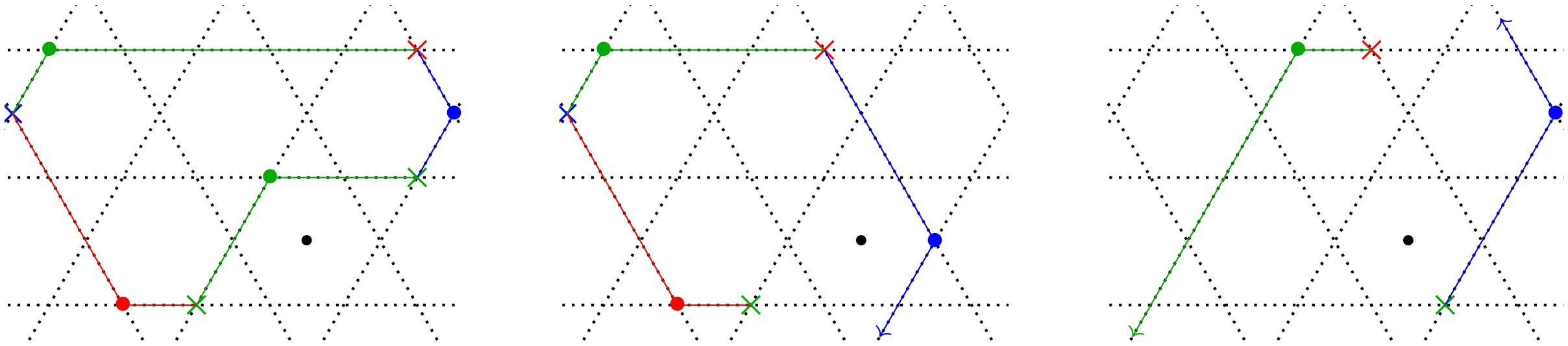

Let $C$ be a pure contour and let $T$ be the collection of marked points of $C$. 

\begin{dfn}\label{dfn: connected contour}
We call $C$ a closed connected contour if $T$ together with the solid lines of the angles of all the dots in $T$ form a closed connected curve in the plane containing the colored Kagome lattice and if, in addition, the multiset of crosses is a set, that is, colored crosses do not appear more than once. 
\end{dfn}

By convention, the empty contour is closed connected.

A contour $C$ is said to be closed if all connected components of $C$ are closed connected contours.

Figure \ref{fig: a finite contour} shows a closed connected contour.
Such pictures are the reason why we chose the name "contour".

Note that in a closed connected contour, dots and crosses alternate along the curve since two different angles have no intersection by the definition of a contour.

\begin{lem}\label{lem:finite balanced are same as union of closed}
Let $C$ be a finite contour. 
Then $C$ is balanced if and only if $C$ is closed. 
\end{lem}
\p{
Let $C$ be a closed contour. We prove it is balanced. 

Let $d_i$, respectively $c_i$, be the number of dots, respectively crosses, of color $i$.

Since $C$ is closed, a cross of color $i$ is an endpoint of a ray along $q_j^{-1}$ and a ray along $q_k^{-1}$. 
The same is true for a dot by the definition of an angle. 

Let an edge be a segment joining a dot and a cross. 
We count the number of edges $e_i$ along direction $i$.
Since every dot or cross of color $j$ or $k$ is an endpoint of a unique ray along $q_i^{-1}$, we have $e_i=d_j+d_k=c_j+c_k$.

This gives $d_1+d_2=c_1+c_2$, $d_2+d_3=c_2+c_3$, $d_3+d_1=c_3+c_1$. 
Thus, $d_i=c_i$ for $i=1,2,3$, and $C$ is balanced.

Now we show that if $C$ is finite and balanced then $C$ is closed.

Let $C=C_1\cup\cdots\cup C_n$ be a union of contours $C_l$ such that each $C_l$ is a connected curve on the Kagome lattice. 
Suppose that $C_l$ is not closed. 
By definition of a contour, neither of the two end points of $C_l$ is a dot. 
Since two different angles cannot intersect, the crosses and dots alternate when tracing $C_l$, as a connected curve, from one endpoint to the other. 

Thus, the total number of distinct crosses in $C_l$ is one more than the total number of dots. 
Therefore, if $C_l$ are not all closed then the number of crosses in $C$ is greater than the number of dots, contradicting that $C$ is balanced.

For the same reason we cannot have repeated and isolated crosses.
}

\subsection{The FM expansions of contours}
Given a balanced contour $C$, let  $\G_C=\big(\G_1(z),\G_2(z),\G_3(z)\big)$ be a triple of balanced rational functions, such that $\G_i(z)$ has poles at the dots of color $i$ and zeros at the crosses of color $i$ (the multiplicity of zero is the number of times the cross is repeated). 
Then $\G_C$ is a rational $\ell$-weight.

Note that $\G_i(z)$ in $\G_C$ is uniquely determined from $C$ up to a choice of the sign of each component. 
The choice of these signs is equivalent to tensoring with a one-dimensional sign module, see Section \ref{sec:udr reps}. 
Therefore, $\G_C$ corresponds to eight different rational $\ell$-weights depending on the choice of these signs.

Let $C$ be a balanced contour. 
We denote the module $L_{\G_C}$ simply by $L_C$. 
We also denote the $q$-character of $L_C$ by $\chi_q(C)$, the FM expansion of $\G_{C}$ by FM$(C)$ and the corresponding graph by $G(C)$.

\begin{figure}[htbp]
\centering
\begin{subfigure}{0.2\textwidth}
\centering
\begin{tikzpicture}[scale=0.75]
\def\xstart{4}
\def\xend{6}
\def\ystart{-1.3}
\def\yend{1.3}
    \useasboundingbox (\xstart,\ystart) rectangle (\xend,\yend);
    \clip (\xstart,\ystart) rectangle (\xend,\yend);
    \grid{-8/8/-6/6}
    \pole{-4/1/red}
    \pole{-5/-1/mygreen}
    \zero{-6/-1/red}
    \zero{-5/1/mygreen}
    \shift{-5/0/black}
\end{tikzpicture}
\caption{$A_{1,s}^{-1}$}
\end{subfigure}
\hspace{0.01\linewidth}
\begin{subfigure}{0.2\textwidth}
\centering
\begin{tikzpicture}[scale=0.75]
\def\xstart{2.2}
\def\xend{4.8}
\def\ystart{-2.2}
\def\yend{0.4}
    \useasboundingbox (\xstart,\ystart) rectangle (\xend,\yend);
    \clip (\xstart,\ystart) rectangle (\xend,\yend);
    \grid{-8/8/-6/6}
    \pole{-3/0/blue}
    \pole{-5/-1/mygreen}
    \zero{-5/-2/blue}
    \zero{-3/-1/mygreen}
    \shift{-4/-1/black}
\end{tikzpicture}
\caption{$A_{2,s}^{-1}$}
\end{subfigure}
\hspace{0.01\linewidth}
\begin{subfigure}{0.2\textwidth}
\centering
\begin{tikzpicture}[scale=0.75]
\def\xstart{2}
\def\xend{5}
\def\ystart{-0.5}
\def\yend{2.1}
    \useasboundingbox (\xstart,\ystart) rectangle (\xend,\yend);
    \clip (\xstart,\ystart) rectangle (\xend,\yend);
    \grid{-8/8/-6/6}
    \pole{-3/0/blue}
    \pole{-4/1/red}
    \zero{-3/2/blue}
    \zero{-2/1/red}
    \shift{-3/1/black}
\end{tikzpicture}
\caption{$A_{3,s}^{-1}$}
\end{subfigure}
\caption{The inverse affine roots.}
\label{fig:affine roots}
\end{figure}
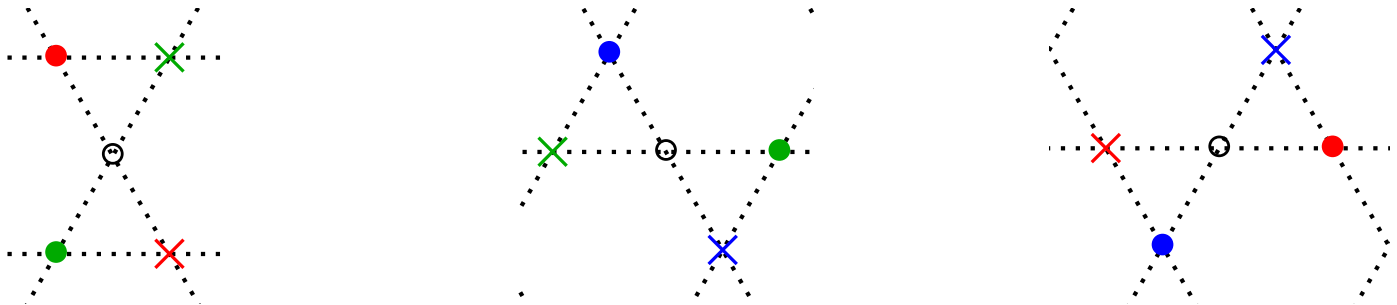

We show the inverse affine roots $A_{i,s}^{-1}$, $i=1,2,3$, $s\in\C^\times$, in Figure \ref{fig:affine roots}, where the dots denote the poles and the crosses denote the zeros.
The process of expanding a pole of a contour $C$ in the direction $i$ can be visualized on a colored Kagome lattice by superimposing the $i$-th picture in Figure \ref{fig:affine roots} on the contour $C$ such that the black open dot at $s\in\C^\times$ coincides with the location of the pole being expanded. 

We start by studying the case where $C$ has one dot $t$ and one cross not terminating the angle of $t$. 

\begin{lem}
Let $i,j,k\in\{1,2,3\}$ be all distinct. 
Let  $\G_{C_i}=\mr{i}_t^{t'}\,,$  where $t'/t\not\in q_j^{2\Z_{\leq 0}}\cup q_k^{2\Z_{\leq 0}}$. 
Then the {\rm {FM}} expansion of $\gamma_{C_i}$ is given by
\eq{\label{eq:q char of one angle}
\chi_q^{\mr{FM}}(C_i)=\ & \mr{i}_t^{t'} + \mr{i}_t^{t'}\,\,\mr{j}_{tq_k^{-1}}^{tq_k}\,\mr{k}_{tq_j^{-1}}^{tq_j}+\sum_{l=1}^\infty\sum_{\ep=\pm 1} \mr{i}_{tq_j^{-2l}}^{t'}\,\mr{j}_{tq_k^{-1}}^{tq_j^{-2l}q_k^{\ep}}\,\mr{k}_{tq_j^{-2l-\ep}}^{tq_j} + \sum_{l=1}^\infty\sum_{\ep=\pm 1} \mr{i}_{tq_k^{-2l}}^{t'}\,\mr{j}_{tq_k^{-2l-\ep}}^{tq_k}\,\mr{k}_{tq_j^{-1}}^{tq_k^{-2l}q_j^{\ep}}  \\
& + \sum_{m=1}^\infty\sum_{n=1}^\infty \sum_{\ep_1,\ep_2=\pm 1} \mr{i}_{tq_j^{-2m}\,,\,tq_k^{-2n}}^{t\,,\,t'}\,\mr{j}_{tq_k^{-2n-\ep_2}}^{tq_j^{-2m}q_k^{\ep_1}}\,\mr{k}_{tq_j^{-2m-\ep_1}}^{tq_k^{-2n}q_j^{\ep_2}}\,\in\hat{\Z}[\cl{R}].
}
\end{lem}
\begin{proof} 
The FM expansion of $C_i$ is obtained by direct computation, and in particular, it is well-defined. 
\end{proof}

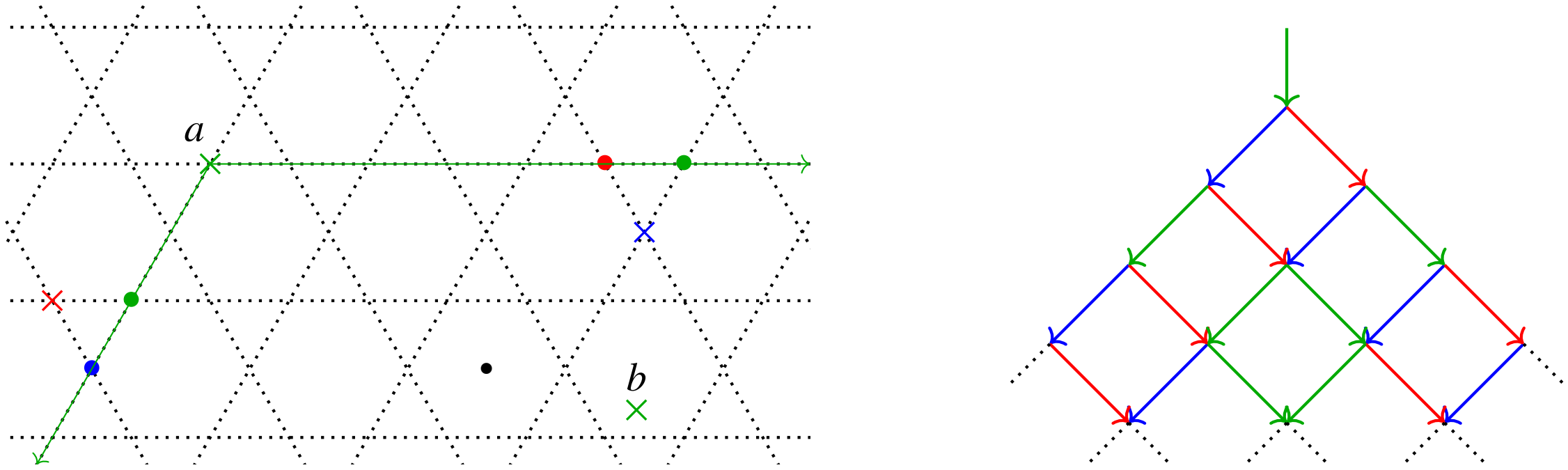
\begin{figure}[htbp]
    \centering
\begin{subfigure}{0.63\textwidth}
\centering
        \begin{tikzpicture}[scale=0.75]
        \def\xstart{-6.1}
        \def\xend{4.1}
        \def\ystart{-1.2}
        \def\yend{4.6}
        \useasboundingbox (\xstart,\ystart) rectangle (\xend,\yend);
        \clip (\xstart,\ystart) rectangle (\xend,\yend);
        \grid{-8/8/-6/6}
        \pole{-1/3/mygreen}
        \pole{5/1/mygreen}
        \zero{5/3/mygreen}
        \zero{-2.2/-0.6/mygreen}
        \pole{5/0/blue}
        \pole{0/3/red}
        \zero{-1/2/blue}
        \zero{6/1/red}
        \garrow{->,mygreen}{5/3/-2.6/3}
        \garrow{->,mygreen}{5/3/5/-1.4}
        \node at (-3.7,3) {$a$};
        \node at (1.9,-0.1) {$b$};
    \end{tikzpicture}
\caption{A generic monomial in $\chi_q(C_3)$.}
\label{fig: qchar one angle generic monomial}
\end{subfigure}
\hspace{2pt}
\begin{subfigure}{0.35\textwidth}
\centering
    \begin{tikzpicture}[scale=0.75]
        \draw[->,thick,mygreen] (0,1) -- (0,0);
        \draw[->,thick,blue] (0,0) -- (-1,-1);
        \draw[->,thick,blue] (-2,-2) -- (-3,-3);
        \draw[->,thick,blue] (1,-1) -- (0,-2);
        \draw[->,thick,blue] (-1,-3) -- (-2,-4);
        \draw[->,thick,blue] (2,-2) -- (1,-3);
        \draw[->,thick,blue] (3,-3) -- (2,-4);
        \draw[->,thick,red] (0,0)--(1,-1);
        \draw[->,thick,red] (2,-2) -- (3,-3);
        \draw[->,thick,red] (-1,-1) -- (0,-2);
        \draw[->,thick,red] (1,-3) -- (2,-4);
        \draw[->,thick,red] (-2,-2) -- (-1,-3);
        \draw[->,thick,red] (-3,-3) -- (-2,-4);
        \draw[->,thick,mygreen] (-1,-1) -- (-2,-2);
        \draw[->,thick,mygreen] (0,-2) -- (-1,-3);
        \draw[->,thick,mygreen] (1,-3) -- (0,-4);
        \draw[->,thick,mygreen] (1,-1) -- (2,-2);
        \draw[->,thick,mygreen] (0,-2) -- (1,-3);
        \draw[->,thick,mygreen] (-1,-3) -- (0,-4);
        \draw[thick, dotted] (-3,-3) -- (-3.5,-3.5);
        \draw[thick, dotted] (3,-3) -- (3.5,-3.5);
        \draw[thick, dotted] (-2,-4) -- (-2.5,-4.5);
        \draw[thick, dotted] (-2,-4) -- (-1.5,-4.5);
        \draw[thick, dotted] (0,-4) -- (-0.5,-4.5);
        \draw[thick, dotted] (0,-4) -- (0.5,-4.5);
        \draw[thick, dotted] (2,-4) -- (1.5,-4.5);
        \draw[thick, dotted] (2,-4) -- (2.5,-4.5);
    \end{tikzpicture}
\caption{Graph $G(C_3)$}
\label{fig:graph of one angle}
\end{subfigure}
\caption{Contours with one dot and one cross in a different Kagome lattice.}
\label{fig: FM of one angle}
\end{figure}

It is instructive to understand the combinatorics of formula \eqref{eq:q char of one angle}. 
The first summand is $\G_{C_i}$. The second summand is the FM expansion of $\G_{C_i}$ in the $i$-th direction.  
A general term corresponding to the $m,n$ summation, is pictured on a Kagome lattice plane in Figure \ref{fig: qchar one angle generic monomial} for the case $i=3$.
Such a monomial is a union of two triangles and two crosses at $z=t$ and $z=t'$. 
Two vertices of each triangle are dots on the rays of the angle and the third vertex is a cross. 
For each triangle, the dot closer to the vertex $t$ of the angle is expanded, the other dot is not. 
The expansion of that other dot moves the triangle further away from the vertex of the angle (and flips it along the ray of the angle).

The first $l$ summation corresponds to $n=0$ and $\ep_2=1$, and the second $l$ summation corresponds to $m=0$ and $\ep_1=1$ of the general terms. 
In particular, it is also composed of two triangles, one  next to the vertex of the angle and one at a distance related to $l$. 

The second summand corresponds to the case $m=n=0$, $\ep_1=\ep_2=1$.

The graph $G(C_3)$ is shown in Figure \ref{fig:graph of one angle}. 

The module $L_{C_i}$ is a $\udr$ analog of a parabolic Verma module in the terminology of \cite{MY14} or a $\udr$ Macmahon module in the terminology of \cite{FJMM13}. 
Removing the cross at $z=t'$, one obtains the $i$-th negative prefundamental module in the terminology of \cite{HJ12} and the $q$-character $\chi_q(\mr i_t)$.

In order to describe $L_C$ for a general contour $C$, we prepare a few $q$-characters with non-balanced highest $\ell$-weights. 
Such $q$-characters correspond to the representations of Borel subalgebra or to a shifted version of $\udr$. 
We only use the combinatorial part.

\medskip

First, we consider an angle with one or two finite rays.

Consider the case of one dot $\mr i_t$ and one cross of the color $i$ or $k$ terminating angle of $t$ in the $j$-th direction. 
In this case, the expansion along the ray in the $j$-th direction stops when the cross is reached. 
So the FM expansion is obtained from \eqref{eq:q char of one angle} by removing the corresponding terms.

For $r\in\Z_{>0}$, let
$\chi_q(\mr{i}_t^{tq_j^{-2r}})$ be the monomial $\mr{i}_{t'}^{tq_j^{-2r}}$ multiplied by $\chi_q(C_i)$ given by formula \eqref{eq:q char of one angle} where we impose two restrictions on the summations. 
The first summation over $l$ and $\ep$ is restricted to $l=1,\dots,r-1$, $\ep=\pm1$ and $l=r$, $\ep=-1$. 
The summation over $m$ and $\ep_1$ is restricted to $m=1,\dots,r-1$, $\ep_1=\pm1$ and $m=r$, $\ep_1=-1$. 
The other terms are dropped.

Similarly, for $r\in\Z_{>0}$, let
$\chi_q(\mr{i}_t \mr{k}^{tq_j^{-2r+1}})$ be the monomial $\mr{i}_{t'}\mr{k}^{tq_j^{-2r+1}}$ multiplied by $\chi_q(C_i)$ given by formula \eqref{eq:q char of one angle} where we impose two restrictions on the summations. 
The first summation over $l$ is restricted to $l=1,\dots,r-1$. The summation over $m$  is restricted to $m=1,\dots,r-1$.

Next, we consider the finite angles. 
We have a dot $i$ at $z=t$, a cross of color $i$ or $k$ terminating the angle of $t$ in the $j$-th direction, and a cross of color $i$ or $j$ terminating the angle of $t$ in the $k$-th direction. 
Then the restrictions of the summation in both directions are the same as above. 
For example, $\chi_q(\mr{i}_t\,\mr{j}^{tq_k^{-2r_1+1}} \mr{k}^{tq_j^{-2r_2+1}})$ is obtained by multiplying \eqref{eq:q char of one angle} by $\mr{i}_{t'} \mr{j}^{tq_k^{-2r_1+1}} \mr{k}^{tq_j^{-2r_2+1}}$ and restricting the first summation of $l$ and the summation of $m$ to $1,\dots,r_2-1$ and the second summation of $l$ and the summation of $n$ to $1,\dots,r_1-1$.

\medskip

Second, we need the $q$-characters which do not correspond to any modules.
These are the terms in the previous formulas, where one of the rays has a cross and is expanded to the very end and the final triangle is removed. 
Explicitly, 
\bee{
\chi_q^{(j)}(\mr{i}_t)= \mr{j}_{tq_k^{-1}}\mr{k}^{tq_j} + \mr{i}^t \sum_{l=1}^\infty\sum_{\ep=\pm 1} \mr{i}_{tq_k^{-2l}}\,\mr{j}_{tq_k^{-2l-\ep}}\,\mr{k}^{tq_k^{-2l}q_j^{\ep}}.
}
As before, if there is a cross on the ray in the $k$-th direction, we multiply by the cross at the end of the $k$-ray and restrict the $l$-summation accordingly.
We call these formulas the edge $q$-characters and denote the expanded direction by a superscript. 

For example, to obtain $\chi_q^{(j)}(\mr{i}_t\mr{k}^{tq_j^{-2r+1}})$ from $\chi_q(\mr{i}_t\mr{k}^{tq_j^{-2r+1}})$, keep only the terms in which the ray in the $j$-th direction reaches its terminating cross.
If $r>1$, keep the terms with $m=r-1$ and $\ep_1=1$ in the sum over $m,n$, and the terms with $l=r-1$ and $\ep=1$ in the first $l$-sum.
If $r=1$, keep the term obtained by expanding the starting dot once and all terms in the second $l$-sum.
In each retained term, the pole at $tq_j^{-2r+1}$ has canceled the terminating cross. 
Set $x=tq_j^{-2r+2}$ and divide each retained term by $\mr{i}_x\mr{j}^{xq_k}$ to remove the rest of the final triangle.

Thus, the triangle in the $j$-th direction is in the last position and removed, while the triangle in the $k$-th direction can occupy any allowed position. 

The definitions of  $\chi_q^{(j)}(\mr i_t \mr i^{tq_j^{-2r}})$, $\chi_q^{(j)}(\mr i_t \mr i^{tq_j^{-2r_1}}\mr j^{t q_k^{-2r_2+1}})$, etc, are similar.

\medskip

Let $C$ be a balanced contour and $T=T_{\bullet}\sqcup T_{\times}$ be marked colored points of $C$ such that $T_{\bullet}$ is the set of colored dots and $T_{\times}$ is the multiset of colored crosses.

For $\mr{i}^t\in T_\times$, let $n(\mr{i}^t,T)\in\{0,1,2\}$ be the number of rays ending at $\mr{i}^t$ and let $m(\mr{i}^t,T)\in\Z_{>0}$ be the number of times $\mr{i}^t$ appears in the multiset $T_\times$.

Let $T_{\times}'\subset T_{\times}$ be the set of those crosses $\mr{i}^t$ which appear exactly once and such that $n(\mr{i}^t,T)=2$.

For a dot $\mr{i}_t\in T_\bullet$ and $I\subset T_\times'$, define its weight $P_I(\mr{i}_t)$ as follows. 
 
If none of the ends of the angle of $\mr i_t$ is in $I$ then $P_I(\mr{i}_t)$ is the $q$-character of the angle of $\mr{i}_t$ in $T$ as we defined above. 
For example, it is equal to $\chi_q(\mr{i}_t)$ if both rays are infinite. 
As another example, the weight $P_I(\mr{i}_t)$ is  $\chi_q(\mr{i}_t^{tq_j^{-2r}})$ if $\mr{i}^{tq_j^{-2r}}\in T_\times$ is the end of the ray in the $j$-th direction, and the ray in the $k$-th direction is infinite.

If both ends of the angle of $\mr i_t$ are in $I$, then $P_I(\mr{i}_t)=\mr{i}^t$.

If only the end of the ray in the $j$-th direction is in $I$, then $P_I(\mr{i}_t)$ is the edge $q$-character as defined above. 
For example, if the end of the ray $\mr{i}^{tq_j^{-2r}}\in I\subset T_\times$ for $r\in\Z_{>0}$ and the other ray is infinite, then $P_I(\mr{i}_t)=\chi_q^{(j)}(\mr{i}_t)$.  

Now, we are ready to describe the FM expansion for an arbitrary balanced contour $C$.

\begin{thm} Let $C$ be a balanced contour. 
The  {\rm {FM}} expansion of $\gamma_C$ is given by
\eq{\label{eq:FM expansion of a contour}
\chi_q^{\mr{FM}}(C)=\bigg(\prod_{\mr{i}^t\in T_\times} (\mr{i}^t)^{m(\mr{i}^t,T)-n(\mr{i}^t,T)}\bigg)
\sum_{I\subseteq T_{\times}'} 
\prod_{\mr{i}_s\in T_\bullet} P_I(\mr{i}_s) .
}
Here the first product is over distinct elements of the multiset $T_\times$.
\end{thm}
\begin{proof}
If $t_1,t_2\in T_\bullet$ and the angles of $t_1,t_2$ in $T$  do not intersect, then the FM expansions of $t_1$ and $t_2$ are completely independent. 
In addition, the simple crosses $\mr i^t\in T_\times$ with $n(\mr i^t,T)=2$ become dots if both incoming edges are fully expanded. 
Therefore, we have an additional expansion of $\mr{i}_t$. 
This expansion does not produce new poles. 
The summation label $I\subset T'_\times$ corresponds to those crosses in $T_\times$ which became dots and got expanded. 
\end{proof}

We note that all the poles of every monomial in $\chi_q^{\mr{FM}}(C)$ belong to the angles of the dots in $C$ or to the crosses $\mr{i}^t$ with $n(\mr{i}^t, T)=2$. 

\subsection{Classification of thin modules}
Now we are ready to give a classification of irreducible highest $\ell$-weight thin $\udr$-modules.

\begin{thm}\label{thm:thin classification}
    The module $L_\G$ is thin if and only if $\G=\G_C$ for some balanced contour $C$. 
    In that case, $\chi_q(L_\G)=\chi_q^{\mr{FM}}(C)$ is given by \eqref{eq:FM expansion of a contour}. 
\end{thm}
\begin{proof}
Let $C$ be a balanced contour and $\G=\G_C$. 
Then the FM expansion of $C$ is well defined and is given by  \eqref{eq:FM expansion of a contour}. 
Moreover, the conditions of Theorem \ref{q char of thin modules} clearly hold for $\chi_q^{\rm{FM}}(C)$. 
Therefore, $L_\G$ is thin and $\chi_q(L_\G)=\chi_q^{\mr{FM}}(C)$.

Suppose $\G$ does not correspond to a contour. 
Then we have two dots whose angles intersect. Then $L_\G$ is not thin. 

For example, suppose that we have two dots of the same color $\mr{i}_t$ and $\mr{i}_{t'}$.
Suppose that the ray of the angle of $\mr{i}_t$ in the $j$-th direction intersects the ray of the angle of $\mr{i}_{t'}$ in the $k$-th direction at $tq_j^{-2r_1}=t'q_k^{-2r_2}$ where $r_1,r_2\in\Z_{\geq 0}$.  

Assume $L_\G$ is thin. 
Then by Theorem \ref{thm:not thin module}, the monomial 
$$
\gamma'=\gamma \prod_{m=0}^{r_1-1} A_{i,tq_j^{-2m}}^{-1} A_{k,tq_j^{-2m-1}}^{-1}\prod_{n=0}^{r_2-1}A_{i,t'q_k^{-2n}}^{-1} A_{j,t'q_k^{-2n-1}}^{-1},
$$
obtained by the expansion along the intersecting rays, is in $\chi_q(L_\G)$. 
The $\ell$-weight $\G'$ has a double pole of color $i$. 
It is a contradiction to Corollary \ref{cor:poles of thin modules}. 

The case of dots of different colors is proved in the same way.
\end{proof}

Next we classify irreducible thin finite-dimensional modules.

\begin{cor}
\label{cor:thin fd classification}
    The module $L_\G$ is finite-dimensional and thin if and only if $\G=\G_C$ for some finite balanced contour $C$.  
\end{cor}
\begin{proof}
The $q$-character $\chi_q(L_\G)$ is finite if and only if the contour $C$ is finite. 
The corollary follows from Theorem \ref{thm:thin classification}.
\end{proof}

It is easy to determine which finite-dimensional thin irreducible modules are prime. 

We say that a contour $C$ is a union of contours $C_1,\dots,C_n$ if the sets of dots, crosses, and angles of $C$ are disjoint unions of the sets of dots, crosses, and angles of $C_1,\dots, C_n$.

In the next corollary, we use the Drinfeld coproduct, \eqref{eq:loop coproduct}. 

\begin{prp} 
\label{cor:thin prime classification}
Let $C$ be a finite balanced contour. 
Let $C=C_1\sqcup C_2\sqcup\dots\sqcup C_n$ where $C_i$ are finite balanced contours. Let $\G, \G_i$ be $\ell$-weights corresponding to $C,C_i$, such that $\prod_{i=1}^n\G_i=\G$. Then
    \eq{\label{eq:tensor product of thin modules}
    L_\G\cong L_{\G_1}\otimes L_{\G_2}\otimes \dots \otimes L_{\G_n}.
    }
\end{prp}
\p{
Using formulas for the action \eqref{eq:action formulas} and \eqref{eq:FM expansion of a contour}, we see that the tensor product is well-defined.

By \eqref{eq:FM expansion of a contour} and Theorem \ref{thm:thin classification}, we have  $\chi_q(L_C)=\prod_{m=1}^n\chi_q(L_{C_m})$. Since $L_C$ is irreducible, the proposition follows.
} 
Note that the order of factors in \eqref{eq:tensor product of thin modules} is irrelevant. 
The products in different orders are all isomorphic to $L_C$ and therefore to each other.

In particular, we have the description of all prime modules.
\begin{cor}
\label{cor:thin fd prime classification} 
 The module $L_\G$ is finite-dimensional, thin, and prime if and only if $\G=\G_C$ for some closed connected contour $C$.  
\end{cor}
\begin{proof}
    The only if part of the corollary follows from Corollary \ref{cor:thin fd classification} and Proposition \ref{cor:thin prime classification}. 
    
    The if part follows from the fact that the $q$-character of $L_\G$ for a closed connected contour is not a non-trivial product of $q$-characters. 
    Indeed, after normalizing the factors to have constant term $1$, positivity and squarefreeness force their box sets to be disjoint. 
    Each box and its required predecessors must lie in the same factor. 
    These dependencies connect the contour, so one factor is $1$.
\end{proof}
Therefore, the prime thin finite-dimensional modules are parametrized by closed connected contours in the Kagome lattice like the one in Figure \ref{fig: a finite contour}. 
We study such modules further in Section \ref{sec:corollaries of the main theorem}.

\section{Classification of finite-dimensional modules}
\label{sec:finite-dimensional modules}

In this section, we classify finite-dimensional irreducible $\udr$-modules. 

From the triangular decomposition \eqref{eq:triangular} we see that any finite-dimensional irreducible $\udr$-module is a highest $\ell$-weight module. 
The classification problem thus reduces to classifying all $\ell$-weights $\G$ for which $L_\G$ is finite-dimensional.

\subsection{Admissible configurations}

We first recall the classification of finite-dimensional $U_q\tl{\fk{sl}}_2$-modules.
It is well-known that an irreducible $U_q\tl{\fk{sl}}_2$-module is finite-dimensional if and only if it is a highest $\ell$-weight module and the highest $\ell$-weight is of the form $\pm q^{\deg P}\,P(q^{-1}/z)/P(q/z)$ where $P(x)\in 1+x\C[x]$. 
The polynomial $P(x)$ is called a Drinfeld polynomial.

We call a pair of multisets of poles and zeros of rational functions of the form $P(q^{-1}/z)/P(q/z)$, $P(x)\in \C[x]$, repeated according to their multiplicities, by an $\fk{sl}_2$ configuration.

There are several convenient ways to describe the $\fk{sl}_2$ configurations.

One way is the following condition. 
An $\fk{sl}_2$ configuration is a pair of non-intersecting multisets of zeros and poles of the same finite cardinality such that for each $s\in\C^\times$, the set $s q^{2\Z_{\geq 0}}$ does not contain more zeros than poles (both counted with multiplicities).

Another way corresponds to the presentation of an irreducible $U_q\tl{\fk{sl}}_2$-module as a tensor product of evaluation modules in a generic position. 
For $s,s',t,t'\in\C^{\times}$, we say that the pairs $(s,t)$, $(s',t')$ are in a generic position if $t=q^{2m}s$, $t'=q^{2m'}s'$, $m,m'\in\Z_{>0}$, and if $s'/s$, $t'/s$ are either both in the set $\{1,q^2,q^4,\dots, q^{2m}\}$ or both not in that set, assuming $m\geq m'$ (interchange the pairs if $m'>m$).

Then an $\fk{sl}_2$ configuration is a finite multiset of pairs $(s_i,t_i)$ such that every two pairs are in a generic position and multisets $\{s_i\}$ of zeros and $\{t_i\}$ of poles do not intersect.

The bijection between poles and zeros is established by classifying all zeros and poles into lattices of the form $sq^{2\Z}$ and then matching a pole with a zero in the same lattice in the same way as parenthesis matching. 

\medskip

We now define an admissible configuration. 
We will show that the poles and zeros of the highest $\ell$-weight $\G$ of $L_{\G}$ form an admissible configuration if and only if $L_{\G}$ is finite-dimensional; see Theorem \ref{thm:admissible}.

Recall the notion of colored Kagome lattices and marked points in $\C^\times$ from Section \ref{subsec:kagome lattices}. 
Each $t\in\C^\times$ belongs to three colored Kagome lattices. 
A marked point is a point $t\in\C^\times$ marked with a colored dot or cross, where the dots correspond to poles and the crosses to zeros. 
For each marked point, we have a unique colored Kagome lattice containing this point.

Let $T$ be a finite multiset of marked points in the same colored Kagome lattice, where each point can appear in $T$ marked as a dot (several times) or as a cross (several times) but not both.

\begin{dfn}
We call $T$ an admissible configuration if, forgetting the colors, the dots and crosses on each lattice line $sq_i^{\Z}$, $s\in\C^\times$, of the colored Kagome lattice form an $\fk{sl}_2$ configuration (with $q^2$ replaced by $q_i$).

A collection $T$ of marked points in $\C^\times$ is said to be an admissible configuration if the marked points of $T$ in the same colored Kagome lattice form an admissible configuration.
\end{dfn}

\subsection{Admissible configurations and paths in Kagome lattices}
We provide an alternative characterization of admissible configurations. 
Namely, we show that they are in bijection with a certain set of paths in the colored Kagome lattices, see Theorem \ref{thm:admissibles are closed contours}. 

\medskip

We first define an admissible path in a colored Kagome lattice. 

Consider a sequence $T=(t_1,t_2,\dots,t_{2n})$ of (possibly repeated) lattice points such that $t_{i-1}$, $t_i$ lie on the same lattice line and $t_{i-1}\ne t_i$, $i=1,2,\dots,2n$, where $t_0=t_{2n}$. 

We define the edge $e_i$ that connects $t_{i-1}$, $t_i$, $i=1,2,\dots,2n$, to be the set of all the lattice points between $t_{i-1}$ and $t_i$, including both $t_{i-1}$, $t_i$.

\begin{dfn}
The sequence of points $T$ along with edges $e_r$, $r=1,2,\dots,2n$, is said to be a simple admissible path if the following three conditions are satisfied. 
First, consecutive edges, that is, $e_{r-1}$, $e_r$, $r=1,2,\dots,2n-1$, with $e_0=e_{2n}$, $e_1=e_{2n+1}$ form an angle of $120$ degrees. 
Second, if two non-consecutive edges have more than one point in common, then one edge is completely contained in the other. 
Third, if $t_r=t_{r'}$ is a vertex of color $i$, the unordered pairs of outward directions of $(e_r,e_{r+1})$ and $(e_{r'},e_{r'+1})$ are both $\{q_j,q_k\}$ or both $\{q_j^{-1},q_k^{-1}\}$, where $\{i,j,k\}=\{1,2,3\}$.
 \end{dfn}
 
The first condition is similar to the definition of contours. 
This means that the edges $e_i$ and $e_{i+1}$ start from $t_i$ either both in the directions $q_j^{-1}$ or both in the directions $q_j$. 
In the first case, we set $t_i$ to be a dot (a pole), in the second case, we set $t_i$ to be a cross (a zero). 
Then for every edge $e_i$ one of the ends $t_{i-1}, t_i$ is a cross, and the other end is a dot. 
Thus, for every edge $e_i$ we have a pair $(s_i,s'_i)$ where $s_i$ is a cross and $s'_i$ is a dot.

The second condition ensures that pairs $(s_i,s'_i)$ are all in generic positions.

The third condition ensures that if $t_i=t_j$ then both occurrences $t_i$ and $t_j$ are either dots of the same color or crosses of the same color.

\begin{dfn}
A finite union of simple admissible paths in the same colored Kagome lattice is called an admissible path in a colored Kagome lattice if any two edges on the same straight line are in generic position and if no dot in one simple admissible path has the same position as a cross in another simple admissible path.

An arbitrary finite union of admissible paths in different colored Kagome lattices is called an admissible path. 
\end{dfn}

We note that a closed contour is an admissible path. 
Closed contours are exactly those admissible paths in which any two edges in the same colored Kagome lattice have at most one common point, and this point is an end.

An admissible path is called an elementary admissible path if it cannot be expressed as a union of non-empty admissible paths. 
In particular, an elementary admissible path is a simple admissible path.

A closed connected contour is an elementary admissible path.

\begin{figure}[htbp]
\centering
\begin{minipage}[b]{0.45\textwidth}
    \begin{subfigure}{\linewidth}
    \centering
    \begin{tikzpicture}[scale=0.75]
    \def\xstart{-5}
    \def\xend{3}
    \def\ystart{0.7}
    \def\yend{2.8}
    \useasboundingbox (\xstart,\ystart) rectangle (\xend,\yend);
    \clip (\xstart,\ystart) rectangle (\xend,\yend);
    \grid{-8/8/-6/6}
    \pole{-1/2/blue}
    \pole{4/1/red}
    \pole{2/1/red}
    \pole{5/3/mygreen}
    \pole{1/3/mygreen}
    \zero{5/2/blue}
    \zero{0/3/red}
    \zero{4/3/red}
    \zero{-1/1/mygreen}
    \zero{1/1/mygreen}
    \garrow{blue}{-1/2/0/3}
    \garrow{blue}{-1/2/-1/1}
    \garrow{red}{2/1/-1/1}
    \garrow{red}{2/1/4/3}
    \garrow{red}{4/1/5/2}
    \garrow{red}{4/1/1/1}
    \garrow{red}{2/1.05/1/1.05}
    \garrow{mygreen}{5/3/4/3}
    \garrow{mygreen}{5/3/5/2}
    \garrow{mygreen}{1/3/1/1}
    \garrow{mygreen}{1/3/0/3}
    \end{tikzpicture}
    \caption{An admissible path with overlapping edges.}
    \label{fig:genralized contour}
    \end{subfigure} 

\vspace{5pt}

    \begin{subfigure}{\linewidth}
    \centering
    \begin{tikzpicture}[scale=0.75]
    \def\xstart{-5}
    \def\xend{3}
    \def\ystart{0.7}
    \def\yend{4.5}
    \useasboundingbox (\xstart,\ystart) rectangle (\xend,\yend);
    \clip (\xstart,\ystart) rectangle (\xend,\yend);
    \grid{-8/8/-6/6}
    \pole{1/4/blue}
    \pole{4/1/red}
    \pole{5/3/mygreen}
    \pole{3/5/mygreen}
    \zero{5/2/blue}
    \zero{2/5/red}
    \zero{1/3/mygreen}
    \zero{3/1/mygreen}
    \garrow{blue}{1/4/2/5}
    \garrow{blue}{1/4/1/3}
    \garrow{red}{4/1/5/2}
    \garrow{red}{4/1/3/1}
    \garrow{mygreen}{5/3/1/3}
    \garrow{mygreen}{5/3/5/2}
    \garrow{mygreen}{3/5/3/1}
    \garrow{mygreen}{3/5/2/5}
    \end{tikzpicture}
    \caption{An admissible path with a transverse intersection.}
    \label{fig:genralized contour with self intersection}
    \end{subfigure}
\end{minipage}
\hfill
\begin{minipage}[b]{0.45\textwidth}
    \begin{subfigure}{\linewidth} 
    \centering
    \begin{tikzpicture}[scale=0.75]
    \def\xstart{-4.5}
    \def\xend{4.5}
    \def\ystart{0.1}
    \def\yend{6.9}
    \useasboundingbox (\xstart,\ystart) rectangle (\xend,\yend);
    \clip (\xstart,\ystart) rectangle (\xend,\yend);
    \grid{-8/8/-6/9}
    \pole{-3/2/blue}
    \pole{1.9/3/red}
    \pole{2.1/3/red}
    \pole{6/5/red}
    \pole{-2/1/red}
    \pole{7/7/mygreen}
    \zero{7/6/blue}
    \zero{4/5/red}
    \zero{6/7/red}
    \zero{0/3/red}
    \zero{-2/3/red}
    \zero{-3/1/mygreen}
    \garrow{mygreen}{7/7/6/7}
    \garrow{mygreen}{7/7/7/6}
    \garrow{red}{6/5/7/6}
    \garrow{red}{6/5/4/5}
    \garrow{red}{2/3/4/5}
    \garrow{red}{2/3/0/3}
    \garrow{red}{-2/1/0/3}
    \garrow{red}{-2/1/-3/1}
    \garrow{blue}{-3/2/-3/1}
    \garrow{blue}{-3/2/-2/3}
    \garrow{red}{2/3/-2/3}
    \garrow{red}{2/3/6/7}
    \garrow{red}{1.95/3/3.95/5}
    \garrow{red}{2/3.05/0/3.05}
    \end{tikzpicture}
    \caption{An admissible path with double poles.}
    \label{fig:genralized contour with double poles}
    \end{subfigure}
\end{minipage}
\caption{Some elementary admissible paths.}
\label{fig:general contours}\end{figure}
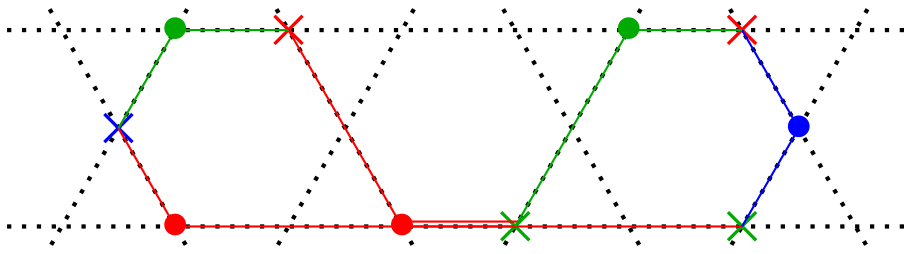
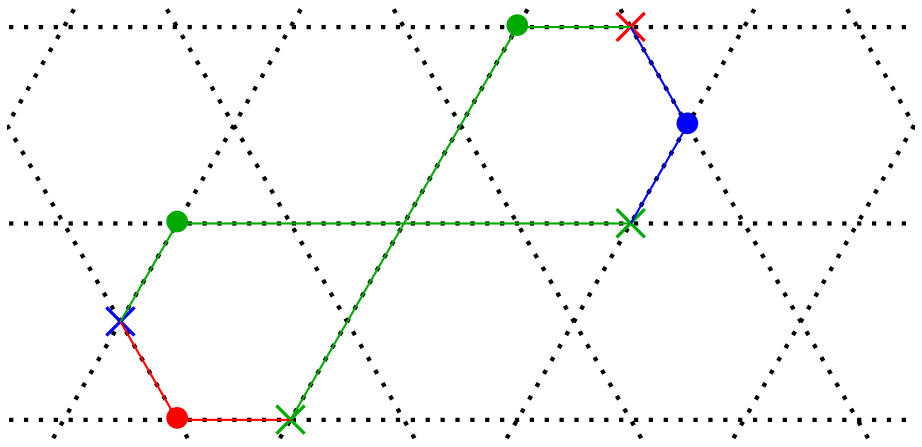
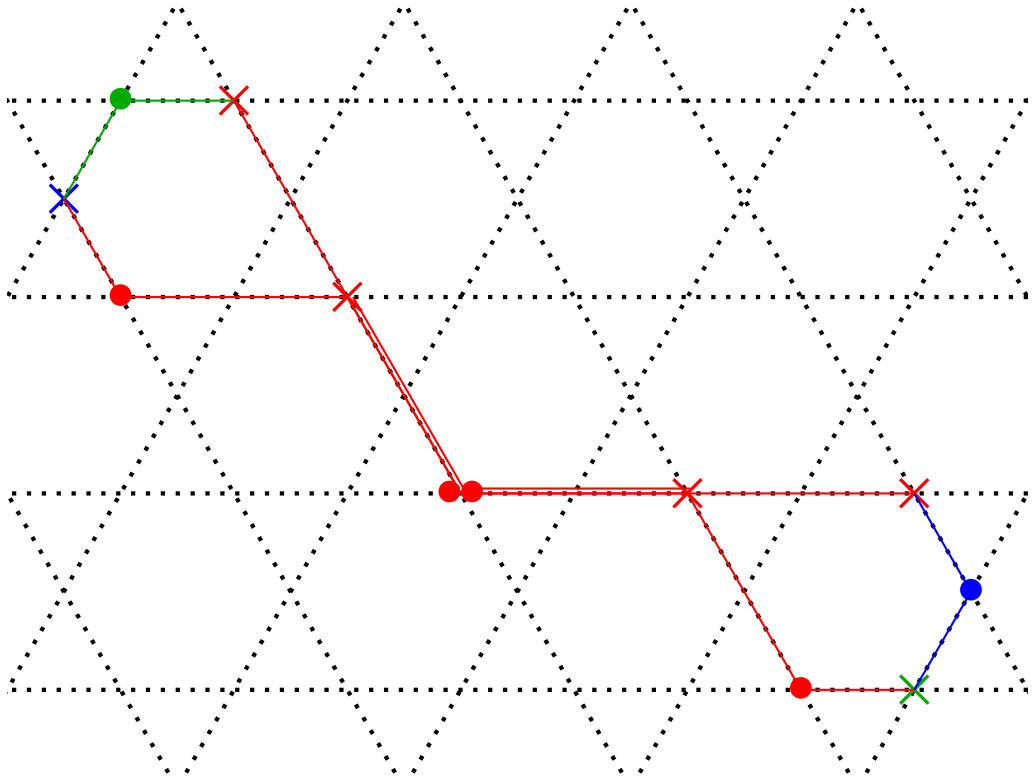

Some elementary admissible paths are shown in Figure \ref{fig:general contours}.

Two admissible paths are called equivalent, if the multiset of all edges in those paths is the same.

\begin{thm}\label{thm:admissibles are closed contours} 
The set of admissible configurations in $\C^\times$ is in bijection with the set of equivalence classes of admissible paths. 
\end{thm} 
\begin{proof} 
Let $T$ be an admissible configuration of marked points. 
We construct an admissible path $C$ corresponding to $T$.

Without loss of generality, we can assume that $T$ is in a colored Kagome lattice.

The dots and crosses of $T$ on the same lattice line in a colored Kagome lattice  form an $\mathfrak{sl}_2$ configuration. 
This configuration can be uniquely represented as a union of edges in a generic position. 
Each cross and dot belongs to exactly two lines and therefore to two edges.

Thus, the union of all edges forms an admissible path in the Kagome lattice.

Conversely, by the very definition, given an admissible path, the multiset of dots and crosses forms an admissible configuration. 
\end{proof}

\subsection{Admissible configurations and finite-dimensional \texorpdfstring{$U_q\tl{\fk{sl}}_{2\vert 1}$}{-}-modules}

The definition of admissible configurations, Proposition \ref{adm=sl21}, and Theorem \ref{thm:admissible} below are based on the classification of finite-dimensional $U_q\tl{\fk{sl}}_{2\vert 1}$-modules. 

Let $\G=\big(\G_1(z),\G_2(z),\G_3(z)\big)$ be a triple of balanced rational functions. 
For  $\{i,j,k\}=\{1,2,3\}$, let the pair $\G_{(k)}=\big(\G_i(z),\G_j(z)\big)$ be obtained by removing $\G_k(z)$ from the triple $\G$.

We have homomorphisms $U_{q_k}\tl{\fk{sl}}_{2\vert 1}\to \udr$, $k=1,2,3$. 
Let $L_{\G_{(k)}}$ be the irreducible highest $\ell$-weight $U_{q_k}\tl{\fk{sl}}_{2\vert 1}$-module of highest $\ell$-weight $\G_{(k)}$. 

Clearly, if $L_{\G}$ is finite-dimensional, then  $L_{\G_{(k)}}$, $k=1,2,3$, is finite-dimensional. 
A classification of finite-dimensional irreducible $U_q\tl{\fk{sl}}_{m\vert n}$-modules $(m\ne n)$ in terms of the distinguished Dynkin diagram is known; see \cite{Z96} for the Yangian case and \cite{Zh14} for the quantum affine case. 
Every finite-dimensional irreducible $U_q\tl{\fk{sl}}_{m\vert n}$-module is a highest $\ell$-weight module. 
The component of the highest $\ell$-weight corresponding to the first $m-1$, respectively last $n-1$, bosonic roots is the same as that of a finite-dimensional irreducible $U_q\tl{\fk{sl}}_2$-module, respectively $U_{q^{-1}}\tl{\fk{sl}}_2$-module. 
The component of the highest $\ell$-weight corresponding to the fermionic root is any balanced rational function. 

A change of highest $\ell$-weights for different Dynkin diagrams for the case of Yangian is in \cite{L22}. 
We now rewrite it for the image of the homomorphism $U_{q_k}\tl{\fk{sl}}_{2\vert 1}\to\udr$.

\begin{figure}[htbp]
\begin{subfigure}{0.3\textwidth}
\centering
    \begin{tikzpicture}
        \tikzmath{\a = 1; \b = 0.025; \e=0.1; \sh = 6;}
        \node[circle, draw=mygreen, thick, inner sep = 0pt, minimum size=5.5pt] at (\sh-\b,\a*1.732) {};
        \node at (\sh-\a,0) {$\textcolor{blue}{\otimes}$};
        \node[circle, draw=red, thick, inner sep = 0pt, minimum size=5.5pt] at (\sh+\a,0) {};
        \node at (\sh-0.7*\a-2.5*\e,\a*0.866) {$-\A_2$};
        \node at (\sh,-0.2) {$-\A_3$};
        \node at (\sh+\a, -0.3) {$2$};
        \node at (\sh-\a, -0.3) {$1$};
        \node at (\sh-\b, \a*1.732+0.3) {$3$};
        \draw[-](\sh+\a-\e,0) -- (\sh-\a+\e,0);
        \draw[-](\sh-\b-\e/2,\a*1.732-\e*0.866) -- (\sh-\a+\e/2,0+\e*0.866);
    \end{tikzpicture}
    \caption{}
    \label{fig:diagram b}
\end{subfigure}
\begin{subfigure}{0.3\textwidth}
\centering
    \begin{tikzpicture}
        \tikzmath{\a = 1; \b = 0.025; \e=0.1; \sh = 6;}
        \node[circle, draw=mygreen, thick, inner sep = 0pt, minimum size=5.5pt] at (2*\sh-\b,\a*1.732) {};
        \node[circle, draw=blue, thick, inner sep = 0pt, minimum size=5.5pt] at (2*\sh-\a,0) {};
        \node at (2*\sh+\a,0) {$\textcolor{red}{\otimes}$};
        \node at (2*\sh+0.7*\a+1.5*\e,0.866*\a) {$-\A_1$};
        \node at (2*\sh,-0.2) {$-\A_3$};
        \node at (2*\sh+\a, -0.3) {$2$};
        \node at (2*\sh-\a, -0.3) {$1$};
        \node at (2*\sh-\b, \a*1.732+0.3) {$3$};
        \draw[-](2*\sh+\a-\e,0) -- (2*\sh-\a+\e,0);
        \draw[-] (2*\sh+\a-\e/2,0+\e*1.732/2) -- (2*\sh-\b+\e/2,\a*1.732-\e*1.732/2);
    \end{tikzpicture}
    \caption{}
    \label{fig:diagram r}
\end{subfigure}
\begin{subfigure}{0.3\textwidth}
\centering
    \begin{tikzpicture}
        \tikzmath{\a = 1; \b = 0.025; \e=0.1; \sh = 6;}
        \node at (3*\sh-\b,\a*1.732) {$\textcolor{mygreen}{\otimes}$};
        \node[circle, draw=blue, thick, inner sep = 0pt, minimum size=5.5pt] at (3*\sh-\a,0) {};
        \node[circle, draw=red, thick, inner sep = 0pt, minimum size=5.5pt] at (3*\sh+\a,0) {};
        \node at (3*\sh-0.7*\a-2.5*\e,\a*0.866) {$-\A_2$};
        \node at (3*\sh+0.7*\a+1.5*\e,0.866*\a) {$-\A_1$};
        \node at (3*\sh+\a, -0.3) {$2$};
        \node at (3*\sh-\a, -0.3) {$1$};
        \node at (3*\sh-\b, \a*1.732+0.3) {$3$};
        \draw[-] (3*\sh+\a-\e/2,0+\e*1.732/2) -- (3*\sh-\b+\e/2,\a*1.732-\e*1.732/2);
        \draw[-](3*\sh-\b-\e/2,\a*1.732-\e*0.866) -- (3*\sh-\a+\e/2,0+\e*0.866);
    \end{tikzpicture}
    \caption{}
    \label{fig:diagram g}
\end{subfigure}
\caption{Dynkin diagrams of $\fk{g}$ with two bosonic roots and one fermionic root.}
    \label{fig:Dynkin diagrams}
\end{figure}
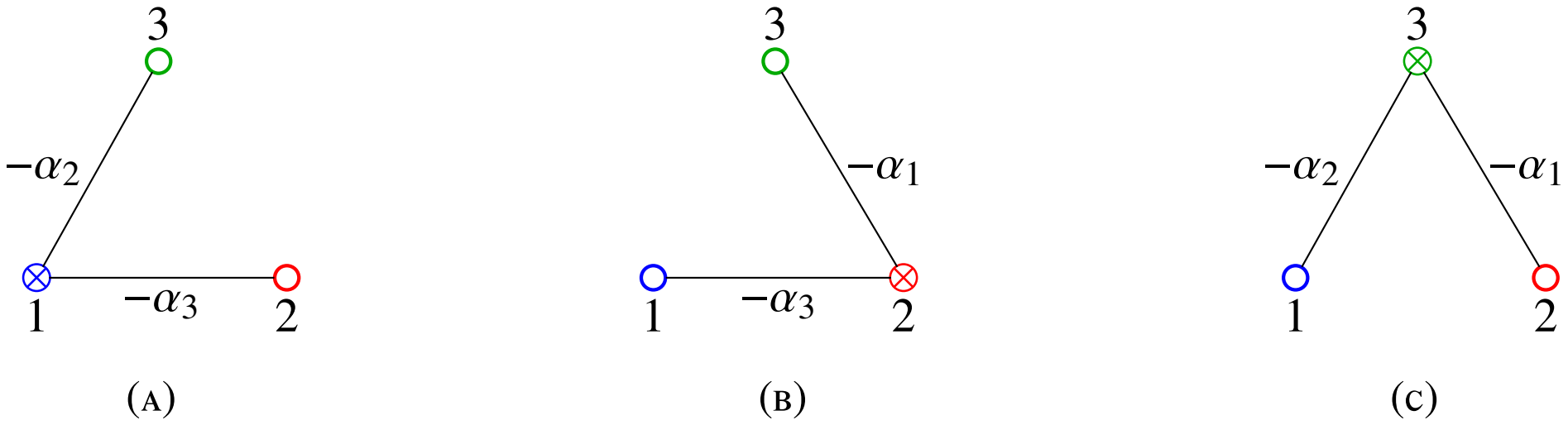

In addition to the all-fermionic Dynkin diagram in Figure \ref{fig:Dynkin diagram F}, the algebra $\udr$ has three more Dynkin diagram realizations, where two roots are bosonic and one root is fermionic. 
These Dynkin diagrams are shown in Figure \ref{fig:Dynkin diagrams}.

Let $\G^{(i)}=\big(\G^{(i)}_1(z), \G^{(i)}_2(z), \G^{(i)}_3(z)\big)$ be the highest $\ell$-weight of $L_{\G}$ with respect to the Dynkin diagram, where the $i$-th node is fermionic, and the other two nodes are bosonic.

\begin{lem}\label{lem:change of l-weights}
Suppose that $\G_l(z)=\zeta_l(z)/\eta_l(z)$, $l=1,2,3$, such that $\zeta_l$, $\eta_l$ are relatively prime polynomials of degree $d_l$ with nonzero constant terms and let $\{i,j,k\}=\{1,2,3\}$. 
Then 
\eq{\label{eq:change of l-weights}
\G^{(i)}_i(z)=\frac{1}{\G_i(z)}\ ,\quad \G^{(i)}_j(z)=q_k^{d_i}\,\frac{\zeta_i(q_k^{-1}z)}{\eta_i(q_kz)}\,\G_j(z) \ ,\quad \G^{(i)}_k(z)=q_j^{d_i}\,\frac{\zeta_i(q_j^{-1}z)}{\eta_i(q_jz)}\,\G_k(z) \ .
}
\end{lem}
\begin{proof}
    Note that the $\{m,i\}$ nodes, $m=j,k$, form the image of the homomorphism $U_{q_{im}}\tl{\fk{sl}}_{2\vert 1}\to \udr$. 
    Thus, \eqref{eq:change of l-weights} follows from the corresponding result for $U_q\tl{\fk{sl}}_{2\vert 1}$.

    Combining equation (2.66) in \cite{T20} which gives a change of $\ell$-weight formula from $\fk{gl}_{m\vert n}$ Yangian to $\fk{sl}_{m\vert n}$ Yangian, with Theorem 4.6 in \cite{L22} which gives a change of $\ell$-weight formula for different parities of $\fk{gl}_{m\vert n}$ Yangian, one obtains the change of the $\ell$-weight formulas in the case of Yangians of $\fk{sl}_{m\vert n}$.

    The proof in the quantum affine case is completely parallel.
\end{proof}

We now formulate the above change of the highest $\ell$-weight formula in terms of configuration of poles and zeros of the highest $\ell$-weight $\G$.

Let $T$ be a finite multiset of marked points in $\C^\times$. 

\begin{figure}[htbp]
\centering
\begin{subfigure}{0.1\textwidth}
\centering
\begin{tikzpicture}[scale=0.75]
\def\xstart{4}
\def\xend{6}
\def\ystart{-1.3}
\def\yend{1.3}
    \useasboundingbox (\xstart,\ystart) rectangle (\xend,\yend);
    \clip (\xstart,\ystart) rectangle (\xend,\yend);
    \grid{-8/8/-6/6}
    \pole{-4/1/red}
    \pole{-5/-1/mygreen}
    \pole{-5/0/blue}
    \garrow{blue,->,thick}{-5/0/-5/-0.85}
    \garrow{blue,->,thick}{-5/0/-4.1/0.9}
\end{tikzpicture}
\caption{}
\label{fig:odd reflection A}
\end{subfigure}
\hspace{0.01\linewidth}
\begin{subfigure}{0.1\textwidth}
\centering
\begin{tikzpicture}[scale=0.75]
\def\xstart{4}
\def\xend{6}
\def\ystart{-1.3}
\def\yend{1.3}
    \useasboundingbox (\xstart,\ystart) rectangle (\xend,\yend);
    \clip (\xstart,\ystart) rectangle (\xend,\yend);
    \grid{-8/8/-6/6}
    \zero{-5/1/mygreen}
    \zero{-6/-1/red}
    \zero{-5/0/blue}
    \garrow{blue,->,thick}{-5/0/-5/0.85}
    \garrow{blue,->,thick}{-5/0/-5.9/-0.9}
\end{tikzpicture}
\caption{}
\label{fig:odd reflection B}
\end{subfigure}
\hspace{0.01\linewidth}
\begin{subfigure}{0.15\textwidth}
\centering
\begin{tikzpicture}[scale=0.75]
\def\xstart{2.2}
\def\xend{4.8}
\def\ystart{-2.2}
\def\yend{0.4}
    \useasboundingbox (\xstart,\ystart) rectangle (\xend,\yend);
    \clip (\xstart,\ystart) rectangle (\xend,\yend);
    \grid{-8/8/-6/6}
    \pole{-3/0/blue}
    \pole{-5/-1/mygreen}
    \pole{-4/-1/red}
    \garrow{red,->,thick}{-4/-1/-3.1/-0.1}
    \garrow{red,->,thick}{-4/-1/-4.85/-1}
\end{tikzpicture}
\caption{}
\label{fig:odd reflection C}
\end{subfigure}
\hspace{0.01\linewidth}
\begin{subfigure}{0.15\textwidth}
\centering
\begin{tikzpicture}[scale=0.75]
\def\xstart{2.2}
\def\xend{4.8}
\def\ystart{-2.2}
\def\yend{0.4}
    \useasboundingbox (\xstart,\ystart) rectangle (\xend,\yend);
    \clip (\xstart,\ystart) rectangle (\xend,\yend);
    \grid{-8/8/-6/6}
    \zero{-5/-2/blue}
    \zero{-3/-1/mygreen}
    \zero{-4/-1/red}
    \garrow{red,->,thick}{-4/-1/-4.9/-1.9}
    \garrow{red,->,thick}{-4/-1/-3.15/-1}
\end{tikzpicture}
\caption{}
\label{fig:odd reflection D}
\end{subfigure}
\hspace{0.01\linewidth}
\begin{subfigure}{0.15\textwidth}
\centering
\begin{tikzpicture}[scale=0.75]
\def\xstart{2}
\def\xend{5}
\def\ystart{-0.5}
\def\yend{2.1}
    \useasboundingbox (\xstart,\ystart) rectangle (\xend,\yend);
    \clip (\xstart,\ystart) rectangle (\xend,\yend);
    \grid{-8/8/-6/6}
    \pole{-3/0/blue}
    \pole{-4/1/red}
    \pole{-3/1/mygreen}
    \garrow{mygreen,->,thick}{-3/1/-3/0.15}
    \garrow{mygreen,->,thick}{-3/1/-3.85/1}
\end{tikzpicture}
\caption{}
\label{fig:odd reflection E}
\end{subfigure}
\hspace{0.01\linewidth}
\begin{subfigure}{0.15\textwidth}
\centering
\begin{tikzpicture}[scale=0.75]
\def\xstart{2}
\def\xend{5}
\def\ystart{-0.5}
\def\yend{2.1}
    \useasboundingbox (\xstart,\ystart) rectangle (\xend,\yend);
    \clip (\xstart,\ystart) rectangle (\xend,\yend);
    \grid{-8/8/-6/6}
    \zero{-3/2/blue}
    \zero{-2/1/red}
    \zero{-3/1/mygreen}
    \garrow{mygreen,->,thick}{-3/1/-3/1.85}
    \garrow{mygreen,->,thick}{-3/1/-2.15/1}
\end{tikzpicture}
\caption{}
\label{fig:odd reflection F}
\end{subfigure}
\caption{The odd reflections.}
\label{fig:odd reflections}
\end{figure}
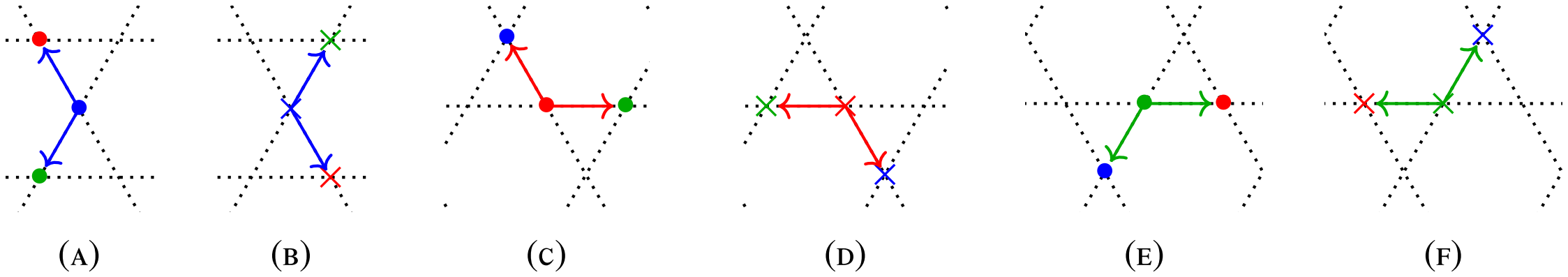

We define the $i$-th odd reflection on $T$ as follows. 
A dot $t\in T$ of color $i$ produces a dot $tq_j^{-1}$ of color $k$ and a dot $tq_k^{-1}$ of color $j$ in the same colored Kagome lattice as $t$. 
Similarly, a cross $t\in T$ of color $i$ produces a cross $tq_j$ of color $k$ and a cross $tq_k$ of color $j$. 
This is shown in Figure \ref{fig:odd reflections}. 
These newly produced dots and crosses are superimposed on the marked points of $T$. 
A dot and a cross of the same color at the same point cancel each other out. 
Finally, the dots of color $i$ become crosses of color $i$ and the crosses of color $i$ become dots of color $i$. 

Let $T^{(i)}$ be the collection of marked points obtained from $T$ after the $i$-th odd reflection. 

If $\G$ is the $\ell$-weight corresponding to configuration $T$, then clearly $\G^{(i)}$ corresponds to $T^{(i)}$.

\begin{prp}\label{adm=sl21}
 The poles and zeros of $\G$ form an admissible configuration if and only if $L_{\G_{(k)}}$ is a finite-dimensional $U_{q_k}\tl{\fk{sl}}_{2\vert 1}$-module, $k=1,2,3$.
\end{prp}
\begin{proof}
Let $T$ be an admissible configuration and let $\G$ be the corresponding $\ell$-weight.

Let us consider, for example,  $U_{q_1}\tl{\fk{sl}}_{2\vert 1}$ and $\G_{(1)}$.
Then by Lemma \ref{lem:change of l-weights},  the corresponding module is finite-dimensional if and only if the poles and zeros of $\G^{(3)}_2(z)$ are an $\fk{sl}_2$ configuration. 

Combinatorially, this is understood as follows. 
Consider a straight line on a Kagome lattice in the direction of $q_1$. 
Such a line contains only red and green dots and crosses. 
Then the  poles and zeros of  $\G^{(3)}_2$ are red dots and crosses in $T$ together with red dots and crosses obtained from green dots and crosses of $T$ as in Figures \ref{fig:odd reflection E}, \ref{fig:odd reflection F}.

Since $T$ was admissible, the red and green dots and crosses of $T$ formed an $\fk{sl}_2$ configuration (forgetting colors). 
In particular, we had pairs $(s_i, t_i)$ of crosses and dots in generic position.  
Note that the $s_i$ are distinct from the $t_j$.
We claim that if two edges were in a generic position, they stay in a generic position after applying moves of Figures \ref{fig:odd reflection E}, \ref{fig:odd reflection F} (or edges can disappear). 
Since dots and crosses only move by $q_1^{\mp 1}$, the general position can be lost only if two dots (or crosses) were at the same node of the Kagome lattice and only one of them moved. 
But such dots (or crosses) have the same color and move (or stay) together.

Thus, $U_{q_1}\tl{\fk{sl}}_{2\vert 1}$-module of highest $\ell$-weight $\G_{(1)}$ is finite-dimensional.

Conversely, if $U_{q_1}\tl{\fk{sl}}_{2\vert 1}$-module of highest $\ell$-weight $\G_{(1)}$ is finite-dimensional, then on our straight line there is a red $\fk{sl}_2$ configuration and some green dots and crosses. 
Using Lemma \ref{lem:change of l-weights}, for the same line on $T$ we have red dots and crosses, while green dots and crosses produce unit edges in the $q_1$-direction where left and right ends have different color. 
Clearly, such edges are in general position to other edges unless the red dot (or cross) of that short edge meets a red cross (or dot) of some other edge. 
But in this case, we have a cancellation and the two edges combine into one.

Therefore, $T$ has an $\fk{sl}_2$ configuration on that line.

The lines in the directions of $q_2$ and $q_3$ are the same by the symmetry of our constructions. 
\end{proof}

\subsection{Classification of finite-dimensional \texorpdfstring{$\udr$}{-}-modules.}

First, we prepare the following important lemma.

Let $\{i,j,k\}=\{1,2,3\}$.
Let $f_{ij}$ be a generator of subalgebra $\cl{B}_{ij}$ which is the image of $U_{q_k}\mathfrak{sl}_2$ in $\udr$ as in Lemma \ref{lem:uqsl2 in uqg}. 
For any $\udr$-module $V$, let  $V_{ij}$ be the set of vectors in $V$ where the action of $f_{ij}$ is locally nilpotent:
$$
V_{ij}=\{v\in V  \ |\ f_{ij}^N v=0 \ \textrm{for some } N\in\Z_{>0}\}.
$$

\begin{lem}\label{f-nilpotent submodule}
    The set $V_{ij}$ is a $\udr$-submodule of $V$.
\end{lem}
\begin{proof}
Clearly, $V_{ij}$ is a subspace of $V$.
We check that $V_{ij}$ is invariant under the action of $\udr$.

Since $(X_{i,0}^-)^2=0$, we have $f_{ij}X^-_{i,0}=q_kX^-_{i,0}f_{ij}$ and  $f_{ij}X^-_{j,0}=q_{k}^{-1}X^-_{j,0}f_{ij}$. 
Thus, $X_{i,0}^-$ and $X_{j,0}^-$ preserve $V_{ij}$.

We have
$$
[f_{ij},X_{i,0}^+]=-\frac{q_j-q^{-1}_j}{q_i-q^{-1}_i}X_{j,0}^-K_i^{-1},\qquad 
[f_{ij},X_{j,0}^+]=-q_k^{-1}X_{i,0}^-K_j.
$$
The right hand sides commute with $f_{ij}$ up to a constant. 
It follows that if $f_{ij}^Nv=0$, then $f_{ij}^{N+1}X_{i,0}^+v=f_{ij}^{N+1}X_{j,0}^+v=0$. 
Thus, $X_{i,0}^+$ and $X_{j,0}^+$ preserve $V_{ij}$.

For any $m\in\Z$ we have $X^+_{k,m}f_{ij}=f_{ij}X^+_{k,m}$ and  $X^+_{k,m}$ preserve $V_{ij}$.

From the Serre relation, for any $m\in\Z$, we obtain
$$
f_{ij}^2X_{k,m}^--(q_k+q_k^{-1})f_{ij}X_{k,m}^-f_{ij}+X_{k,m}^-f_{ij}^2=0.
$$
Therefore, if $f_{ij}^Nv=0$, then  $f_{ij}^{N+1}X_{k,m}^- v=0$. 
Thus, $X_{k,m}^-$ preserves $V_{ij}$.

It follows that $K_{k,m}$, $m\in\Z$, $m\neq 0$, all preserve $V_{ij}$ as they are anticommutators of $X^+_{k,m'}$ and $X^-_{k,m''}$. Then $h_{k,m}$, $m\in\Z$, $m\neq 0$ preserve $V_{ij}$ as well, see \eqref{h def}.

It follows that $X_{i,m}^\pm,$ and $X_{j,m}^\pm$ all preserve $V_{ij}$ as for $m\neq 0$, they are commutators $[h_{k,m},X_{i,0}^\pm]$ and $[h_{k,m},X_{j,0}^\pm]$ (up to non-zero constants), see \eqref{h com}.

Thus, $V_{ij}$ is invariant with respect to the action of all generators of $\udr$ and, therefore, is a submodule.    
\end{proof}

One can prove that $e_{ij}$ act locally nilpotently in the whole module $L_\G$ for any rational $\ell$-weight $\G$, but we do not need this statement.

Now we are ready to establish the classification of finite-dimensional irreducible $\udr$-modules.

\begin{thm}\label{thm:admissible} 
An irreducible $\udr$-module $V$ is finite-dimensional if and only if $V\cong L_\G$, and the poles and zeros of the highest $\ell$-weight $\G$ form an admissible configuration.
\end{thm}
\begin{proof}
Clearly, any irreducible finite-dimensional module is isomorphic to $L_\G$ for some $\G$. 
We need to show that $L_{\G}$ is finite-dimensional if and only if for $k=1,2,3$, the  $U_{q_k}\tl{\fk{sl}}_{2\vert 1}$-modules $L_{\G_{(k)}}$ are finite-dimensional, see Proposition \ref{adm=sl21}.

The only if part is a direct corollary of Proposition \ref{adm=sl21}.

For the other direction, we need several steps. 
Let $v_\G\in L_\G$ be a highest $\ell$-weight vector. 
Let the $\fk{g}_{\ol{0}}$-weight of $v_\G$ be $(a,b,c)$, that is, $k_{23}\,v_\G=q_1^a\,v_\G$, $k_{13}\,v_\G=q_2^b\,v_\G$, $k_{12}\,v_\G=q_3^c\,v_\G$, where $k_{ij}$ are as in Lemma \ref{lem:uqsl2 in uqg}. Here, we can assume that there are no signs, tensoring with a sign module if necessary.

First, we claim that the $U_{q_k}\tl{\fk{sl}}_{2\vert 1}$-module generated by $v_\G$ is irreducible, and therefore, is isomorphic to $L_{\G_{(k)}}$. 
Indeed, let $W$ be a submodule of $U_{q_k}\tl{\fk{sl}}_{2\vert 1}\,v_{\G}$. 
Then $W$ has an $U_{q_k}\tl{\fk{sl}}_{2\vert 1}$ $\ell$-singular vector $w$. 
The vector $w$ is generated from $v_\G$ by action of operators $X_{i,m}^-$ and $X_{j,m}^-$, $m\in\Z$. 
The operator $X^+_{k}(z)$ anticommutes with $X_i^-(z)$ and $X_j^-(z)$ and kills $v_\G$. 
Therefore, $X^+_{k}(z)\, w=0$. Acting on $w$ by $K_{k,m}^\pm$, we can obtain an $\ell$-weighted vector $w'$. Then $w'$ is $\udr$ $\ell$-singular.
Since $L_\G$ is irreducible, $w'$ is a multiple of $v_\G$ and $W=U_{q_k}\tl{\fk{sl}}_{2\vert 1}v_\G$.

Second, $v_\G\in (L_\G)_{ij}$. 
Indeed, since $\G$ is admissible, the module $L_{\G_{(k)}}$ is finite-dimensional. 
Therefore, $f_{ij}$ is nilpotent in $L_{\G_{(k)}}$. 
Hence, $(L_\G)_{ij}\neq 0$. 
Since $(L_\G)_{ij}$ is a $\udr$-submodule of $L_\G$ by Lemma \ref{f-nilpotent submodule} and $L_\G$ is irreducible, we obtain that $(L_\G)_{ij}=L_\G$. 
Similarly, $(L_\G)_{ik}=(L_\G)_{jk}=L_\G$. 
Thus, all $f_{ij},f_{jk}, f_{ik}$ act locally nilpotently in $L_\G$.

Third, we claim that if $(a',b',c')$ is an $\fk{g}_{\ol{0}}$-weight of a weighted vector $w\in L_\G$, then $a',b',c'$ are integers and $|a'|+|b'|+|c'|\leq a+b+c$. 
We use elementary facts from $U_q\mathfrak{sl}_2$ representation theory. 
Indeed,  $a,b,c$ are integers, since $e_{ij}\,v_\G=0$ and $f_{ij}^N\, v_G=0$. It follows that all $(a',b',c')$ are integers.
Moreover, if $a'<0$ (respectively $b'<0$ or $c'<0$), then the vector $e_{23}^{-a'}w$ (respectively $e_{13}^{-b'}w$ or  $e_{12}^{-c'}w$) is non-zero and has $\fk{g}_{\ol{0}}$-weight $(-a',b',c')$ (respectively $(a',-b',c')$ or $(a',b',-c')$). 
Therefore, it is sufficient to prove the  inequality without absolute values:  $a'+b'+c'\leq a+b+c$. 
This inequality holds since the creation operators $X_{1}^-(z)$, $X_{2}^-(z)$, $X_{3}^-(z)$ have $\fk{g}_{\ol{0}}$-weights $(1,-1,-1)$, $(-1,1,-1)$, $(-1,-1,1)$, respectively.

Finally, we conclude that $L_\G$ has finitely many weights $(a',b',c')$. 
Each weight space is finite-dimensional since $L_\G$ is weighted, see Lemma \ref{lem:highest l-weights are deg zero}. 
Therefore, $L_\G$ is finite-dimensional.
\end{proof}

\subsection{Affinizations of \texorpdfstring{$U_q\fk{g}$}{-}-modules}
\label{sec:affinizations}

Lemma \ref{integer power lem} below shows that for admissible configurations, one can choose the sign for components of corresponding rational $\ell$-weights in a canonical way. 
Therefore, for finite-dimensional $\udr$-modules, we define the notion of type-$\boldsymbol{\mr{1}}$ modules, see Section \ref{sec:udr reps}.

\begin{lem}\label{integer power lem} 
Let $T$ be an admissible configuration and let $\G=(\G_1(z),\G_2(z),\G_3(z))$ be a corresponding $\ell$-weight. 
Then $\G_i(\infty)\in q_1^{\Z}\,q_2^{\Z}\cup -q_1^{\Z}\,q_2^{\Z}$.
\end{lem}
\begin{proof}
    In every colored Kagome lattice, the numbers of poles and zeros of each color are equal. 
    If $s$ and $t$ are marked points of color $i$ in the same colored Kagome lattice, then $s/t=q_1^{2l}q_2^{2m}$, $l,m\in\Z$.
    
    Then $\G_i(z)=c_i\prod_{j=1}^r (1-t_j/z)/(1-q_1^{2l_j}q_2^{2m_j}t_j/z)$, $t_j\in\C^\times$, $l_j,m_j\in \Z$, and $c_i=\G_i(\infty)$, $i=1,2,3$.
    By the balancing condition we have $\G_i(0)\G_i(\infty)=1$, therefore $c_i^2=\prod_{j=1}^r\,q_1^{2l_j}q_2^{2m_j}$. 
\end{proof}

Let $\bar L$ be an irreducible $U_q\fk{g}$-module. 
We call a highest $\ell$-weight $\udr$-module $L$ an affinization of $\bar L$, if the irreducible subquotient generated by the highest $\ell$-weight vector in $L$ restricted to $U_q\fk{g}$ is $\bar L$.

\begin{prp}\label{prop:no i}
    Let $\bar L$ be a finite-dimensional module of type $\bf{i}$. 
    Then $\bar L$ has no finite-dimensional affinizations.
\end{prp}
\begin{proof}
Consider the restriction of $\udr$ module $L_\G$ to $U_q\fk{g}$. 
The irreducible subquotient generated by the highest $\ell$-weight vector is the  module of highest weight $\G(\infty)$.

By Theorem \ref{thm:admissible}, every highest $\ell$-weight of a finite-dimensional $\udr$-module corresponds to an admissible configuration. 

The proposition follows from Lemma \ref{integer power lem}.
\end{proof}

For type-$\boldsymbol{\mr{1}}$ modules we have the following statement.

\begin{prp}\label{prop:a-b,a-c}
     Let $\bar L=L_{(a,b,c)}$. 
     Then $\bar L$ has a finite-dimensional affinization if and only if the integers $a,b,c$ are either all even or all odd. 
     Moreover, there exists a thin affinization of $\bar L$ in this case.
\end{prp}
\begin{proof}
    The highest weight of $L_{(a,b,c)}$ is given by $(\la_1,\la_2,\la_3)=(q_1^{-a/2}q_2^{b/2}q_3^{c/2},q_1^{a/2}q_2^{-b/2}q_3^{c/2},q_1^{a/2}q_2^{b/2}q_3^{-c/2})$, see \eqref{eq:highest weights of fd uqg}. 

    By Theorem \ref{thm:admissible} and Lemma \ref{integer power lem}, for any finite-dimensional highest $\ell$-weight $\udr$-module, the corresponding highest weight has the form $\la_i=\pm q_1^{l_i}q_2^{m_i}$, $l_i,m_i\in\Z$.

    Therefore, $a-b$ and $b-c$ are even integers and the necessary condition follows. 

    Conversely, let $a$, $b$, $c$ be all odd.
    
    Let $C$ be a closed connected contour (see Section \ref{sec:contours}) in some colored Kagome lattice $\cl{K}_s$ such that there are exactly six marked points of $C$, listed in clockwise order on the Kagome lattice, as follows. 
    
    There is a green dot at $sq_3^{-1}$, a red cross at $sq_1^{-a}q_3^{-1}$, a blue dot at $sq_1^{-a}q_3^{c-1}$, a green cross at $sq_1^{-a}q_2^{-b}q_3^{c-1}$, a red dot at $sq_2^{-b}q_3^{c-1}$, and a blue cross at $sq_2^{-b}q_3^{-1}$. 
    Thus, $C$ is a hexagonal contour having edge lengths $a$ in the direction $q_1$, $b$ in the direction $q_2$ and $c$ in the direction $q_3$. 
    
    Then $\G_C(\infty)$ is equal to the highest weight of $\bar L$. 
    Therefore $L_C$ is a thin affinization of $L_{(a,b,c)}$.

    Finally, let $a$, $b$, $c$ be all even and non-zero. 
    Let $C$ be the hexagonal contour as above corresponding to the odd triple $(a-1,b-1,c-1)$.
    
    Then the module $L_C\otimes V(t)$ where $V$ is the $18$-dimensional representation \cite{DM26} and $t\in\C^\times$ is such that $s/t\notin q_1^\Z\,q_2^\Z$ gives a thin affinization of $L_{(a,b,c)}$.
    
    The tensor product above is well defined using the Drinfeld coproduct.

    The case of $(a,b,c)=(0,0,0)$ is trivial.
\end{proof}

We study the restrictions of hexagonal modules used in the proof of Proposition \ref{prop:a-b,a-c} in Section \ref{sec:restrictions of thin modules}.

Then we have the following corollary.

\begin{cor}
\label{cor:subfactors in udr modules}
    Let $L$ be a finite-dimensional $\udr$-module. 
    Let $U_q\fk{g}$-module $\bar L$ be an irreducible subquotient of the restriction of $L$. 
    Then $\bar L\cong L_{(a,b,c)}\otimes \C_\ve$, where $a,b,c$ are either all even or all odd.
\end{cor}
\begin{proof} It suffices to assume that $L$ is irreducible.
For any $s\in \C^\times$ the weights of $A_{1,s}$,  $A_{2,s}$,$A_{3,s}$ are $(1,q_3,q_2)$, $(q_3,1,q_1)$, and $(q_2,q_1,1)$ respectively. 
Therefore, the corollary follows from Propositions \ref{prop:no i}, \ref{prop:a-b,a-c}.
\end{proof}

\section{Corollaries of the main theorem}
\label{sec:corollaries of the main theorem}

\subsection{Dimension formulas for thin modules}
\label{sec:dimension formulas}

In this subsection, we give the dimension formulas for finite-dimensional thin modules. 
From Corollary \ref{cor:thin fd classification}, the finite-dimensional thin modules are classified by finite balanced contours. 
By Lemma \ref{lem:finite balanced are same as union of closed}, a finite balanced contour is closed. 
Since the dimension of a tensor product is the product of dimensions of tensor factors, we concentrate on the prime finite-dimensional thin modules. 
These are classified by closed connected contours, see Corollary \ref{cor:thin fd prime classification}. 

Let $C$ be a closed connected contour. 
Dots and crosses alternate along the curve $C$ in the Kagome lattice. 
Let $s_1$, $s_2$ be two consecutive marked points on the curve $C$. 
Then we call the segment joining $s_1$, $s_2$ in the Kagome lattice plane an edge of $C$. 
The length of this edge, denoted $\ell(s_1,s_2)$, is the number of Kagome lattice points between $s_1$, $s_2$, including $s_2$ but excluding $s_1$. 

The dimension of $L_C$ depends only on the lengths of the edges of $C$.

Suppose that $C$ has $n$ dots and $n$ crosses.
We start from some dot $s_1$ and move clockwise on the closed connected curve $C$. 
Let $s_1$, $s_2$, $\dots$, $s_{2n-1}$, $s_{2n}$ be the marked points lying on $C$ in that order, with $s_{2i-1}$ being dots and $s_{2i}$ crosses, $i=1,\dots,n$.

Let $\ell_i=\ell(s_{i-1},s_{i})$, $i=1,2,\dots,2n$, where $s_{0}=s_{2n}$. 
Note that we have $\ell_i\in \Z_{\ge 1}$, $i=1,2,\dots,2n$.

Let $D(\ell_1,\ell_2,\dots,\ell_{2n})$ be the number of monomials in the FM expansion of a contour $C$ with edges of length $\ell_1$, $\ell_2$, $\dots$, $\ell_{2n}$. 
When $C$ is a closed connected contour, $D(\ell_1,\ell_2,\dots,\ell_{2n})$ gives the dimension of the finite-dimensional prime thin module $L_C$. 

\begin{figure}[htbp]
    \centering
\begin{subfigure}{0.35\textwidth}
\centering
    \begin{tikzpicture}[scale=0.75]
        \def\xstart{-4.7}
        \def\xend{0.7}
        \def\ystart{0.4}
        \def\yend{3}
        \useasboundingbox (\xstart,\ystart) rectangle (\xend,\yend);
        \clip (\xstart,\ystart) rectangle (\xend,\yend);
        \grid{-8/8/-6/6}
        \pole{1/2/blue}
        \pole{4/1/red}
        \pole{5/3/mygreen}
        \zero{5/2/blue}
        \zero{2/3/red}
        \zero{1/1/mygreen}
        \garrow{blue}{1/2/2/3}
        \garrow{blue}{1/2/1/1}
        \garrow{red}{4/1/5/2}
        \garrow{red}{4/1/1/1}
        \garrow{mygreen}{5/3/2/3}
        \garrow{mygreen}{5/3/5/2}

        \node at (-3.3,2.3) {$s_1$};
        \node at (-0.8,2.3) {$s_2$};
        \node at (0.4, 1.8) {$s_3$};
        \node at (-0.8,1.25) {$s_4$};
        \node at (-3.3,1.25) {$s_5$};
        \node at (-4.5,1.8) {$s_6$};
    \end{tikzpicture}
\caption{A closed contour}
\label{fig:closed contour}
\end{subfigure}
\hfill
\begin{subfigure}{0.55\textwidth}
\centering
    \begin{tikzpicture}[scale=0.75]
        \zero{4/2/blue}
        \pole{3/2/mygreen}
        \zero{0/2/red}
        \pole{-1/2/blue}
        \zero{-2/2/mygreen}
        \pole{-5/2/red}
        \zero{-6/2/blue}

        \garrow{mygreen}{4/2/0/2}
        \garrow{blue}{0/2/-2/2}
        \garrow{red}{-2/2/-6/2}
        
        \node at (-2.95,1) {$s_6$};
        \node at (-1.95,1) {$s_1$};
        \node at (1.05,1) {$s_2$};
        \node at (2.05, 1) {$s_3$};
        \node at (3.05,1) {$s_4$};
        \node at (6.05,1) {$s_5$};
        \node at (7.05,1) {$s_6$};
    \end{tikzpicture}
\caption{Linear chain obtained from the closed contour}
\label{fig:linear chain}
\end{subfigure}
\caption{Opening a closed contour into a linear chain}
\label{fig:closed to open}
\end{figure}
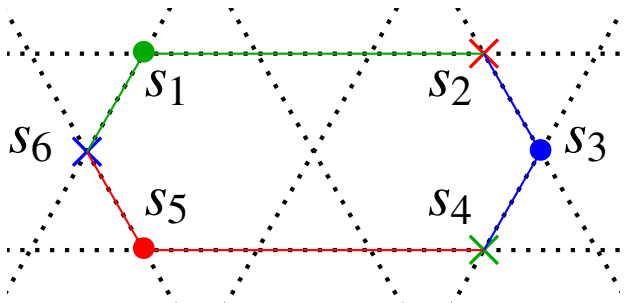
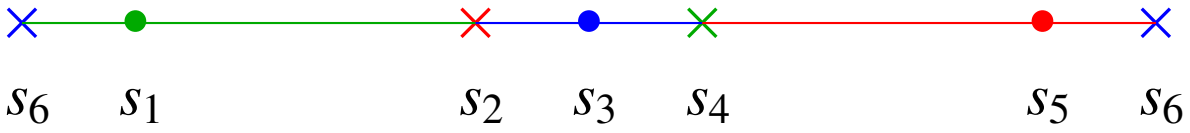

We choose the cross $s_{2n}$ to open the loop $C$ into a linear chain having $n$ dots and $n+1$ crosses with both endpoints being the cross $s_{2n}$, and edges of lengths $\ell_1$, $\ell_2$, $\dots$, $\ell_{2n}$ as in $C$. 
This is shown in Figure \ref{fig:closed to open}.

Let $d(\ell_1,\ell_2,\dots,\ell_{2n})$ count the number of monomials obtained by expanding the dots and crosses in the linear chain where we do not expand the crosses at the two ends.

We extend the definition of $d(\ell_1,\dots,\ell_{2n})$ to the case when some of $\ell_i$ ($i\neq 1, 2n$) are zero by the rule
$$d(\ell_1,\dots,\ell_{i-1},0,\ell_{i+1},\dots,\ell_{2n})=d(\ell_1,\dots,\ell_{i-2},\ell_{i-1}+\ell_{i+1},\ell_{i+2},\dots,\ell_{2n}).$$
We also set $d(0,1)=d(1,0)=1$.

\begin{prp}
Let $\ell_1,\ell_2,\dots,\ell_{2n}\in\Z_{\ge 1}$ be lengths of edges of some closed connected contour. We have 
\eq{\label{eq:D in terms of d}
D(\ell_1,\dots,\ell_{2n})=d(\ell_1,\ell_2,\dots,\ell_{2n})+d(1,\ell_2-1,\ell_3,\dots,\ell_{2n-2},\ell_{2n-1}-1,1)\ ,
}
and for any $j\in\{1,\dots,n-1\}$,
\eq{\label{eq:d recursion}
d(\ell_1,\dots,\ell_{2n})= d(\ell_1,\dots,\ell_{2j})\, d(\ell_{2j+1},\dots,\ell_{2n}) + d(\ell_1,\dots,\ell_{2j-1}-1,1)\, d(1,\ell_{2j+2}-1,\dots,\ell_{2n})\,.
}
\end{prp}
\begin{proof}
    By Theorem \ref{thm:thin classification}, $D(\ell_1,\dots,\ell_{2n})$ equals the number of terms in the FM expansion of $C$. 
    The first summand on the right hand side of \eqref{eq:D in terms of d} corresponds to the terms in which $s_{2n}$ has not been expanded and the second to the terms in which it has been expanded.

    To obtain the recursion \eqref{eq:d recursion} for $d(\ell_1,\dots,\ell_{2n})$, we see that the linear chain $s_{2n},s_1,\dots,s_{2n}$ can be broken into two chains, one from $s_{2n}$, $s_1$, $\dots$, $s_{2j}$ and the other from $s_{2j}$, $\dots$, $s_{2n}$. 
    Then the first product in the sum on the right hand side counts the terms in which $s_{2j}$ has not been expanded, and the second product counts the terms in which it has been expanded.
\end{proof}
We extend the definition of $D(\ell_1,\dots,\ell_{2n})$ for all positive $\ell_i$ by \eqref{eq:D in terms of d} in the case of $n\geq 2$ and by $D(\ell_1,\ell_2)=\ell_1\ell_2+2$ in the case of $n=1$.

We solve the recursion \eqref{eq:d recursion} and obtain an explicit expression of $D(\ell_1,\dots,\ell_{2n})$.

\begin{thm}
    Let $T_i=\begin{bmatrix}
        \ell_i & 1 \\ 1 & 0
    \end{bmatrix}$, $i=1,2,\dots,2n$. 
    Then $D(\ell_1,\dots,\ell_{2n})$ is given by the following trace:
    \eq{\label{eq:D}
    D(\ell_1,\dots,\ell_{2n})=\Tr\big(T_1\,T_2\cdots T_{2n}\big)\,.
    }
\end{thm}
\begin{proof}
    We first solve the recursion \eqref{eq:d recursion}.
    
    Let $d_n=d(\ell_1,\dots,\ell_{2n})$ and $c_n=d(\ell_1,\dots,\ell_{2n-2},\ell_{2n-1}-1,1)$.

    By direct counting, one has $d(\ell_1,\ell_2)=\ell_1\ell_2+1$ and $c_1=\ell_1$.

    Then \eqref{eq:d recursion} gives the following matrix recursion: 
    $$\begin{bmatrix}
        d_n & c_n
    \end{bmatrix} = \begin{bmatrix}
        d_{n-1} & c_{n-1}
    \end{bmatrix}\,\begin{bmatrix}
        \ell_{2n-1}\ell_{2n}+1 & \ell_{2n-1} \\
        \ell_{2n} & 1
    \end{bmatrix}=\begin{bmatrix}
        d_{n-1} & c_{n-1}
    \end{bmatrix}\,T_{2n-1}\,T_{2n}\,,\quad n\ge 2 \,.
    $$
    Thus, we obtain 
    \eq{\label{eq:d expression}
    d(\ell_1,\dots,\ell_{2n})=e_1^T T_1\,T_2 \dots T_{2n-1}\,T_{2n} e_1\ ,
    }
    where $e_1$ is the $2\times 1$ column vector with $1$ in the first position and $0$ in the second.
    
    In particular, 
    \bee{
    d(1,\ell_2-1,\ell_3,\dots,\ell_{2n-2},\ell_{2n-1}-1,1)=e_2^T T_1\,T_2 
    \cdots
    T_{2n-1}T_{2n} e_2\ ,
    }
    where $e_2$ is the $2\times 1$ column vector with $0$ in the first position and $1$ in the second.
    
    Therefore, \eqref{eq:D} now follows from \eqref{eq:D in terms of d}.
\end{proof}

We now give another formula for $D(\ell_1,\dots,\ell_{2n})$ and discuss some of its properties.

Given a nonempty subset $S\se \{1,2,\dots,2n\}$ of indices, we call the maximal cyclic intervals contained in $\{1,2,\dots,2n\}\setminus S$ the gaps of $S$. 
Thus, every gap of $S$ is a set of the form $\{i+1,i+2,\dots,j-2,j-1\}$ where $i,j\in S$ are consecutive in the cyclic order (with indices interpreted modulo $2n$). 
These gaps form a partition of $\{1,2,\dots,2n\}\setminus S$.

\begin{prp}
    Let $\cl{A}_{n}$ consist of all nonempty subsets $S\se\{1,2,\dots,2n\}$ such that every gap of $S$ has even cardinality. 
    Then 
    \eq{\label{eq:D expression}
    D(\ell_1,\dots,\ell_{2n})=2+\sum_{S\in\cl{A}_n}\prod_{i\in S}\ell_i\ .
    }
\end{prp}
\begin{proof}
    Let $E_{ij}$ be the $2\times 2$ matrix with $1$ at position $(i,j)$ and $0$ elsewhere. 
    Let $P=E_{12}+E_{21}$. 
    Then $T_i$ in \eqref{eq:D} are given by $T_i=\ell_iE_{11}+P$.

    Let $S\se\{1,\dots,2n\}$. 
    In the trace formula \eqref{eq:D}, choosing the product $\prod_{i\in S}\ell_i$ means selecting $E_{11}$ at the indices in $S$ and $P$ at the indices not in $S$.

    Suppose $S=\{i_1<i_2<\cdots<i_k\}\ne\emptyset$ and $m_j=i_{j+1}-i_j-1$ with $i_{k+1}=i_1+2n$. 
    The $m_j$ are the sizes of the gaps of $S$. 
    
    The coefficient of $\prod_{i\in S}\ell_i$ in \eqref{eq:D} is then given by $c(S)=\Tr\big(E_{11}P^{m_1}E_{11}P^{m_2}\cdots E_{11}P^{m_k}\big)$.

    Let $e_1$ be the column vector with $1$ in the first position and $0$ in the second. 
    Then $E_{11}=e_1e_1^T$ and the coefficient $c(S)$ is given by $c(S)=(e_1^TP^{m_1}e_1)\cdots(e_1^TP^{m_k}e_1)$. 
    
    Since $P^2=\id$, the factor $e_1^TP^{m_i}e_1$ is $1$ if $m_i$ is even and $0$ if $m_i$ is odd. 

    Therefore, $c(S)$ is $1$ if every gap of $S$ has even cardinality and $0$ otherwise.

    Finally, the case of $S=\emptyset$ corresponds to selecting $P$ at every index, with contribution $\Tr(P^{2n})=2$.
\end{proof}

\begin{prp}
\label{thm:dim formula properties}
    The dimension formula $D(\ell_1,\dots,\ell_{2n})$ has the following properties:
    \begin{enumerate}[label=(\arabic*), ref=(\arabic*)]
        \item \label{dihedral} $D(\ell_1,\dots,\ell_{2n})=D(\ell_{\sigma(1)},\dots,\ell_{\sigma(2n)})$, $\sigma\in D_{2n}\se S_{2n}$. 
        Here $D_{2n}$ is the dihedral group on $2n$ vertices.
        \item \label{fib} $D(1,1,\dots,1)=F_{2n+1}+F_{2n-1}$, where $F_i$ is the $i$-th Fibonacci number with $F_0=0$, $F_1=1$.
        \item \label{D and d} $D(\ell_1,\dots,\ell_{2n})=d(\ell_1,\dots,\ell_{2n})+d(\ell_2,\dots,\ell_{2n-1})$.
        \item \label{hex} $D(2a-1,1,2a-1,1,2a-1,1)=8a^3+12a^2-2=\dim L_{(a,a,a)}+\D_{a,1}$.
        \item \label{hex 3 long} $D(2a-1,2b-1,2c-1,2a-1,2b-1,2c-1)=16\big(abc+(a-1)(b-1)(c-1)\big)^2+2$.
    \end{enumerate}
\end{prp}
\begin{proof}
    Property \ref{dihedral} clearly follows from \eqref{eq:D}.
    
    At $\ell_1=\ell_2=\cdots=\ell_{2n}=1$, the matrices $T_i$ are all $A=\begin{bmatrix}
        1 & 1 \\ 1 & 0
    \end{bmatrix}$. 
    Induction gives 
    $$A^{2n}=\begin{bmatrix}
        F_{2n+1} & F_{2n} \\
        F_{2n} & F_{2n-1}
    \end{bmatrix}\,.$$
    Taking the trace we obtain \ref{fib}.

    For property \ref{D and d}, it is easy to check $d(1,\ell_2-1,\ell_3,\dots,\ell_{2n-2},\ell_{2n-1}-1,1)=d(\ell_2,\dots,\ell_{2n-1})$ using \eqref{eq:d expression} since $e_1^TT(1)T(\ell_2-1)=e_1^TT(\ell_2)$ and $T(\ell_{2n-1}-1)T(1)e_1=T(\ell_{2n-1})e_1$. 

    Properties \ref{hex} and \ref{hex 3 long} are determined by direct calculation. 
    Then the second equality of \ref{hex} follows from \eqref{eq:graded dim}.
\end{proof}

\subsection{Restrictions of thin modules}
\label{sec:restrictions of thin modules}

In this subsection, we discuss the restrictions of some interesting type-$\boldsymbol{\mr{1}}$ $\udr$-modules to the subalgebra $U_q\fk{g}$, and describe their composition factors in the Grothendieck group of $U_q\fk{g}$-modules. 
Then the summands in the restrictions to $U_q\fk{g}$ are also of type-$\boldsymbol{\mr{1}}$. 

In the cases we consider these restrictions are multiplicity-free. 
Specifically, we look at the cases of $L_C$ when the contour $C$ is a hexagon of edge lengths (in clockwise order up to a cyclic permutation) $2a-1,1,2a-1,1,2a-1,1$ and $2a-1,1,2b-1,2a-1,1,2b-1$, respectively. 
The dimensions of $L_C$ in these two cases are given in Proposition \ref{thm:dim formula properties} \ref{hex} and \ref{thm:dim formula properties} \ref{hex 3 long} (when $c=1$), respectively. 

Recall (see Section \ref{sec:fd uqg modules}) that the irreducible highest weight $\fk{g}$-modules $L_{(a,b,c)}$ are in bijection with the type-$\boldsymbol{\mr{1}}$ irreducible highest weight $U_q\fk{g}$-modules $L_{(a,b,c)}$, and the dimensions of $L_{(a,b,c)}$ are given in \eqref{eq:graded dim}.

Also, recall that given a $U_q\fk{g}$-weight, one recovers the corresponding $\fk{g}_{\ol{0}}$-weight using Lemma \ref{lem:uqsl2 in uqg}. 

\begin{prp}
\label{prp:restriction of atypical hex}
    Let $C$ be a closed connected contour with edge lengths $2a-1$, $1$, $2a-1$, $1$, $2a-1$, $1$, $a\in\Z_{\ge1}$, in clockwise order up to a cyclic permutation. 
    Then, as $U_q\fk{g}$-modules, we have 
    \bee{
    L_C\cong L_{(a,a,a)}\oplus \D_{a,1}\C\,.
    }
\end{prp}
\begin{proof}
Suppose that the green dot in $C$ is located at $s\in \C^\times$. 
From this green dot, in the direction of $q_1^{-1}$, we either have an edge of length $2a-1$  or an edge of length $1$. 
Then the $\ell$-weight of the $\ell$-singular vector $v\in L_C$ is $\mr{1}_{sq_1^{-2a}q_2^{-1}}^{sq_2^{-1}} \mr{2}_{sq_1^{-2a+1}q_2^{-2a}}^{sq_1^{-2a+1}}\mr{3}_s^{sq_3^{2a}}$ or $\mr{1}_{sq_1^{-2a}q_2^{-2a+1}}^{sq_2^{-2a+1}} \mr{2}_{sq_1^{-1}q_2^{-2a}}^{sq_1^{-1}}\mr{3}_s^{sq_3^{2a}}$, respectively.

Thus, in either case, $K_i\,v=K_{i,0}\,v=\G_i(\infty)\,v=q_i^{-a}\,v$, and we have $K_iK_j\,v=q_k^a\,v$, where $\{i,j,k\}=\{1,2,3\}$. 

Therefore, the restriction of $L_C$ to $U_q\fk{g}$ has an irreducible subquotient $L_{(a,a,a)}$ generated by $v$.
    
For $a>1$, we have $\dim L_C=\dim L_{(a,a,a)}$ from Proposition \ref{thm:dim formula properties} \ref{hex}. 
Thus, as $U_q\fk{g}$-modules, $L_C\cong L_{(a,a,a)}$.
For $a=1$, $L_C$ is the $18$-dimensional module whose restriction to $U_q\fk{g}$ decomposes as $L_{(1,1,1)}\oplus \C$, see \cite{DM26}.

Hence the proposition follows.
\end{proof}

\begin{prp}
\label{prp:restriction of 2-long hexagon}
    Let $C_i$, $i=1,2,3$, be a closed connected contour with edge lengths $2a-1$, $1$, $2b-1$, $2a-1$, $1$, $2b-1$, $a,b\in\Z_{\ge 1}$, in clockwise order up to a cyclic permutation, with the shorter edges along the directions $q_i^{\pm 1}$. 
    Then, in the Grothendieck ring of $U_q\fk{g}$-modules, we have 
    \bee{
        L_{C_1}\cong \bigg(\,\opl_{k=1}^{a}\,\opl_{l=1}^b L_{(1,2k-1,2l-1)}\bigg)\oplus \C\,,\quad L_{C_2}\cong \bigg(\,\opl_{k=1}^{a}\,\opl_{l=1}^{b}L_{(2l-1,1,2k-1)}\bigg)\oplus \C\,,\quad L_{C_3}\cong \bigg(\,\opl_{k=1}^{a}\,\opl_{l=1}^b L_{(2k-1,2l-1,1)}\bigg)\oplus \C\,.
    }
\end{prp}
\begin{proof}
    We prove the case of $C_3$. 
    The cases of $C_1$ and $C_2$ are similar. 
    
    Let the green dot in $C_3$ be at $s\in\C^\times$. 
    Then we have a red cross at $sq_1^{-2a+1}$, a blue dot at $sq_1^{-2a}q_2^{-1}$, a green cross at $sq_1^{-2a}q_2^{-2b}$, a red dot at $sq_1^{-1}q_2^{-2b}$, and a blue cross at $sq_2^{-2b+1}$. 
    
    Let $V$ be the restriction of $L_{C_3}$ to $U_q\fk{g}$.
    
    The weight of the $\ell$-singular vector $v\in V$ is $\big(\G_1(\infty),\G_2(\infty),\G_3(\infty)\big)=\big(q_1^{-a}q_2^{b-1},q_1^{a-1}q_2^{-b},q_1^aq_2^b\big)$. 
    By Lemma \ref{lem:uqsl2 in uqg}, the $\fk{g}_{\ol0}$-weight of $v$ is $(2a-1,2b-1,1)$, and it generates an irreducible subquotient $L_{(2a-1,2b-1,1)}$ of $V$.

    Let $\B_1=(1,-1,-1)$, $\B_2=(-1,1,-1)$, $\B_3=(-1,-1,1)$ be the $\fk{g}_{\ol0}$-weights of the roots corresponding to the generators $X_i^-(z)\in \udr$, $i=1,2,3$. 

    Let $\la=(2a-1,2b-1,1)+\sum_{i=1}^3d_i\B_i$, $d_i\in\Z_{\ge0}$, be a $\fk{g}_{\ol 0}$-weight in $V$. 
    If $\la\in\big(\Z_{\ge1}\big)^3$, then $d_3\ge d_1+d_2$. 
    From $\chi_q(C_3)$, we see that $d_3\le d_1+d_2+1$. 
    Thus, $\la\in\big(\Z_{\ge1}\big)^3$ only if $d_3=d_1+d_2$ or $d_3=d_1+d_2+1$. 
    In either case, $\la=(2k-1,2l-1,1)$ or $\la=(2k-2,2l-2,2)$, respectively, $1\le k\le a$, $1\le l\le b$.

    From \eqref{eq:typical restriction to sl2} and \eqref{eq:atypical restriction to sl2}, an irreducible subquotient $L_{(2k,2l,2)}$, $k\ge 1$, $l\ge 1$, has a $\fk{g}_{\ol0}$-weight $(2k-1,2l-1,3)$. 
    But $V$ does not have such $\fk{g}_{\ol0}$-weights.

    Therefore, the non-trivial irreducible subquotients of $V$ are of the form $L_{(2k-1,2l-1,1)}$, $1\le k\le a$, $1\le l\le b$.
    
    The $\ell$-weights having $\fk{g}_{\ol0}$-weights $(2k-1,2l-1,1)$ are obtained by expanding independently along the two longer edges in the direction of $q_1^{\pm 1}$ using $A_{2,s}^{-1}$, $A_{3,s}^{-1}$, and along the two longer edges in the direction of $q_2^{\pm 1}$ using $A_{1,s}^{-1}$, $A_{3,s}^{-1}$. 
    Thus, the number of $\ell$-weights having $\fk{g}_{\ol0}$-weight $(2k-1,2l-1,1)$ is $(2a-2k+1)(2b-2l+1)$.

    From \eqref{eq:typical restriction to sl2}, the dimension of the $(2k-1,2l-1,1)$ $\fk{g}_{\ol0}$-weight space in $L_{(2m-1,2n-1,1)}$ is $4$ if $m>k$, $n>l$, and $2$ if $m>k$, $n=l$ or if $m=k$, $n>l$. 
    Thus, the dimension of $(2k-1,2l-1,1)$ $\fk{g}_{\ol0}$-weight space inside $\big(\oplus_{m>k}^a\oplus_{n>l}^bL_{(2m-1,2n-1,1)}\big)\oplus\big(\oplus_{m>k}^aL_{(2m-1,2l-1,1)}\big)\oplus\big(\oplus_{n>l}^bL_{(2k-1,2n-1,1}\big)$ is $4(a-k)(b-l)+2(a-k)+2(b-l)$.
    
    Then, it follows that $V$ has a unique irreducible subquotient $L_{(2k-1,2l-1,1)}$, $1\le k\le a$, $1\le l\le b$.

    Finally, from \ref{thm:dim formula properties} \ref{hex 3 long}, $\dim L_{C_3}=16a^2b^2+2$, and from \eqref{eq:graded dim} $\sum_{k=1}^a\sum_{l=1}^b\dim L_{(2k-1,2l-1,1)}=16a^2b^2+1$.

    This proves the proposition.
\end{proof}

\subsection{Tensor products of basic modules}
\label{sec:tensor products of basic module}
Let $V$ be the $18$-dimensional $\udr$-module $L_{\G^{[1]}}$, with highest $\ell$-weight $\G^{[1]}=\mr{1}_{q_1^{-1}}^{q_1}\mr{2}_{q_2^{-1}}^{q_2}\mr{3}_{q_3^{-1}}^{q_3}$. 
This is a thin module constructed in \cite{FJM22}, and is a irreducible $\udr$-module of the smallest dimension (greater than one). 
It corresponds to the hexagonal contour with all edge lengths equal to $1$. 

We call the $\udr$-modules $V(s)$, $s\in\C^\times$, the basic modules. 

As a $U_q\fk{g}$-module, $V(s)\cong L_{(1,1,1)}\oplus\C$, see Proposition \ref{prp:restriction of atypical hex}.

A supplement for $V$ in terms of a basis $\{\tl v_i\}_{i=1}^{18}$ is given in Figure 2 in \cite{DM26}.
In Proposition 5.2 in \cite{DM26} there is an 18-dimensional module $\tilde L_{(1,1,1)}(z)$ of the Drinfeld-Jimbo realization $U_q^{\mr{DJ}}\tl{\fk{g}}$. 
There is a surjective homomorphism $\udr\to\udj$ (Theorem \ref{D-DJ map thm}), see \cite{HSTY08}. 
One can show that the $\udr$-module obtained by pulling back is a basic module $V(s)$ for some $s$. 

We follow the labeling of the vectors $\tilde v_i$ in Figure 2 in \cite{DM26}, where $\ol{i}=18-i$.  
Let $\G^{[i]}$ be the $\ell$-weight of $\tl v_i\in V$.
Then for $i\in\{2,3,4,10,14,15,16,17\}$, the $\G^{[i]}$ are given by
\eq{
\label{eq:basic l-weights}
\G^{[j+1]}=\G^{[1]}A_{j,q_j^{-1}}^{-1}\ ,\ \ \G^{[10]}=\G^{[2]}A_{2,q_2^{-1}}^{-1}A_{3,q_3}^{-1}\ ,\ \ \G^{[17]}=\big(\G^{[1]}\big)^{-1}\ ,\ \ \G^{[17-j]}=\G^{[17]}A_{j,q_j}\ ,\quad j=1,2,3\ .
}
The corresponding $\ell$-weights in $V(s)$ are $\tau_s(\G^{[i]})$, where $\tau_s$ is the shift of spectral parameter. 
We denote $\tau_s\big(\G^{[i]}\big)$ by $\G^{[i,s]}$. 

In this subsection, we provide some evidence supporting the following conjecture.

\begin{con}
\label{tensor product conjecture}
Every irreducible finite-dimensional type-$\boldsymbol{\mr{1}}$ $\udr$-module is a subquotient of a tensor product of finitely many basic $\udr$-modules.
\end{con}

For the rest of this subsection we consider only type-$\boldsymbol{\mr{1}}$ modules.

Conjecture \ref{tensor product conjecture} uses the coproduct $\Delta^{\mr{DJ}}$ of $U_q^{\mr{DJ}}\tl{\fk{g}}$.
The tensor product of basic modules with respect to the Drinfeld coproduct $\Delta$, \eqref{eq:loop coproduct}, is not always well-defined. 
We expect that thin modules can be found as well-defined subquotients of the tensor products of basic modules with respect to Drinfeld coproduct $\Delta$, see Theorem \ref{thm:gen singular vector} and Example \ref{exa:110}.

\medskip

We first show that all $\ell$-weights of any irreducible finite-dimensional $\udr$-module occur as monomials inside a finite product of $q$-characters of the basic modules, see Theorem \ref{thm:admissible l-weight in tensor product}.

We say that an $\ell$-weight $\G$ is line-balanced if the numbers of poles and zeros of $\G$ on every two colored dotted line of each Kagome lattice counted with multiplicity are equal. 

Any admissible configuration is, in particular, line-balanced. 
All the $\ell$-weights $\G^{[i]}$ are line-balanced. 
Moreover, the affine roots $A_{i,s}$ are line-balanced and products of line-balanced $\ell$-weights are line-balanced. 
Therefore, all $\ell$-weights of any finite-dimensional $\udr$-module are line-balanced.

Note that for a line-balanced $\ell$-weight the number of poles and zeros of the same color are equal.

First we discuss line-balanced configuration in a $\Z^2$-lattice. 

We call multisets of dots and crosses in $\Z^2$ line-balanced if the numbers of poles and zeros on every coordinate line counted with multiplicity are equal.
\begin{lem}
\label{lem:line balanced Z2 lattice}
    A line-balanced configuration of finitely many dots and crosses in the $\Z^2$ lattice is a finite superposition of rectangles with dots on one pair of diagonally opposite vertices and crosses on the other.
\end{lem}
\begin{proof}
    Suppose we have a dot at $(s,t)$. 
    Then there are crosses at $(s,t')$ and $(s',t)$ for some $s'$, $t'$. 
    One adds a dot and cross at $(s',t')$ and removes the rectangle made of dots at $(s,t), (s',t')$ and crosses at $(s',t), (s,t')$. 
    The remaining configuration is still line-balanced and has fewer dots than the initial configuration.
\end{proof}

\begin{thm}
\label{thm:admissible l-weight in tensor product}
    An $\ell$-weight $\G$ is line-balanced if and only if there exist $s_1,s_2,\dots,s_n\in\C^\times$ and a sign module $\C_\epsilon$ such that $$\G\in \chi_q\big(V(s_1)\big)\,\chi_q\big(V(s_2)\big)\cdots\chi_q\big(V(s_n)\big)\chi_q(\C_\ve) .$$
\end{thm}
\begin{proof}
    Since every $\ell$-weight $\G^{[i]}$ is line-balanced, any product of these will also be line-balanced.

    To prove the converse, we show that a line-balanced $\ell$-weight $\G$ can be factorized as a product of finitely many $\G^{[i_j,s_j]}$, $i_j\in\{1,2,3,10,14,15,16,17\}$, $s_j\in\C^\times$.
    
    Without loss of generality, we assume that all poles and zeros of $\G$ lie in the same colored Kagome lattice. We also assume $\G_i(\infty)\in q_1^\Z q_2^\Z$ to avoid carrying the sign module $\C_\ve$.
    
    We first produce the following factorization of $\G$, where $m_j$ are allowed to be negative integers.
    \eq{\label{eq:general factorization of Gamma}
    \G=\prod_{j=1}^n\,\Big(\G^{[i_j,s_j]}\Big)^{m_j},\ n\in\Z_{>0},\ s_1,s_2,\dots,s_n\in\C^\times,\ m_1,m_2,\dots,m_n\in\Z,\ i_1,i_2,\dots,i_n\in\{1,2,3,10\}\ .
    }
    The desired factorization of $\G$ is achieved in three steps.

    In the first step, we remove all blue poles and zeros from $\G$ using $\G^{[2]}$ and $\G^{[3]}$.     
    Note that $(\G^{[2]}_1(z),1,1)=\mr{1}^{q_1}_{q_1^{-1}}$ and $(\G^{[3]}_1(z),1,1)=\mr{1}^{q_1^{-1}q_2^{-2}}_{q_1^{-1}}$. 
    Consider a factor $\mr{1}_s^t$ of $\G_1(z)$. 
    Since $s$ and $t$ are in the same Kagome lattice, $t=sq_1^{2m_1}q_2^{2m_2}$. 
    Then using a product of shifted $\G_1^{[2]}(z)$, $\G_1^{[3]}(z)$, or their inverses, one obtains the first component of   $\mr{1}_s^t$.
    Then we have $\G_1(z)=\B_1(z)$, where $\beta=\prod_{j=1}^{n_1}\big(\G^{[i_j,s_j]}\big)^{m_j}$, $i_j\in\{2,3\}$, $s_j\in\C^\times$, $m_j\in\Z$.

     Set $\G'=\G/\beta$. 
     Then $\G'_1(z)=1$, and $\G'$ remains line-balanced.

    In the second step, we remove all red poles and zeros from $\G'$ using $\G^{[1]}\big(\G^{[2]}\big)^{-1}=\mr{2}_{q_2q_3^2}^{q_2}\mr{3}_{q_3q_2^2}^{q_3}$.
    The number of red poles and zeros of $\G'$ on every line along $q_3^{\pm 1}$ are equal. 
    Then, one obtains $\G'_2(z)=\B'_2(z)$ where  $\B'=\prod_{j=n_1+1}^{n_2}\big(\G^{[1,s_j]}\big)^{m_j}\big(\G^{[2,s_j]}\big)^{-m_j}$, $s_j\in\C^\times$, $m_j\in\Z$. 
    
    Set $\G''=\G'/\B'$. 
    Then $\G''_1(z)=\G''_2(z)=1$, and $\G''$ remains line-balanced.

    In the third step, we remove all green poles and zeros from $\G''$ using $\G^{[10]}=\mr{3}^{q_3q_1^2,q_3q_2^2}_{q_3^{-1},q_3}$.
    The green poles and zeros of $\G''$ are balanced along both directions $q_1^{\pm 1}$, $q_2^{\pm 1}$. 
    By Lemma \ref{lem:line balanced Z2 lattice}, they are a superposition of rectangles of even lengths with poles on one pair of diagonally opposite vertices and zeros on the other. 
    Each such rectangle can be expressed as a finite product of $\big(\G^{[10,s_j]}\big)^{m_j}$ for some $s_j\in\C^\times$, $m_j\in\{-1,1\}$. 
    Thus, $\G''=\prod_{j=n_2+1}^{n_3}\big(\G^{[10,s_j]}\big)^{m_j}$.

    Therefore, we have a factorization $\G=\B\,\B'\G''$ as in \eqref{eq:general factorization of Gamma}.

    In the ordering of the basis of $V$ chosen in \cite{DM26}, we have the following relations.
    \bee{
    \big(\G^{[1]}\big)^{-1}=\G^{[17]}\ ,\ \ \big(\G^{[10]}\big)^{-1}=\G^{[1,q_1^{-2}]}\G^{[16,q_1^{-2}]}\G^{[1,q_2^{-2}]}\G^{[15,q_2^{-2}]}\G^{[14]}\ ,\ \ \big(\G^{[i+1]}\big)^{-1}=\G^{[1,q_i^{-2}]}\G^{[17-i,q_i^{-2}]}\G^{[17]},i=1,2.
    }
    The theorem now follows from \eqref{eq:general factorization of Gamma} combined with the relations above.
\end{proof}

Next, we use the Drinfeld coproduct $\Delta$ in \eqref{eq:loop coproduct} to obtain certain $\udr$-modules as irreducible subquotients inside the tensor products of the basic modules, see Theorem \ref{thm:gen singular vector}. 

Denote the tensor product $V(s_1)\otimes V(s_2)\otimes \cdots \otimes V(s_n)$, $s_i\in\C^\times$ by $V(s_1,\dots,s_n)$. 
It has a natural basis $\tl v_{j_1}(s_1)\otimes \tl v_{j_2}(s_2)\otimes \cdots \otimes \tl v_{j_n}(s_n)$, $j_i\in\{1,2,\dots,18\}$, where $\tl v_{j_i}(s_i)$ is a basis vector of $V(s_i)$. 
We call this basis the standard basis. 

Let $v,v'\in V(s_1,\dots,s_n)$ be two standard basis vectors. 
We denote the matrix coefficient of $\Delta\big(X_i^{\pm}(z)\big)$ from $v$ to $v'$, that is, the coefficient of $v'$ in $\Delta\big(X_i^{\pm}(z)\big)v$, by $\langle v,v'\rangle_i^{\pm}$.

Let $v=\tl v_{j_1}(s_1)\otimes \tl v_{j_2}(s_2)\otimes \cdots \otimes \tl v_{j_n}(s_n)$ and $v'=\tl v_{j'_1}(s_1)\otimes \tl v_{j'_2}(s_2)\otimes \cdots \otimes \tl v_{j'_n}(s_n)$. 
We say $v$ is a neighbor of $v'$ in the direction $k^{\pm}$, $k=1,2,3$, if there is $m\in\{1,2,\dots,n\}$ such that $j_i=j'_i$ for $i\ne m$, and $\G^{[j_m]}=\G^{[j'_m]}A_{k,s}^{\pm 1}$ for some $s$.

The coefficient $\langle v,v'\rangle_i^\pm$ is zero unless $v$ and $v'$ are neighbors in the direction $i$.  Suppose $v$ and $v'$ differ at position $m$. For generic spectral parameters, the coefficient is some rational function $f(s_1,\ldots,s_n)$ times $\delta(s_m q_i^\epsilon/z)$, $\epsilon\in\{\pm1\}$. We say that the coefficient is well defined at the prescribed parameters if $f(s_1,\ldots,s_n)$ is regular there. In other words, we obtain $f$ by evaluating the scalar factors at $z=s_mq_i^\epsilon$ for generic parameters, and simplify $f$ before specializing $s_1,\ldots,s_n$.

\begin{lem}
\label{lem:module conditions}
Let $W\su V(s_1,\dots,s_n)$ be a subspace spanned by standard basis vectors. 
Suppose that $W$ satisfies the following conditions.
\begin{enumerate}[label=(C\arabic*), ref=(C\arabic*)]
    \item\label{C1} The matrix coefficients $\langle w,v\rangle_i^{\pm}$ and $\langle v,w\rangle_i^{\pm}$, $w\in W$, $i=1,2,3$, are well-defined.
    \item\label{C2} We have $\langle w,v \rangle_i^{\pm}=0$, $w\in W$, $v\notin W$, $i=1,2,3$.    
    \item\label{C3} Let $\{i,j,k\}=\{1,2,3\}$. 
    If $w\in W$ is a neighbor of $v\notin W$ in the direction $i^+$ and $w'\in W$ is a neighbor of $v'\notin W$ in the direction $k^-$, then $\langle v,v'\rangle_j^-$ and $\langle v',v\rangle_j^+$ are well defined.
\end{enumerate}
Then $W$ is a well-defined $\udr$-module.
\end{lem}
\begin{proof}
    The condition $\ref{C1}$ implies that $\Delta$ is well-defined on $W$. 

    The coproduct $\Delta$ is a homomorphism. 
    Then the quadratic relations follow from the conditions \ref{C1}, \ref{C2}, and the Serre relations follow from condition \ref{C3}.
\end{proof}

\begin{lem}
\label{lem: 66 dim module is well defined}
    There is a $66$-dimensional subspace $W_i(s)\su V(sq_i^2)\otimes V(s)$,  $s\in\C^\times$, $i=1,2,3$, satisfying the conditions $\ref{C1}$, $\ref{C2}$, $\ref{C3}$ of Lemma \ref{lem:module conditions}. 
    The $\udr$-module $W_i(s)$ is generated by the $\ell$-singular vector $w_i(s)=\tl v_{i+1}(sq_i^2)\otimes \tl v_1(s)$.
\end{lem}
\begin{proof}
    We directly check all the conditions \ref{C1}, \ref{C2}, \ref{C3} on the subspace $W_i(s)\su V(sq_i^2)\otimes V(s)$, which is the cyclic span of $w_i(s)$, $i=1,2,3$.
\end{proof}

Let $s\in\C^\times$ and $a_1,a_2,a_3\in\Z_{\ge0}$.
Let $\overleftarrow{\otimes}_{l=1}^{a_i}$ denote the ordered tensor product with decreasing $l$ from left to right.

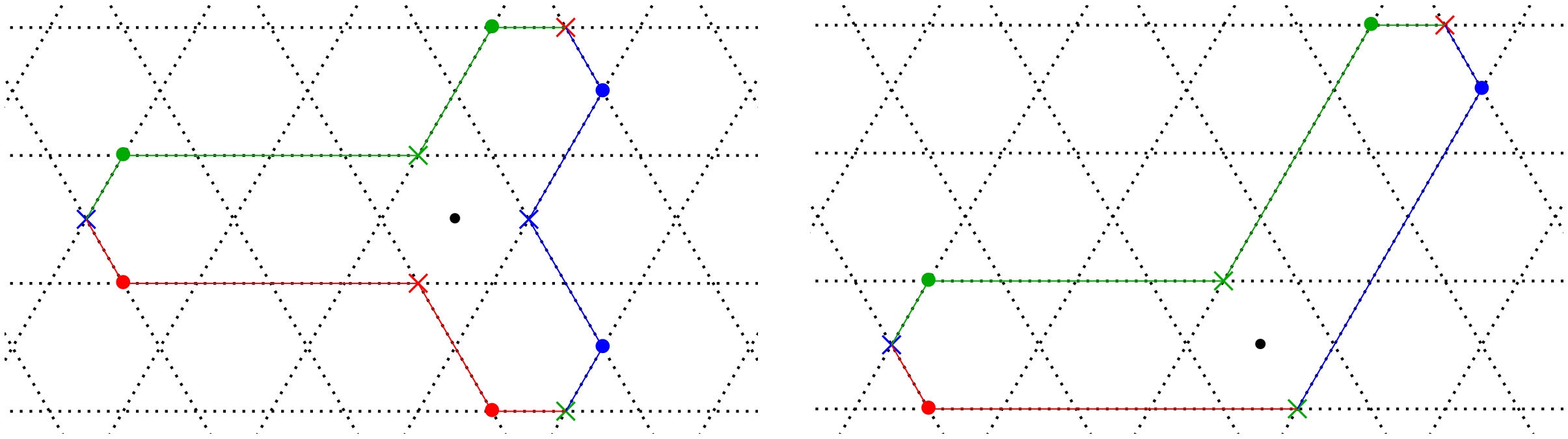
\begin{figure}[htbp]
    \centering
\begin{subfigure}{0.48\textwidth}
\centering
        \begin{tikzpicture}[scale=0.75]
        \def\xstart{-6.1}
        \def\xend{4.1}
        \def\ystart{-2.9}
        \def\yend{2.9}
        \useasboundingbox (\xstart,\ystart) rectangle (\xend,\yend);
        \clip (\xstart,\ystart) rectangle (\xend,\yend);
        \grid{-8/8/-6/6}
        \pole{1/3/mygreen}
        \pole{5/1/mygreen}
        \zero{1/1/mygreen}
        \zero{-3/-3/mygreen}
        \zero{5/0/blue}
        \zero{0/3/red}
        \zero{0/-1/red}
        \zero{-1/0/blue}
        \pole{-1/2/blue}
        \pole{-3/-2/blue}
        \pole{4/-1/red}
        \pole{-2/-3/red}
        \garrow{blue}{-3/-2/-3/-3}
        \garrow{blue}{-3/-2/-1/0}
        \garrow{blue}{-1/2/-1/0}
        \garrow{blue}{-1/2/0/3}
        \garrow{red}{4/-1/5/0}
        \garrow{red}{4/-1/0/-1}
        \garrow{red}{-2/-3/0/-1}
        \garrow{red}{-2/-3/-3/-3}
        \garrow{mygreen}{1/3/0/3}
        \garrow{mygreen}{1/3/1/1}
        \garrow{mygreen}{5/1/1/1}
        \garrow{mygreen}{5/1/5/0}
    \end{tikzpicture}
\caption{$a_1=2$, $a_2=1$, $a_3=1$.}
\label{fig:general vector A}
\end{subfigure}
\hspace{2pt}
\begin{subfigure}{0.48\textwidth}
\centering
        \begin{tikzpicture}[scale=0.75]
        \def\xstart{-6.1}
        \def\xend{4.1}
        \def\ystart{-1.2}
        \def\yend{4.6}
        \useasboundingbox (\xstart,\ystart) rectangle (\xend,\yend);
        \clip (\xstart,\ystart) rectangle (\xend,\yend);
        \grid{-8/8/-6/6}
        \pole{1/5/mygreen}
        \pole{5/1/mygreen}
        \zero{1/1/mygreen}
        \zero{-1/-1/mygreen}
        \pole{-1/4/blue}
        \pole{4/-1/red}
        \zero{5/0/blue}
        \zero{0/5/red}
        \garrow{blue}{-1/4/0/5}
        \garrow{blue}{-1/4/-1/-1}
        \garrow{red}{4/-1/-1/-1}
        \garrow{red}{4/-1/5/0}
        \garrow{mygreen}{5/1/1/1}
        \garrow{mygreen}{5/1/5/0}
        \garrow{mygreen}{1/5/1/1}
        \garrow{mygreen}{1/5/0/5}
    \end{tikzpicture}
\caption{$a_1=2$, $a_2=2$, $a_3=0$.}
\label{fig:general vector B}
\end{subfigure}
\caption{The contour $C(a_1,a_2,a_3)$.}
\label{fig:general vector}
\end{figure}

Let $w_{a_1,a_2,a_3}(s)$ be a standard basis vector given by 
\eq{\label{eq:gen singular vec}
    w_{a_1,a_2,a_3}(s)=\bigg(\ltp_{l=1}^{a_3} \tl v_4(sq_3^{2l})\bigg)\otimes \bigg(\ltp_{l=1}^{a_2}\, \tl v_3(sq_2^{2l})\bigg)\otimes \bigg(\ltp_{l=1}^{a_1} \tl v_2(sq_1^{2l})\bigg)\otimes \tl v_1(s)\ .
}
The $\ell$-weight of the vector $w_{a_1,a_2,a_3}(s)$ corresponds to a contour $C(a_1,a_2,a_3)$, which is a dodecagon when $a_i\in\Z_{\ge1}$, an octagon when exactly one of $a_1$, $a_2$, $a_3$ is $0$, and a hexagon when at least two of $a_1$, $a_2$, $a_3$ are $0$. 
See Figure \ref{fig:general vector}.

Let $W_{a_1,a_2,a_3}(s)$ be the space spanned by the standard basis vectors
\eq{\label{eq:standard basis vec}
    \bigg(\ltp_{l=1}^{a_3} \tl v_{\mu^{(3)}_l}(sq_3^{2l})\bigg)\otimes \bigg(\ltp_{l=1}^{a_2}\, \tl v_{\mu^{(2)}_l}(sq_2^{2l})\bigg)\otimes \bigg(\ltp_{l=1}^{a_1} \tl v_{\mu^{(1)}_l}(sq_1^{2l})\bigg)\otimes \tl v_{\mu_0}(s)\ ,\quad \mu^{(i)}_l,\mu_0\in\{1,2,\dots,18\}\ ,
    }
such that $\tl v_{\mu^{(i)}_l}(sq_i^{2l})\otimes \tl v_{\mu^{(i)}_{l-1}}(sq_i^{2l-2})\in W_i(sq_i^{2l-2})$, $l=1,2,\dots,a_i$, with $\mu^{(i)}_0=\mu_0$, $i=1,2,3$.

\begin{thm}
\label{thm:gen singular vector}
    The space $W_{a_1,a_2,a_3}(s)$ is a well-defined $\udr$-module. 
    In addition, the vector $w_{a_1,a_2,a_3}(s)$ is an $\ell$-singular vector in $W_{a_1,a_2,a_3}(s)$.
\end{thm}
\begin{proof}
    Note that the conditions \ref{C1}, \ref{C2}, \ref{C3} of Lemma \ref{lem:module conditions} are local.
    
    The coproduct $\Delta$ is well-defined on $V(t')\otimes V(t)$ if $t'/t\notin\{1,q_1^{\pm 2},q_2^{\pm 2},q_3^{\pm 2}\}$. 
    We never have a pair $\tl v_l(t')\otimes \tl v_k (t)$ in $W_{a_1,a_2,a_3}(s)$ with $t'/t=1$. 
    
    The only cases to consider are $\tl v_{\mu^{(i)}_l}(sq_i^{2l})\otimes \tl v_{\mu^{(i)}_{l-1}}(sq_i^{2l-2})\in W_i(sq_i^{2l-2})$, $l=1,2,\dots,a_i$, with $\mu^{(i)}_0=\mu_0$, $i=1,2,3$. 
    In all these cases, Lemma \ref{lem: 66 dim module is well defined} applies.

    Therefore, $W_{a_1,a_2,a_3}(s)$ is a well-defined $\udr$-module.

    We next show that $X_j^+(z)\,w_{a_1,a_2,a_3}(s)=0$. 
    We have $X_j^+(z)\,\tl v_{i+1}(s)=c_{i}\delta_{ij}\delta(sq_i^{-1}/z)\tl v_1(s)$, $i,j\in\{1,2,3\}$, $c_{i}\in\C^\times$. 
    Also, $K_i^{-}(z)\,\tl v_{i+1}(s)$ and $K_i^{-}(z)\,\tl v_1(s)$ have a zero at $sq_i$ and a pole at $sq_i^{-1}$. 
    
    Then $\big(X_j^+(z)\otimes K_j^-(z)\big)(\tl v_{i+1}(sq_i^{2l})\otimes \tl v_k(sq_i^{2l-2}))=0$, $k\in\{1,i+1\}$, $l\in\{1,2,\dots,a_i\}$, and the support of the delta function $\delta(sq_i^{2l-1}/z)$ is not equal to any of the poles of $K_i^-(z)\tl v_k(sq_i^{2m})$, $k\in\{1,i+1\}$, $0\le m\le l-1$.

    Thus, $w_{a_1,a_2,a_3}(s)$ is $\ell$-singular.

    Finally, it is clear that $w_{a_1,a_2,a_3}(s)\in W_{a_1,a_2,a_3}(s)$.
\end{proof}

Theorem \ref{thm:gen singular vector} implies that the cyclic module generated by $w_{a_1,a_2,a_3}(s)$ inside $W_{a_1,a_2,a_3}(s)$ has an irreducible subquotient isomorphic to $L_{C(a_1,a_2,a_3)}$.

\begin{exa}
\label{exa:110}
    Let $C$ be the hexagonal contour having edge lengths $3,1,3,1,3,1$ in clockwise order, up to cyclic permutations, such that $\G_C=\mr{1}_{sq_1^{-1}}^{sq_1^3}\mr{2}_{sq_2^{-3}}^{sq_2}\mr{3}_{sq_1^3q_2}^{sq_1^{-1}q_2^{-3}}$, $s\in\C^\times$. 
    
    As $U_q\fk{g}$-modules, $L_{C}\cong L_{(2,2,2)}$ and $\dim L_C=110$, see Proposition \ref{prp:restriction of atypical hex}.

    The product of $\ell$-weights of vectors $\tl v_4(sq_2^{-2})$, $\tl v_2(sq_1^2)$, $\tl v_3(s)$ is $\G_C$. However, the Drinfeld tensor product of this vectors in any order is not $\ell$-singular. 
    We expect that $L_C$ is a subquotient of $V(sq_2^{-2},sq_1^2,s)$ if one uses the Drinfeld-Jimbo realization.
\end{exa}

\bigskip

{\bf Acknowledgments.\ }
The authors are partially supported by Simons Foundation grant No. \#709444.

The paper is written without AI assistance, and we used ChatGPT to polish the draft.

\end{document}